%% file: main.tex
\documentclass[11pt,a4paper]{amsart}
\usepackage{a4wide}
\usepackage[english]{babel}
\usepackage[normalem]{ulem}
\usepackage{mathrsfs}
\usepackage{todonotes}

\usepackage[square,sort,comma,numbers]{natbib}

\usepackage[headings]{fullpage}
\usepackage{amssymb,amsmath,mathtools,bbm,tikz,tikz-cd,xcolor,transparent,
}
\usepackage{enumerate}
\usepackage{stmaryrd}
\usepackage[all,cmtip]{xy}
\usepackage{url}
\usepackage{dsfont}
\usepackage{nicematrix}
\usepackage{fancybox}

\usepackage{graphicx}
\graphicspath{{./figures/}}
\usepackage{import}
\usepackage{xfrac}

\allowdisplaybreaks

\usepackage[bookmarks=true,%
    colorlinks=true,%
    linkcolor=blue,%
    citecolor=blue,%
    filecolor=blue,%
    menucolor=blue,%
    urlcolor=blue,%
    breaklinks=true]{hyperref}
\usepackage{slashed}    
\usepackage{verbatim}
\usepackage[normalem]{ulem}  
\usepackage{diagbox}

\usetikzlibrary{fit} 

\newtheorem{theorem}{Theorem}[section]
\newtheorem{proposition}[theorem]{Proposition}
\newtheorem{lemma}[theorem]{Lemma}

\newtheorem{corollary}[theorem]{Corollary}
\newtheorem{conjecture}[theorem]{Conjecture}

\theoremstyle{definition}
\newtheorem{remark}[theorem]{Remark}
\newtheorem{terminology}[theorem]{Terminology}

\newtheorem{example}[theorem]{Example}

\newcommand{\Z}{\mathbb{Z}}
\newcommand{\T}{\mathrm{T}}
\newcommand{\lk}{\mathrm{lk}}
\newcommand{\V}{\mathsf{V}}
\newcommand{\F}{\mathsf{F}}
\newcommand{\E}{\mathsf{E}}
\newcommand{\W}{\mathsf{W}}
\newcommand{\G}{\mathsf{G}}
\newcommand{\Tr}{\mathsf{T}}
\newcommand{\B}{\mathsf{B}}
\renewcommand{\v}{\mathsf{v}}
\renewcommand{\u}{\mathsf{u}}
\newcommand{\e}{\mathsf{e}}
\newcommand{\w}{\mathsf{w}}
\newcommand{\C}{\mathsf{C}}
\newcommand{\spa}{\mathrm{span}}
\newcommand{\cpx}{\mathrm{cpx}}
\newcommand{\sgn}{\mathrm{sgn}}

\begin{document}

\title[On the Fox, Stoimenow and Hirasawa-Murasugi conjectures]{On the Fox, Stoimenow and Hirasawa-Murasugi conjectures}

\author[D. Cimasoni]{David Cimasoni}
\address{Section de Math\'ematiques, Universit\'e de Gen\`eve \\
rue du Conseil-G\'en\'eral 7-9, 1205 Gen\`eve, Switzerland}
\email{David.Cimasoni@unige.ch}

\author[L. Ferretti]{Livio Ferretti}
\address{School of Mathematics \& Statistics, University of Glasgow, University Place, Glasgow, G12 8QQ, United Kingdom}
\email{livio.ferretti@glasgow.ac.uk}

\author[M. Harper]{Matthew Harper}
\address{Michigan State University, East Lansing, Michigan, USA}
\email{mrhmath@proton.me}
   
\author[B.-M. Kohli]{Ben-Michael Kohli}
\address{Section de Math\'ematiques, Universit\'e de Gen\`eve \\
rue du Conseil-G\'en\'eral 7-9, 1205 Gen\`eve, Switzerland}
\email{bm.kohli@protonmail.ch}

\author[G. Tahar]{Guillaume Tahar}
\address[Guillaume Tahar]{Department of Mathematics with Computer Science, Guangdong Technion - Israel Institute of Technology (GTIIT), Shantou, Guangdong, China}
\email{guillaume.tahar@gtiit.edu.cn}


\date{\today }

\begin{abstract}
We discuss the Fox trapezoidal conjecture, together with its various refinements by Stoimenow and Hirasawa-Murasugi.
Our strategy is to introduce a new model for the Alexander polynomial of arbitrary links. This model is particularly advantageous, and may be of independent interest, as it exhibits both combinatorial and geometric properties.
For example, it yields an elementary proof of the Crowell-Murasugi theorem.
We also propose a new conjecture for Alexander polynomials of alternating links.
Using this model, we show our conjecture for alternating links obtained by diagrammatic Murasugi sums of length at most two of special alternating links, implying the Fox and Hirasawa-Murasugi conjectures for this class of links. These results were already known to hold, but several of our proofs are significantly simpler than the original ones. 
\end{abstract}

\maketitle

{\footnotesize
}


\section{Introduction}
\label{sec:intro}

The Alexander polynomial of an oriented link~$L$ in the 3-sphere is an invariant of ambient isotopy~$\Delta_L(t)\in\mathbb{Z}[t]$,
well-defined up to sign and multiplication by powers of~$t$.
Since its discovery by Alexander nearly 100 years ago~\cite{Alexander28}, it has been reformulated in a variety of ways: via Seifert surfaces~\cite{Seifert35}, the Burau representation~\cite{Bur35},
free differential calculus~\cite{Fox60}, skein relations~\cite{Con70}, state sums~\cite{Kau83}, quantum groups~\cite{K-S91} and knot Floer homology~\cite{O-S04}, to name only a few examples.
However, despite being probably the most ubiquitous of all link invariants, some of its properties remain mysterious.

It is easy to show that a polynomial~$\Delta\in\mathbb{Z}[t]$ can be realized as the Alexander polynomial of a knot if and only if it satisfies~$\Delta(t^{-1})=t^d\Delta(t)$ and~$\Delta(1)=\pm 1$~\cite{Seifert35}.
The extension of this characterization to links is barely more difficult:~$\Delta$ still needs to be symmetric, while the value of~$\pm\Delta(1)$ is determined by the linking numbers of~$L$~\cite{Hos58}.
However, the corresponding question for {\em alternating\/} links was stated by Fox as Problem~12 in his famous 1962 list~\cite{Fox} and has remained open ever since. More precisely, it had been proven by Murasugi~\cite{Mur58}
(see also Crowell~\cite{Cro}) that if~$L$ is alternating, then the coefficients of~$\Delta_L(t)$ also alternate,\footnote{A ``not-so-deep but very amusing result'', according to Fox's review of these articles.}
in the sense that
\[
\Delta_L(t)=\pm \sum_{i=0}^{d} (-1)^{i}a_i t^{i}
\]
satisfies~$a_i>0$ for all~$0\le i\le d$.
(Note that we have~$a_i=a_{d-i}$ by symmetry of~$\Delta_L$.)
After inspecting Alexander polynomials of alternating knots up to 12 crossings, Fox made the following conjecture, now known as {\em Fox's trapezoidal conjecture}.

\begin{conjecture}[\cite{Fox}]
\label{conj:Fox}
For any alternating link~$L$, the sequence of absolute values of coefficients of~$\Delta_L$ is {\em trapezoidal\/}: there exists~$0\le i_0\le d/2$ such that
\begin{equation}
    \label{eq:trap}
    a_0<a_1<\cdots<a_{i_0}=\cdots=a_{d-i_0}>\cdots>a_{d-1}>a_{d}\,.
\end{equation}
\end{conjecture}

This conjecture has been proved in various special cases, relying on models appropriately chosen in the above list\footnote{We refer to~\cite[Section~2.1]{azarpendar24} for a more comprehensive presentation of these results.}: for alternating pretzel knots by Parris~\cite{Par78} using the Seifert model; for 2-bridge links by Hartley~\cite{Hartley} using Fox free calculus; for alternating arborescent links by Murasugi~\cite{Mur85} using the skein formula; for alternating knots of genus at most~2 by Oszvath-Szabo~\cite{O-S03} using knot Floer homology;
for alternating knots of genus at most~4 by Stoimenow~\cite{Sto16} using Seifert surfaces (and reduction to a finite list of ``genus generators'');
for closures of alternating 3-braids of length at most 3 by Alfrei-Chbili~\cite{AC} using the Burau representation;
and for special alternating links
by Hafner-Mészáros-Vidinas~\cite{Hafner} using the Crowell model~\cite{Cro} together with work of Br\"and\'en-Huh~\cite{branden2020lorentzian}.

Note that more conceptual proofs for special alternating links were later obtained by Kalman-Mészáros-Postnikov~\cite{kalman25} and Gao-Yuan~\cite{Gao-Yuan} using the Murasugi-Stoimenow model~\cite{M-S03};
interestingly, the second article uses the Alexandrov-Fenchel inequality instead of the theory of Lorentzian polynomials.
Finally, Azarpendar-Juh\'asz-K\'alm\'an~\cite{azarpendar24} recently extended this result to alternating links obtained via diagrammatic Murasugi sums of special alternating links involving sums of length at most~2 (see Section~\ref{sub:sum} for definitions); this was done by induction, using the known result~\cite{Hafner} as a base case,
and Kauffman's state sum model for the inductive step. (See also Mészáros-Sherman-Vidinas~\cite{MSV26} for a slightly easier proof of this induction step using the same model, Boninger~\cite{Bon26} for a recent attempt leading in particular to an extension of the Murasugi-Stoimenow model from special alternating to alternating links, and~\cite{ABS} for an extension of the Crowell model from alternating to arbitrary links.)

\medskip

In 2005, Stoimenow~\cite[Conjecture~1(1)]{Sto05} suggested the following strengthening of Fox's conjecture.

\begin{conjecture}[\cite{Sto05}]
\label{conj:log-concave}
For any alternating link~$L$, the sequence of absolute values of the coefficients of~$\Delta_L$ is {\em log-concave\/}, i.e.~it satisfies~$a_{i-1}a_{i+1}\le a_i^2$ for all~$i$.
\end{conjecture}

Since the sequence of coefficients of the Alexander polynomial of an alternating link has no internal zeros, it is an easy exercise to check that Conjecture~\ref{conj:log-concave} implies Conjecture~\ref{conj:Fox}. This log-concavity property was proven for alternating links of genus at most~4~\cite{Sto16}, for 2-bridge links~\cite{Ban22}, and for (connected sums of) special alternating links~\cite{Hafner}.

\medskip

A further refinement of Fox's conjecture was suggested by Hirasawa-Murasugi~\cite{H-M13}.

\begin{conjecture}[\cite{H-M13}]
\label{conj:H-M}
The index~$i_0$ in~\eqref{eq:trap} satisfies
\begin{equation}
    \label{eq:HM}
    \left\lfloor\frac{d-2i_0+1}{2}\right\rfloor\le\left\lfloor \frac{|\sigma(L)|+1}{2}\right\rfloor\,,
\end{equation}
where~$\sigma(L)\in\mathbb{Z}$ denotes the signature of~$L$.
\end{conjecture}

Note that if~$L$ is a knot (and more generally, a link with an odd number
of components), then~$\sigma(L)$ and~$d$ are even and~\eqref{eq:HM} boils down to~$d-2i_0 \leq |\sigma(L)|$, which is the original formulation of~\cite[Conjecture~5.11]{H-M13}.
In a nutshell,~\eqref{eq:HM} means that the length of
the plateau of the trapezium formed by the coefficients is bounded above by
the absolute value of the signature.
Note that if~$L$ is special alternating, then~$|\sigma(L)|=d$ (this is because~$L$ is definite, see Section~\ref{sub:special}) and~\eqref{eq:HM} holds trivially.
Note also that this inequality is easily checked to be preserved by connected sum.
More generally, it is known to hold for diagrammatic Murasugi sums of length at most~2
of special alternating links in~\cite{azarpendar24}.

\medskip

Stoimenow's strengthening of the Fox conjecture in the form of Conjecture~\ref{conj:log-concave} is only the first item in~\cite[Conjecture~1]{Sto05}; let us now state the second one.
Recall that the {\em Conway polynomial\/}~$\nabla_L(z)\in\mathbb{Z}[z]$ of a link~$L$ 
can be defined via
\begin{equation}
    \label{eq:nabla}
    \nabla_L(t^{1/2}-t^{-1/2})=\Delta_L(t)\,,
\end{equation}
where~$\Delta_L\in\mathbb{Z}[t^{\pm1/2}]$ stands for the Alexander-Conway polynomial of~$L$.
It is easily seen to be of the form
\[
    \nabla_L(z)=z^{\mu(L)-1}\sum_{i=0}^m c_i z^{2i}\,,
\]
where~$\mu(L)$ stands for the number of components of~$L$.
Finally, it was shown by Cromwell (see~\cite[Corollary~2.1]{Cro89}) that if~$L$ is a positive link, then~$c_i>0$ for all~$0\le i\le m$.

\begin{conjecture}[\cite{Sto05}]
    \label{conj:positive}
    If~$L$ is a positive link, then the sequence~$c_0,c_1,\dots,c_m$ is {\em strongly log-concave\/}, i.e.~it satisfies~$c_{i-1}c_{i+1}< c_i^2$ for all~$1\le i\le m-1$.
\end{conjecture}

Stoimenow showed this statement for positive alternating (i.e.~special alternating) links,
see Section~\ref{sub:special}, and checked it empirically for positive knots up to~16 crossings.

\bigskip

Despite all of these partial results, the general form of these conjectures remains open  (appearing as Problem~1.7 in the recent list~\cite{K3}).
The original aim of this project was to change this state of affairs.

Our motivational belief, perhaps naive, is that there should exist a model for Alexander
which yields a relatively simple proof of these conjectures.
Since any alternating link can be obtained by diagrammatic Murasugi sums of special alternating links (see Section~\ref{sub:sum}) and all four conjectures are perfectly well-understood in the special alternating case (see Proposition~\ref{prop:sp-alt}), we tried to tackle the general case by finding a model with the following properties.
\begin{enumerate}[(i)]
\item It is well-adapted to special alternating links, i.e.~it yields a combinatorial model for such links which allows for the use of tools such as Lorentzian polynomials and/or the Alexandrov-Fenchel inequality.
\item It behaves well with respect to diagrammatic Murasugi sums.
\end{enumerate}
It should be noted that the three known models satisfying~(i), namely the Crowell, Kauffman and Murasugi-Stoimenow models used in~\cite{Hafner,azarpendar24,kalman25,Gao-Yuan} do not satisfy~(ii) in any reasonable sense.

Another belief, probably even more naive, is that there should exist an overarching
conjecture which implies these four.

\medskip

We now briefly sketch to which extent our endeavor has been successful.
Since many of our main results (such as Theorem~\ref{thm:model}) rely a substantial amount of notation, we chose not to state them in extenso in this introduction, referring to the body of the article for details.

First, we find a new combinatorial model for the Alexander polynomial of arbitrary links (Theorem~\ref{thm:model}) which satisfies both properties listed above, and more. Indeed, if~$L$ is given by a special alternating diagram, then~$\Delta_L(-t)$ is the spanning tree partition function of the associated Tait graph with edge weights~$1$ or~$t$ (Corollary~\ref{cor:Alex-sp-alt}), recovering the model of Murasugi-Stoimenow in this particular case. Moreover, the combinatorial expression for the Alexander polynomial of a diagrammatic Murasugi sum~$L=L_1\ast L_2$
naturally splits as the product~$\Delta_{L_1}\Delta_{L_2}$ and a remainder term (Proposition~\ref{prop:model-sum}).
If this sum is of length~$\ell\le 2$ (see Terminology~\ref{ter:length}), then this remainder term can be expressed as the product of two Alexander polynomials (Corollary~\ref{cor:sum2}), recovering in a straightforward way a result of~\cite{azarpendar24}.
As an additional pleasant feature, this model yields an elementary proof of the Crowell-Murasugi theorem (Theorem~\ref{thm:C-M}).

Note that our combinatorial model is obtained by applying a novel matrix-tree type theorem (Theorem~\ref{thm:MTT}) to a combinatorial Seifert-type matrix whose origin can be traced back to Murasugi~\cite{Mur65}, see Section~\ref{sub:matrix}. Therefore, this model simultaneously exhibits the favorable properties of a Kauffman-type combinatorial model and of a Seifert-type geometric model.

\medskip

We then suggest a new conjecture that we now present, referring to Section~\ref{sub:conj} for details.
We start by observing that there are natural and explicit ways to associate to any alternating link~$L$ an alternating link~$L'$ with the following properties.
\begin{enumerate}[(i)]
    \item The Alexander-Conway polynomials~$\Delta_{L'}$ and~$\Delta_{L}$ have same span and same extremal coefficients.
    \item The signatures~$\sigma(L')$ and~$\sigma(L)$ coincide.
    \item If~$L$ is not a connected sum of special alternating links, i.e. if it has positive {\em complexity\/} (see Terminology~\ref{ter:complexity}), then the complexity of~$L'$ is strictly smaller than that of~$L$.
\end{enumerate}
Here is our conjecture, which appears as Conjecture~\ref{conj:new} in the body of the article, and where~$\vert\Delta\vert$ denotes the polynomial given by the absolute value of the coefficients of~$\Delta$.

\begin{conjecture}
If~$L$ is alternating but not a connected sum of special alternating links, then there exists~$L'$ as above such that the coefficients of~$\vert\Delta_L\vert-\vert\Delta_{L'}\vert$ form a trapezoidal sequence of length~$\spa(\Delta_{L})-2$.
\end{conjecture}

This implies in a very natural way both the Fox trapezoidal conjecture and its refinement by Hirasawa-Murasugi,
as it suggests a decomposition of the trapezium of~$\vert\Delta_L\vert$ as a sum of at most~$\cpx(L)+1$ trapeziums (where~$\cpx(L)$ stands for the complexity of~$L$), all having the same upper bound on the length of their plateau
(see Proposition~\ref{prop:conj-new} and Remark~\ref{rem:trapezium}).

In Section~\ref{sub:conj-arg}, we use our model to give a proof of this new conjecture for alternating links obtained by diagrammatic Murasugi sums of special alternating links of length at most~2 (Proposition~\ref{prop:conj-sum-2}).
We also check our conjecture on additional specific examples, including a seemingly mysterious diagrammatic Murasugi sum of length~3 taken from~\cite{MSV26}
(Example~\ref{ex:dimer}).

Lastly, we use the classical Seifert model to address Conjecture~\ref{conj:positive}, obtaining a streamlined proof in the (known) case of positive alternating links.

\medskip

However, the initial goal of our project is not met, as these results do not extend
the class of links for which the original conjectures are known to hold.
It is our hope that this new model of the Alexander polynomial will be of independent interest, and that our work will help in eventually tackling these beautiful conjectures.

\subsection*{Organization of the article}
In Section~\ref{sec:model}, we first present our new model for the Alexander polynomial (Section~\ref{sub:model}), then the combinatorial Seifert-type matrix (Section~\ref{sub:matrix}), before stating and proving our matrix-tree theorem (Section~\ref{sub:MTT}), and
checking that our model indeed yields the Alexander polynomial.
Section~\ref{sub:model-alt} presents the simplified model for alternating links, and our elementary proof of the Crowell-Murasugi theorem.
In Section~\ref{sec:conj}, we start with the necessary preliminaries on the decomposition of alternating links as diagrammatic Murasugi sums of special alternating links, and use our model to study the behavior of the Alexander polynomial under this operation (Section~\ref{sub:sum}).
We then present our new conjecture and show how it naturally implies Conjectures~\ref{conj:Fox} and~\ref{conj:H-M} (Section~\ref{sub:conj}).
Section~\ref{sub:conj-arg} contains evidence towards the validity of our conjecture, in particular its proof for a restricted class of alternating links.
The final Section~\ref{sec:Seifert} contains a couple of remarks on the Seifert model: we show in Section~\ref{sub:sums} that it behaves well with respect to diagrammatic Murasugi sums, and use it in Section~\ref{sub:special} to present a streamlined proof of Conjecture~\ref{conj:positive}
for positive alternating links.

\subsection*{Tool use} No AI tool was used in the creation of this article.

\subsection*{Acknowledgements}
DC thanks Sebastian Baader, Adrien Kassel and Livio Liechti for useful discussions. The work of DC was partially supported by the SNSF grant 200021-212085. The work of LF was supported by the SNSF Postdoc.Mobility fellowship 225434. MH was partially supported through the NSF-RTG grant
\#DMS-2135960. The work of BMK was partially supported by the SNSF research program NCCR The Mathematics of Physics (SwissMAP), and the SNSF grant 200021-232258.


\section{A combinatorial model for the Alexander polynomial}
\label{sec:model}

The aim of this section is to present our new model for the Alexander polynomial, geared towards the Fox conjecture.
We start in Section~\ref{sub:model} with a self-contained exposition of this model for the Conway-normalized Alexander polynomial of an arbitrary link~$L$ (Theorem~\ref{thm:model}). The proof relies on a combinatorial Seifert-type matrix defined in Section~\ref{sub:matrix}, together with an ad-hoc matrix-tree theorem (Theorem~\ref{thm:MTT}) in Section~\ref{sub:MTT}.
Finally, we show in Section~\ref{sub:model-alt} that this model takes a slightly (resp.~greatly) simplified form if~$L$ is alternating (resp.~special alternating).

\subsection{The model}
\label{sub:model}

Consider a link~$L$ given by a connected diagram\footnote{Recall that if~$L$ admits a disconnected diagram, then~$\Delta_L$ vanishes; in any case, every link admits a connected diagram.}~$D\subset S^2$ with~$n$ crossings. Its complement has~$n+2$ connected components, called {\em regions\/}.

Smoothing each crossing via \includegraphics[width=1cm]{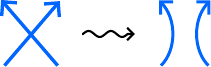} turns~$D$ into a disjoint union of oriented simple closed curves called {\em Seifert circles\/}. The following terminology goes back to Murasugi, see e.g.~\cite{Mur65}.

\begin{terminology}
    \label{ter:circles}
If a Seifert circle bounds a region of the diagram, the circle is said to be {\em of type~I\/}, and the bounded region a{\em~$\beta$-region\/}. The circles that are not of type~I are {\em of type~II\/}, and the regions that are not~$\beta$-regions are called{\em~$\alpha$-regions\/}.
A diagram is said to be {\em special\/} if it has no circle of type~II.
\end{terminology}

Recall that any link admits a special diagram (see e.g.~\cite[Proposition~13.14]{B-Z}).

\begin{figure}
        \centering
        \def\svgwidth{\columnwidth}
        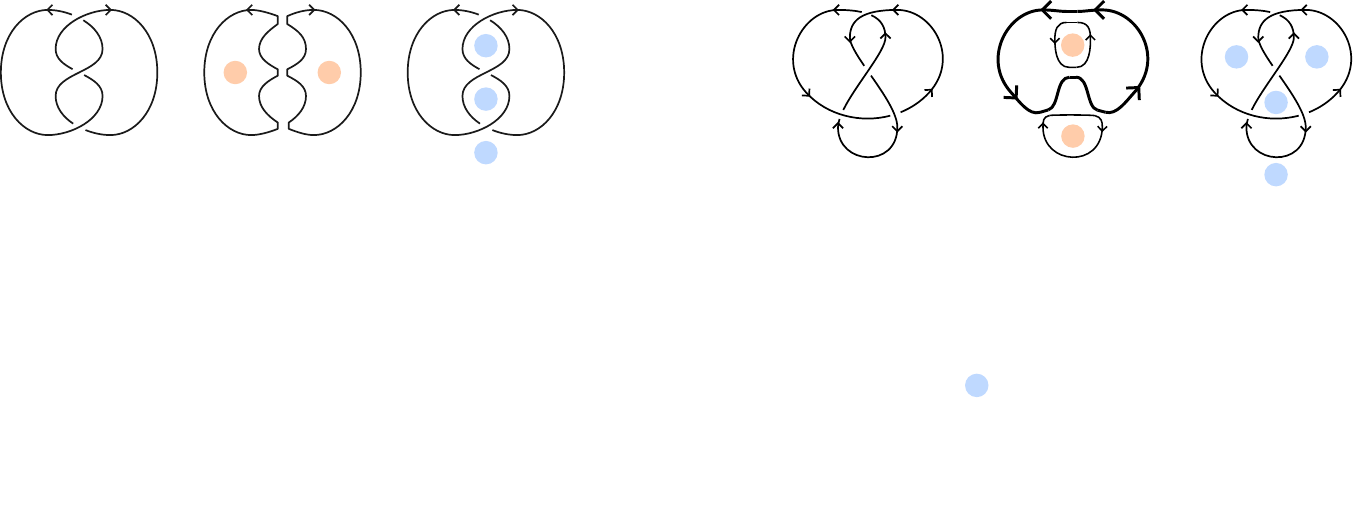
        
        \caption{Diagrams for the trefoil, the figure-eight and the Borromean rings. Each middle drawing shows the Seifert circles, with the type~II circles in heavy lines and~$\beta$-regions in orange. Each right-hand drawing shows the~$\alpha$-regions (numbered for further use).}
        \label{fig:types}
    \end{figure}

\begin{example}\label{ex:types}
The diagram for the trefoil shown in Figure~\ref{fig:types} is special, and yields two~$\beta$-regions and three~$\alpha$-regions.
On the other hand, the diagrams for the figure-eight knot and for the Borromean rings shown on Figure~\ref{fig:types} are not special, as they each yield one circle of type~II.
\end{example}

Note that these partitions of regions (into~$\alpha$ and~$\beta$-regions) and of Seifert circles (into types~I and~II) do not depend on the over/under information at the crossings.

\begin{figure}
    \centering
    \def\svgwidth{0.8\columnwidth}
    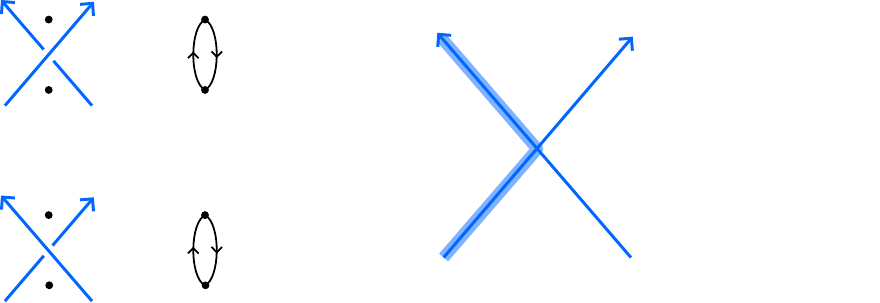
    \caption{The weighted oriented graph~$\G$. Left: black edges joining~$\alpha$-regions in the same domain. Right: colored edges joining~$\alpha$-regions in different domains, adjacent along the circle of type~II marked in heavy line.}
    \label{fig:edges}
\end{figure}

We denote by~$m-1\ge 0$ the number of circles of type~II, which divide the~2-sphere into~$m\ge 1$ {\em Seifert domains\/}
that we number arbitrarily as~$D_1,\dots,D_m$.
Note that~$\alpha$-regions describe a checkerboard coloring of each domain~$D_i$ (as in the left of Figure~\ref{fig:edges}), but can be adjacent along circles of type~II (see the right of Figure~\ref{fig:edges}).

\medskip

\begin{figure}
    \centering
    \def\svgwidth{\linewidth}
    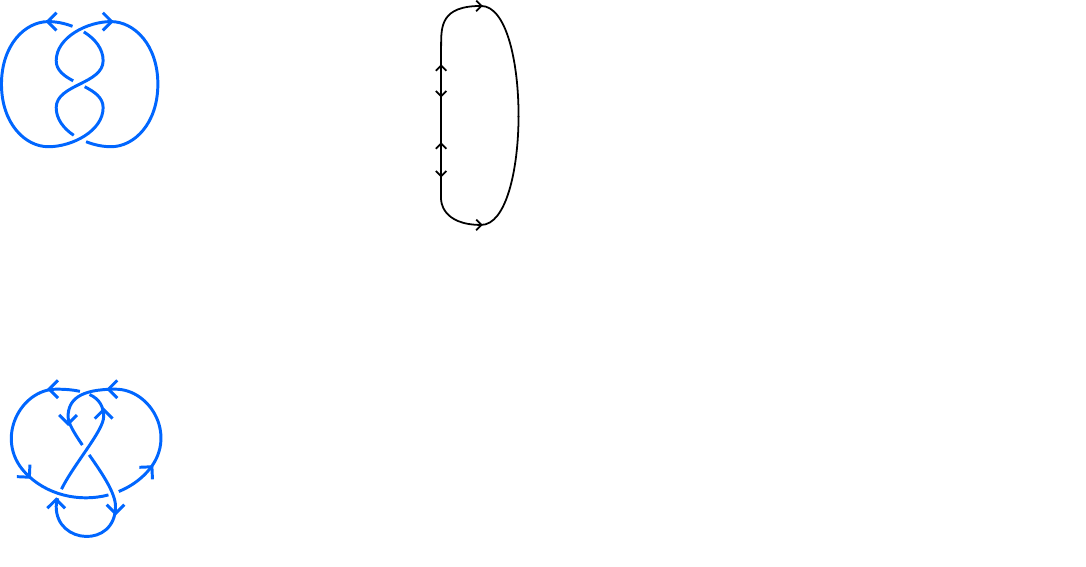
    \caption{Diagrams of the trefoil and of the figure-eight (left), together with the associated weighted oriented graphs with~$W$ in red (middle) and corresponding subgraphs in~$\mathscr{F}_W$ (right). }
    \label{fig:graph}
\end{figure}

Given a connected diagram~$D\subset S^2$ as above, let~$\G=(\V,\E,a)$ be the oriented weighted planar graph defined as follows (see Figure~\ref{fig:graph} for examples).
\begin{itemize}
    \item The vertex set~$\V$ of~$\G$ is the set of~$\alpha$-regions of~$D$, which splits as~$\V=\bigsqcup_{i=1}^m \V_i$ with~$\V_i$ the~$\alpha$-regions in~$D_i$.
    \item The set~$\E$ of oriented edges of~$\G$ is the disjoint union of the sets~$\B$ of {\em black\/} edges and~$\C$ of {\em colored\/} edges, defined as follows.
    \begin{itemize}
        \item Each crossing of~$D$ induces two oriented black edges between the corresponding~$\alpha$-regions\footnote{These regions might coincide if the diagram is not reduced.} in the same domain, as illustrated in Figure~\ref{fig:edges} (left).
    \item Whenever two~$\alpha$-regions in different domains are adjacent along a circle of type~II, the corresponding vertices are joined with two oriented colored edges, as illustrated in Figure~\ref{fig:edges} (right).
    \end{itemize}
    \item For any~$\e\in \E$ of~$\G$, let~$a_\e\in\{\pm t^{\pm 1/2}\}$ be the corresponding weight as in Figure~\ref{fig:edges}. 
\end{itemize}
We write~$\G_i=(\V_i,\E_i)$ for the subgraph of~$\G$ given by the black edges between vertices in~$\V_i$.

\begin{remark}
    \label{rem:mult-edge}
    \begin{enumerate}
\item From now one, to make the figures more readable, we draw each pair of oppositely oriented edges in~$\E$ as a single non-oriented edge, see e.g.~Figure~\ref{fig:graph}.
\item 
Two~$\alpha$-regions might be adjacent via several crossings. In such a case, one can replace the resulting multiple oriented edge with a single oriented edge endowed with the sum of the weights
(see e.g.~Figure~\ref{fig:graph}, bottom), and remove the corresponding edge if it has weight~0 (see e.g.~Figure~\ref{fig:length}).
The statements below are unchanged by these transformation, as they only depend on the associated weighted adjacency matrix. 
    \end{enumerate}
\end{remark}

We are finally ready to present our combinatorial model of the Alexander polynomial,
that we state for its Conway normalization~$\Delta_L(t)\in\Z[t^{\pm 1/2}]$ (see e.g.~\cite[Chapter~8]{Lic97}).

\begin{theorem}
    \label{thm:model}
Given a connected diagram for a link~$L$, let~$\G=(\V,\E,a)$ be the oriented planar weighted graph defined above. For each~$1\le i\le m$, pick one vertex~$\w_i\in \V_i$ and set~$\W=\{\w_1,\dots,\w_m\}$.
The Alexander-Conway polynomial of~$L$ is
\[
\Delta_L(t)=\sum_{\F\in\mathscr{F}_\W}(-1)^{\beta_0(F)-m} \prod_{\e\in \F} a_\e\,,
\]
where~$\mathscr{F}_W$ denotes the family of spanning subgraphs~$\F\subset \G$ satisfying the
following conditions:
\begin{itemize}
    \item $\F$ contains exactly one edge pointing towards each~$\v\in \V\setminus\W$, and no edge pointing towards any~$\w\in\W$;
    \item $\F$ has no cycle consisting only of black edges;
    \item each colored edge of~$\F$ is contained in a cycle of~$\F$;
\end{itemize}
and~$\beta_0(\F)$ stands for the number of connected components of the graph~$\F$. In particular, this sum does not depend on the choice of~$\W$.
\end{theorem}

The following remark
will also be a consequence of the proof.

\begin{remark}
    \label{rem:F}
Equivalently, $\mathscr{F}_W$ can be defined as the set of subgraphs~$\F\subset \G$ with~$\vert \V\vert-\vert \W\vert$ edges, whose connected components consist of:
\begin{itemize}
    \item trees~$\Tr_1,\dots,\Tr_m$ with~$\Tr_i\subset \G_i$ containing~$\w_i$ and oriented away from it;
    \item $\beta_0(\F)-m$ connected components disjoint from~$\W$, each made of one oriented simple closed cycle containing at least one colored edge, together with black trees oriented away from the cycle.
\end{itemize}
\end{remark}

This formula takes a particularly simple form if~$D$ is a special diagram.

\begin{corollary}
    \label{cor:special}
If~$D$ is a connected special diagram for a link~$L$, then
\begin{equation}
\label{eq:model-special}
\Delta_L(t)=\sum_{\Tr\in\mathscr{T}_\w}\prod_{\e\in \Tr} a_\e\,,
\end{equation}
where~$\mathscr{T}_\w$ denotes the family of spanning trees in~$\G$ oriented away from an arbitrary root~$\w\in \V$.
\end{corollary}
\begin{proof}
If~$D$ is special, we have~$m=1$ and no colored edge in~$\G$. This implies that each~$\F$ consists of exactly one tree oriented away from~$\w$, so~$\beta_0(\F)=m=1$.   
\end{proof}

\begin{example}
    \label{ex:model}
    \begin{enumerate}
        \item Consider the special diagram for the trefoil illustrated in Figure~\ref{fig:graph} (top). The associated graph~$\G$ is depicted next to it, and the three oriented spanning trees yield the familiar result~$\Delta_L(t)=t-1+t^{-1}$.
        \item For the diagram of the figure-eight knot given in Figure~\ref{fig:graph} (bottom), we get two elements in~$\mathscr{F}_W$ yielding~$\Delta_L(t)=(t^{1/2}-t^{-1/2})(t^{-1/2}-t^{1/2})+(-1)(-t^{1/2})(t^{-1/2})=-t+3-t^{-1}$.
    \end{enumerate}
\end{example}

\begin{remark}
    \label{rem:model-compare}
    \begin{enumerate}
\item
In general, this model is distinct from the combinatorial models of Crowell~\cite{Cro}, Murasugi-Stoimenow~\cite{M-S03} and Boninger~\cite{Bon26}, which are only defined for alternating links. It is also different from Kauffman's model~\cite{Kau83} in general (see e.g. Example~\ref{ex:Borromean} where the number of states in both models differs).
\item If~$D$ is special, then the~$\alpha$-regions of~$D$ yield a checkerboard coloring. As a consequence, the graph~$\G$ is obtained from the corresponding {\em Tait graph\/} by replacing each (unoriented) edge by two oppositely oriented edges. Since the oriented spanning trees in~$\G$ rooted at an arbitrary~$\w\in\V$ are in bijection with the (unoriented) spanning trees in the Tait graph, the formula~\eqref{eq:model-special} can be expressed as a sum over spanning trees in the Tait graph. This is reminiscent of some version of the Kauffman model~\cite{Kau06-rem},
see also Remark~\ref{rem:positive}~(1).
\end{enumerate}

\end{remark}

\subsection{A combinatorial Seifert-type matrix}
\label{sub:matrix}

To prove Theorem~\ref{thm:model}, our strategy is to use a Seifert-type matrix defined directly from the diagram~$D$.
Strictly speaking, this matrix is not new, as it is closely related\footnote{Murasugi's matrix~$M'$ has the same diagonal blocks~$M'_{ii}=M_{ii}$ but off-diagonal blocks given by~$M'_{ij}=-M_{ij}^\T$.} to a matrix appearing in Murasugi's celebrated article on signatures~\cite{Mur65}.
However, and amusingly, it is not considered as a Seifert-type matrix by Murasugi (but as a Fox matrix obtained via the Dehn presentation), and it is not used to study the Alexander polynomial (but the signature).

\medskip

Let~$D$ be a connected diagram; we assume the notation and terminology of Section~\ref{sub:model}.
Let us define a square block-matrix
\[
M=\left(M_{ij}\right)_{1\le i,j\le m}
\]
with lines (resp.~columns) of~$M_{ij}$ indexed by the set~$\V_i$ (resp.~$\V_j$). The coefficients of each block
\[
M_{ij}=\left(m_{\u\v}^{(ij)}\right)_{\u\in \V_i,\v\in \V_j}
\]
are given by
\[
m_{\u\v}^{(ii)}= \def\svgwidth{3.5cm}
    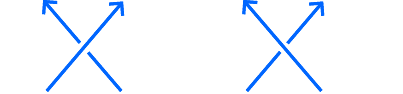
\]
for~$u\neq \v\in \V_i$ and by~$m_{\u\u}^{(ii)}=-\sum_{\v\neq u} m_{\u\v}^{(ii)}$ for~$\u\in\V_i$. For~$i\ne j$, they are defined via
\[
m_{\u\v}^{(ij)}=\def\svgwidth{3.5cm}
    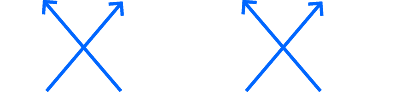
\]
for all~$\u\in\V_i$ and~$\v\in\V_j$.

\begin{example}
Consider the diagrams for the trefoil and the figure-eight given in Figure~\ref{fig:types}.
With respect to the numbering of~$\alpha$-regions provided in this same figure, the corresponding matrices are the following:
\[
M=\left(M_{11}\right)=\begin{pmatrix}
    -1 & \phantom{-}1 & \phantom{-}0\\
    \phantom{-}0 & -1 & \phantom{-}1\\
    \phantom{-}1 & \phantom{-}0 & -1
\end{pmatrix}\,,
\qquad M=\left(\begin{array}{c|c}
    M_{11}&M_{12}\cr
    \hline
    M_{21}&M_{22}
\end{array}\right)
=
\left(\begin{array}{cc|cc}
    \phantom{-}1 & -1 & \phantom{-}0 & \phantom{-}0\cr
    -1 & \phantom{-}1 & \phantom{-}0 & \phantom{-}0\cr
    \hline
    \phantom{-}1 & -1 & -1 & \phantom{-}1\cr
    -1 & 1 & \phantom{-}1 & -1
\end{array}
\right)\,.
\]
As for the Borromean rings given in the same figure, we get the matrix
\[
M=\left(\begin{array}{c|c}
    M_{11}&M_{12}\cr
    \hline
    M_{21}&M_{22}
\end{array}\right)
=
\left(\begin{array}{ccc|ccc}
    \phantom{-}1 & \phantom{-}0 & -1 & \phantom{-}0 & \phantom{-}0 & \phantom{-}0\cr
    -1 & \phantom{-}1 & \phantom{-}0 & \phantom{-}0 & \phantom{-}0 & \phantom{-}0\cr
    \phantom{-}0 & -1 & \phantom{-}1 & \phantom{-}0 & \phantom{-}0 & \phantom{-}0 \cr
    \hline
    -1 & \phantom{-}0 & \phantom{-}1 & -1 & \phantom{-}1 & \phantom{-}0\cr
    \phantom{-}1 & -1 & \phantom{-}0 & \phantom{-}0 & -1 & \phantom{-}1 \cr
    \phantom{-}0 & \phantom{-}1 & -1 & \phantom{-}1 & \phantom{-}0 & -1
\end{array}
\right)\,.
\]
\end{example}

\begin{lemma}
\label{lem:sum=0}
For any~$1\le i,j\le m$, the matrix~$M_{ij}=(m_{\u\v}^{(ij)})_{\u\in \V_i,\v\in \V_j}$ satisfies the equalities
        \begin{equation}
            \label{eq:sum=0}
            \sum_{\u\in \V_i}m_{\u\v}^{(ij)}=0\text{ for all $\v\in \V_j$}\quad\text{and}\quad \sum_{\v\in \V_j}m_{\u\v}^{(ij)}=0\text{ for all $\u\in \V_i$}\,.  
        \end{equation}
\end{lemma}
\begin{proof}
Let us first assume~$i=j$. The matrix~$M_{ii}$ satisfies~$\sum_{\v}m_{\u\v}^{(ii)}=0$ for all~$\u\in \V_i$ by definition of the diagonal coefficient. Moreover, for any~$\v\in \V_i$, we have
        \[
        \sum_{\u\in\V_i}m_{\u\v}^{(ii)}=\sum_{\u\in\V_i\setminus\{\v\}}(m^{(ii)}_{\u\v}-m^{(ii)}_{\v\u})=\def\svgwidth{3.5cm}
    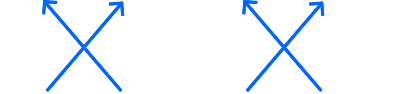=0\,.
        \]
Assuming~$i\neq j$ and fixing~$\v\in\V_i$, the equality~$\sum_{\u\in \V_j}m_{\u\v}^{(ij)}=0$ is clear as each crossing of the form \def\svgwidth{0.6cm}
    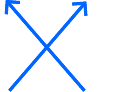 
 contributes~$1+(-1)=0$.
Finally, we have
\[
\sum_{\v\in\V_i}m_{\u\v}^{(ij)}=\def\svgwidth{3.5cm}
    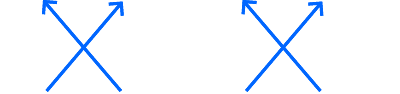=0
\]
for all~$\u\in\V_j$, concluding the proof.
\end{proof}

\begin{remark}
    \label{rem:tree}
     The only possibility for an off-diagonal block~$M_{ij}$ not to vanish identically is that the two corresponding domains are adjacent along a type~II circle, with~$D_i$ to its right and~$D_j$ to its left. This allows us to define an oriented tree with vertex set~$\{1,\dots,m\}$ and an oriented edge from~$i$ to~$j$ if and only if~$i,j$ satisfy the condition above.
\end{remark}

The matrix~$M$ is not exactly a Seifert matrix, but rather an overdetermined one. The precise statement is the following.

\begin{proposition}
    \label{prop:Seifert-W}
    Pick one element~$\w_i$ in each~$\V_i$ and set~$\W=\{\w_1,\dots,\w_m\}$. Then, the matrix~$M_\W$ obtained from~$M$ by removing all lines and columns corresponding to~$\W$ is a Seifert matrix for~$L$.
\end{proposition}

\begin{figure}
    \centering
    \def\svgwidth{0.9\linewidth}
    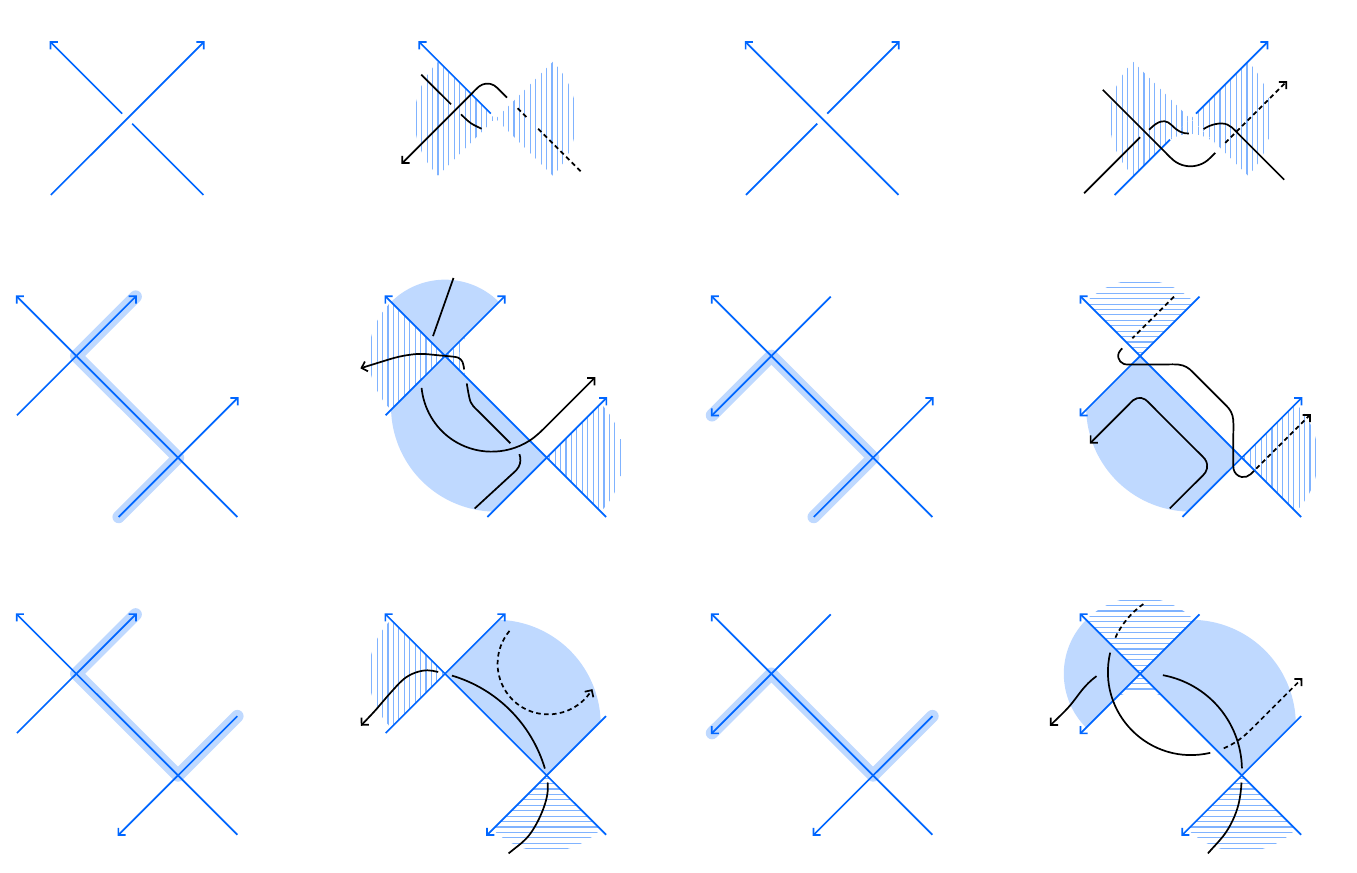
    \caption{Justification of the equality~$m^{(ij)}_{\u\v}=\lk(x_\u^+,x_\v)$ for~$\u\neq \v$.
    The first line treats the two cases where~$i=j$, the second and third lines the four cases where~$i\neq j$. For each case, the left drawing shows the diagram, the right drawing shows the Seifert surface, and in the middle is the coinciding contributions of~$m^{(ij)}_{\u\v}$ (computed from the diagram) and~$\lk(x_\u^+,x_\v)$ (computed from the Seifert surface).}
    \label{fig:Seifert-proof}
\end{figure}

\begin{proof}
Given a connected diagram~$D$, let~$F$ be the Seifert surface obtained via the Seifert algorithm: it is obtained by considering disjoint oriented discs bounded by the Seifert circles, and by joining them by half-twisted bands corresponding to crossings of~$D$.
For any~$\alpha$-region~$\u\in \V_i$, let~$x_\u\in H_1(F)$ denote the homology class of the oriented cycle in~$F$ obtained by encircling once the region~$\u$ counter-clockwise. Then, we claim that
    \[
    m_{\u\v}^{(ij)}=\lk(x_\u^+,x_\v)
    \]
for all~$\u\in \V_i$ and all~$\v\in \V_j$, where~$x^+\subset S^3\setminus F$ denotes the oriented cycle~$x$ pushed off~$F$ in the positive direction. For the off-diagonal coefficients, this can be checked using the illustrations in Figure~\ref{fig:Seifert-proof}. 
For the diagonal coefficients,
it can be checked in a similar manner, or via~\eqref{eq:sum=0} together with the equality~\eqref{eq:sum-x=0} below.

Now, the homology classes~$\{x_\u\}_{\u\in \V}$ clearly generate~$H_1(F)$. However, they do not form a basis: for each~$1\le i\le m$, we have the relation
\begin{equation}
    \label{eq:sum-x=0}
    \sum_{\u\in \V_i}x_\u=0\in H_1(F)\,,
\end{equation}
as this class is represented by the sum of the type~II circles adjacent to the domain~$D_i$ and each circle bounds\footnote{This provides a geometric explanation of the equalities~\eqref{eq:sum=0}.} a disc in~$F$.  
But removing one element in each~$\V_i$ yields a generating set of cardinality
\begin{align}
\label{eq:betti-F}
\begin{split}
    \vert \V\vert -m&=\#\{\alpha\text{-regions}\}-m=(n+2)-\#\{\beta\text{-regions}\}-m\\
    &=(n+2)-\#\{\text{type I-circles}\}-(\#\{\text{type II-circles}\}+1)\\
    &= 1+n-\#\{\text{circles}\}=1-\chi(F)=\beta_1(F)\,,
    \end{split}
\end{align}
hence a basis of~$H_1(F)$. The statement follows.
\end{proof}

\subsection{A Matrix-Tree Theorem, and the proof of Theorem~\ref{thm:model}}
\label{sub:MTT}

The Seifert-type matrix introduced in Section~\ref{sub:matrix} is of a peculiar form, and we want an
ad-hoc matrix tree theorem to evaluate the minor yielding the Alexander polynomial (see also Remark~\ref{rem:MTT} below).
The resulting theorem is not overly original, and its proof follows standard methods (see e.g.~\cite{Cha82,K-L20}). However, as we have not been able to locate this statement in the literature, we include it in the present section together with its proof.

\medskip

Let
\[
A=\left(A_{ij}\right)_{1\le i,j\le m}
\]
be a square block-matrix with lines and columns indexed by~$\V=\bigsqcup_{i=1}^m \V_i$, and let us denote the index~$\u\in \V_i$ by~$(i,\u)$. We assume that each block
\[
A_{ij}=\left(-a_{(i,\u)(j,\v)}\right)_{\u\in \V_i,\v\in \V_j}
\]
satisfies
\begin{equation}
            \label{eq:A-sum=0}
            \sum_{\u\in \V_i}a_{(i,\u)(j,\v)}=0\text{ for all $\v\in \V_j$}\,,\qquad\sum_{\v\in \V_j}a_{(i,\u)(j,\v)}=0\text{ for all $\u\in \V_i$}\,.  
        \end{equation}

Pick one element~$\w_i$ in each~$\V_i$, and consider the submatrix~$A_\W$ obtained from~$A$ by removing all lines and columns corresponding to~$\W=\{\w_1,\dots,\w_m\}$.
The conditions~\eqref{eq:A-sum=0} ensure that the corresponding principal minor~$\det(A_\W)$ does not depend on the choice of~$\W$, and our aim is to find a combinatorial expansion for it.

To do so, let us interpret~$A$ as the weighted adjacency matrix of the oriented weighted graph~$\G$ with vertex-set~$\V$ and oriented weighted edge set~$\E$ given by the opposite of the off-diagonal coefficients of~$A$. We shall call an edge~$\e\in \E$ {\em colored\/} if it comes from a coefficient~$a_\e:=a_{(i,\u)(j,\v)}$ with~$i\neq j$, {\em black\/} if it comes from~$a_\e:=a_{(i,\u)(i,\v)}$ with~$\u\neq\v$, and write~$\G_i=(\V_i,\E_i)$ for the subgraph of~$\G$ with vertex set~$\V_i$ together with the corresponding black edges.

\begin{theorem}
    \label{thm:MTT}
With the hypotheses and notation above, we have
\[
\det(A_\W)=\sum_{\F\in\mathscr{F}_\W}(-1)^{\beta_0(\F)-m} \prod_{\e\in \F} a_\e\,,
\]
where~$\mathscr{F}_\W$ denotes the family of spanning subgraphs~$\F\subset \G$ satisfying the
following conditions:
\begin{enumerate}[(i)]
    \item $\F$ contains exactly one edge pointing towards each~$\v\in \V\setminus \W$, and no edge pointing towards any~$\w\in\W$;
    \item $\F$ has no cycle consisting only of black edges;
    \item each colored edge of~$\F$ is contained in a cycle of~$\F$;
\end{enumerate}
and~$\beta_0(\F)$ stands for the number of connected components of the graph~$\F$.

Equivalently, $\mathscr{F}_W$ can be defined as the subgraphs~$\F\subset \G$ with~$\vert \V\vert-\vert \W\vert$ edges, whose connected components consist of:
\begin{enumerate}[(i)]
    \item trees~$\Tr_1,\dots,\Tr_m$ with~$\Tr_i\subset \G_i$ containing~$\w_i$ and oriented away from it;
    \item $\beta_0(\F)-m$ connected components disjoint from~$\W$, each made of one oriented simple closed cycle containing at least one colored edge, together with black trees oriented away from the cycle.
\end{enumerate}
\end{theorem}

\begin{proof}
Expanding the determinant of~$A_\W$ over all permutations of~$\overline{\W}:=\V\setminus \W$, we get
\begin{align*}
    \det(A_\W)&=\sum_{\pi\in S(\overline{\W})}\varepsilon(\pi)\prod_{(i,\u)\in\overline{\W}}(-a_{(i,\u)\pi(i,\u)})\\
    &=\sum_{\pi\in S(\overline{\W})}\varepsilon(\pi)
    \prod_{\substack{(i,\u)\in\overline{\W}\text{ with}\\ \pi(i,\u)=(j,\v),\, i\neq j}}\!\!\!\!\!\!(-a_{(i,\u)(j,\v)})
    \prod_{\substack{(i,\u)\in\overline{\W}\text{ with}\\ \pi(i,\u)=(i,\v),\, \u\neq\v}}\!\!\!\!\!\!(-a_{(i,\u)(i,\v)})
    \prod_{\substack{(j,\v)\in\overline{\W}\text{ with}\\\pi(j,\v)=(j,\v)}}\!\!\!\!(-a_{(j,\v)(j,\v)})\,.
\end{align*}
By~\eqref{eq:A-sum=0}, the last product can be expressed as
\[
\prod_{\substack{(j,\v)\in\overline{\W}\\\pi(j,\v)=(j,\v)}}\sum_{\\u\neq\v}a_{(j,\u)(j,\v)}=\sum_{\sigma}\prod_j\prod_{(\u\v)\in\sigma^{(j)}}a_{(j,\u)(j,\v)}\,,
\]
with the sum over all~$\sigma=\bigsqcup_j\sigma^{(j)}\subset \E$ such that~$\sigma^{(j)}$ contains exactly one~$(\u\v)\in \E_j$ for each~$(j,\v)\in\overline{\W}$ such that~$\pi(j,\v)=(j,\v)$.
Writing~$\text{cy}(\pi)$ for the number of non-trivial cycles in the decomposition of~$\pi$ as a product of disjoint cycles, we conclude that~$\det(A_\W)$ is equal to
\[
\sum_{(\pi,\sigma)}(-1)^{\text{cy}(\pi)}
\Big(\prod_j\prod_{(\u\v)\in\sigma^{(j)}}a_{(j,\u)(j,\v)}\Big)\Big(\prod_i\prod_{\substack{\u\in \V_i\setminus\{\w_i\}\text{ with}\\\pi(i,\u)=(i,\v),\,\u\neq\v}}a_{(i,\u)(i,\v)}\Big)
\Big(\prod_{\substack{(i,\u)\in\overline{\W}\text{ with}\\\pi(i,\u)=(j,\v),\,i\neq j}}a_{(i,\u)(j,\v)}\Big)\,,
\]
the sum being over all~$\pi\in S(\overline{\W})$ and~$\sigma$ as above.

Note that each such~$(\pi,\sigma)$ contributes the product of the weights of the edges in
\[
\F(\pi,\sigma)=\sigma\cup\{((i,\u)\pi(i,\u))\in \E\mid\pi(i,\u)\neq (i,\u)\}\,,
\]
with different~$(\pi,\sigma)$ possibly yielding the same~$\F\subset \E$ (see below). By construction, for any such~$\F$, the indegree in~$\F$ of an arbitrary~$(j,\v)\in \V$ is equal to
\begin{equation}
\label{eq:degree}
    \#\{(i,\u)\in \V\mid ((i,\u)(j,\v))\in \F\}=\begin{cases}
			1 & \text{if $(j,\v)\in\overline{\W}$,}\\
            0 & \text{if $(j,\v)\in \W$.}
		 \end{cases}
\end{equation}
Therefore, such a subgraph~$\F$ consists in disjoint cycles that do not meet~$\W$ (these might come from~$\pi$ or from~$\sigma$), together with disjoint black trees oriented away from~$\W$ and away from the cycles (these come from~$\sigma$).

Assume that~$\F$ contains~$k\ge 0$ black cycles, together with~$\text{cy}(\F)$ cycles that are not completely black.
Each of these~$k$ cycles can be realized either by~$\pi$ or by~$\sigma$, while the remaining~$\text{cy}(\F)$ ones are all realized by~$\pi$. Writing~$c$ for the number of black cycles realized by~$\pi$, we get~$\text{cy}(\pi)=\text{cy}(\F)+c$, yielding
\[
\det(A_\W)=\sum_{(\pi,\sigma)}(-1)^{\text{cy}(\pi)}\prod_{\e\in \F(\pi,\sigma)}a_\e=\sum_\F(-1)^{\text{cy}(\F)}c_\F \prod_{\e\in \F}a_\e
\]
with~$c_\F=\sum_{c=0}^k(-1)^c\binom{k}{c}=(1-1)^k$ vanishing as soon as~$k>0$. As a consequence, the determinant boils down to the sum
\[
\det(A_\W)=\sum_{\F}(-1)^{\text{cy}(\F)} \prod_{\e\in \F} a_\e
\]
over all subsets~$\F\subset \E$ containing exactly one edge pointing towards each~$\v\in \V\setminus \W$ and no edge pointing towards any~$\w\in\W$ (by~\eqref{eq:degree}), having no black cycle (by the~$k=0$ condition), and such that each colored edge of~$\F$ is contained in a cycle of~$\F$ (since all the trees are black). Indeed, any such~$\F\subset \E$ is realized uniquely by~$\pi$
determined by the disjoint oriented cycles of~$\F$, and by~$\sigma$
given by~$\F$ without its cycles.

The final formula, together with the reformulation of~$\mathscr{F}_W$, follow from
interpreting~$\F\subset \E$ as a spanning subgraph~$(\V,\F)\subset (\V,\E)=\G$. Indeed, the number~$\beta_0(\F)$ of connected components of the graph~$\F$ and its number of (non-black) cycles~$\text{cy}(\F)=\beta_1(\F)$ are related to the Euler characteristic of~$\F$ via
\[
\beta_0(\F)-\text{cy}(\F)=\beta_0(\F)-\beta_1(\F)=\chi(\F)=\vert \V\vert-\vert \F\vert=m\,.
\]
This completes the proof.
\end{proof}

\begin{remark}
    \label{rem:MTT}
Instead of this new matrix-tree theorem, we could have used Chaiken's all-minors matrix-tree theorem~\cite{Cha82}. However, the resulting expansion is cumbersome and of little interest (apart from the~$m=1$ case where it coincides with the above result). In particular, the resulting combinatorial model
for~$\Delta_L$ does not behave well with respect to diagrammatic Murasugi sums.
\end{remark}

We are now ready to prove Theorem~\ref{thm:model}.

\begin{proof}[Proof of Theorem~\ref{thm:model}]
Let~$D$ be a connected diagram for an oriented link~$L$,
and let~$\G=(\V,\E,a)$ be the associated weighted oriented planar graph.
Consider the corresponding matrix~$M$, as defined in Section~\ref{sub:matrix}, and set
\[
A:=t^{1/2}M-t^{-1/2}M^\T\,.
\]
Observe that the lines and columns of~$A$ are indexed by~$\V$, and that each oriented edge~$\e\in\E$ of~$\G$ from~$\u$ to~$\v$ contributes the~$(\u,\v)$-coefficient equal to~$-a_\e$ in~$A$.
By~\eqref{eq:sum=0}, this matrix~$A$ satisfies~\eqref{eq:A-sum=0}.
In conclusion, the matrix~$A$ is nothing but the weighted oriented adjacency matrix of the weighted oriented graph~$\G$.

By Proposition~\ref{prop:Seifert-W}, for any choice of~$\W$,
the matrix~$M_\W$ is a Seifert matrix for~$L$. By definition of the Alexander-Conway polynomial, we have
\[
\Delta_L(t)=\det(t^{1/2}M_\W-t^{-1/2}M_\W^\T)=\det(A_\W)\,.
\]
Theorem~\ref{thm:model} now follows from Theorem~\ref{thm:MTT}.
\end{proof}

\subsection{The model for alternating links, and the Crowell-Murasugi theorem}
\label{sub:model-alt}

The combinatorial model from Theorem~\ref{thm:model} is valid for any link, but it takes a more natural form in the case of alternating links, and a much simpler form in the case of special alternating links.
Since the corresponding results are aimed at tackling the Fox conjecture, we state them in terms of the unnormalized Alexander polynomial evaluated at~$-t$.

\begin{figure}
    \centering
    \def\svgwidth{0.9\linewidth}
    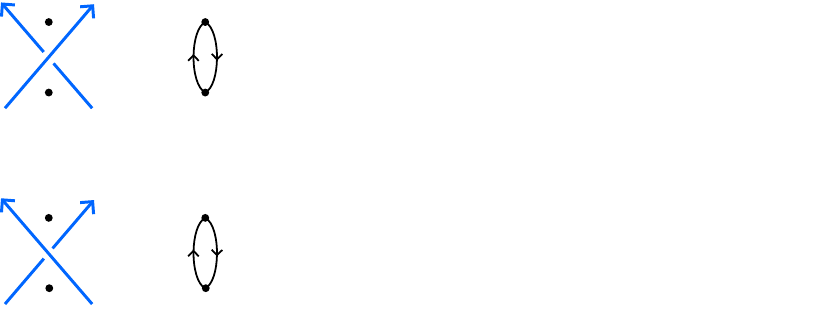
    \caption{The weights~$a'$ for alternating links, for black edges (left) and colored edges (right).}
    \label{fig:a'}
\end{figure}

To do so, recall the weighted oriented planar graph~$\G=(\V,\E,a)$ associated to a diagram~$D$.
Assuming that~$D$ is alternating, let~$\G'=(\V,\E,a')$ denote the same oriented planar graph~$(\V,\E)$, but with amended weights~$a'$ defined in Figure~\ref{fig:a'}. Note that the weights of black edges are now positive.

\begin{corollary}
    \label{cor:Alex-alt}
    Given a connected alternating diagram for a link~$L$, let~$\G=(\V,\E,a')$ be the oriented planar weighted graph defined in Figure~\ref{fig:a'}.
The Alexander polynomial of~$L$ satisfies
\begin{equation}
    \label{eq:model-alt}
\Delta_L(-t)=\sum_{\F\in\mathscr{F}_\W}(-1)^{\beta_0(F)-m} \prod_{\e\in \F} a'_\e\,,
\end{equation}
with~$\mathscr{F}_W$ as in Theorem~\ref{thm:model}.
\end{corollary}
\begin{proof}
Let~$D$ be a connected alternating diagram for~$L$,
and let~$M=\left(M_{ij}\right)_{1\le i,j\le m}$ be the associated matrix defined in Section~\ref{sub:matrix}.
By Proposition~\ref{prop:Seifert-W}, we have
\[
\Delta_L(-t)=\det(-tM_\W-M_\W^\T)=\det\left((-tM-M^\T)_\W\right)=\det(A_\W)
\]
for any choice of~$\W$, where we have set~$A:=-tM-M^\T$.

Since~$D$ is alternating, each domain~$D_i$ only contains crossings of the same sign, say~$\varepsilon_i$. Hence,
each block~$M_{ii}$ has off-diagonal coefficients of the same fixed sign~$-\varepsilon_i$ (and diagonal coefficients of sign~$\varepsilon_i$). Moreover, circles of type~II
join domains of opposite signs.
As a consequence, since~$D$ is alternating, the oriented tree
encoding the adjacency of these domains (recall Remark~\ref{rem:tree}) admits a bipartite structure given by the signs~$\varepsilon_i$.
Hence, multiplying by~$-1$ all the lines of the blocks~$M_{ii}$ with~$\varepsilon_i=-1$, we obtain a matrix~$A'=\left(A'_{ii}\right)_{1\le i,j\le m}$ that still can be used to compute~$\Delta_L(-t)$ (recall that the sign is now irrelevant), but whose off-diagonal coefficients in each block~$A'_{ii}$ is either~$-1$ or~$-t$.
More precisely, one can check that the corresponding coefficients are equal to the opposite of the weights~$a'$ defined in Figure~\ref{fig:a'}.
Since the matrix~$A'$ satisfies~\eqref{eq:A-sum=0}, the result
now follows from Theorem~\ref{thm:MTT}.
\end{proof}

The following corollary is immediate (see the proof of Corollary~\ref{cor:special}).
\begin{corollary}
    \label{cor:Alex-sp-alt}
    If~$D$ is a connected special alternating diagram for a link~$L$, then
\begin{equation}
\label{eq:special-alt}
    \Delta_L(-t)=\sum_{\Tr\in\mathscr{T}_\w}\prod_{\e\in \Tr} a'_\e\,,
\end{equation}
with~$\mathscr{T}_\w$ the family of spanning trees in~$\G$ oriented away from an arbitrary root~$\w\in \V$.\qed
\end{corollary}

\begin{figure}
    \centering
    \def\svgwidth{\linewidth}
        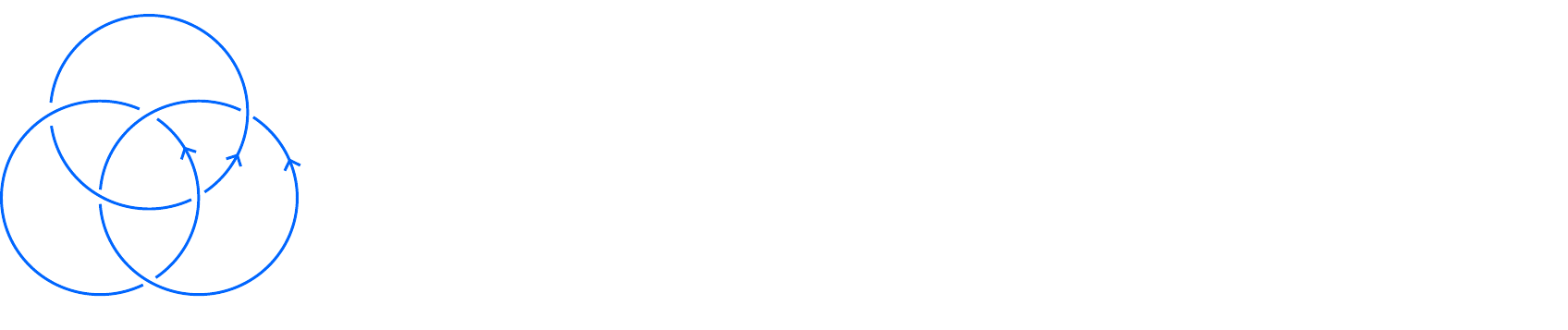
    \caption{An example of a cancellation in the combinatorial expansion for~$\Delta_L(-t)$.}
    \label{fig:Borromean}
\end{figure}

\begin{remark}
    \label{rem:positive}
    \begin{enumerate}
\item 
Recall from Remark~\ref{rem:model-compare}~(2) that if~$D$ is special alternating, then~\eqref{eq:special-alt} can be interpreted as a sum over unoriented spanning trees in the Tait graph of~$D$. It can then be checked that
one recovers the Murasugi-Stoimenow model~\cite{M-S03} (and hence the Boninger model~\cite{Bon26} as well) in this particular case.
Since the Murasugi-Stoimenow model is nothing but a specialization of the Kauffman model, one could argue that our model also agrees with the Kauffman model on special alternating links.
\item 
By Corollary~\ref{cor:Alex-sp-alt}, our model immediately yields the fact that the coefficients of~$\Delta_L$ alternate if~$L$ is a special alternating link.\footnote{More generally, as we shall see in Section~\ref{sec:conj},
it does so for alternating links obtained by diagrammatic Murasugi sums of length at most~2 of
special alternating links.} However, this model does not easily imply this fact for general alternating links, as the combinatorial expansion~\eqref{eq:model-alt} might yield cancellations. An example is given below.
\end{enumerate}
\end{remark}

\begin{example}
    \label{ex:Borromean}
Consider the diagram for the Borromean rings illustrated in Figure~\ref{fig:Borromean} (left). The associated graph~$\G$ is given next to it. For~$\W$ given by the two red vertices, the set~$\mathscr{F}_\W$ consists of:
\begin{itemize}
    \item 9 black subgraphs, contributing~$(t^2+t+1)^2$ to the sum~\eqref{eq:model-alt};
    \item 11 subgraphs containing colored edges, contributing~$2t^3+3t^2+2t$.
\end{itemize}
Overall, we get the result
\[
\Delta_L(-t)=t^4+4t^3+6t^2+4t+1=(t+1)^4\,.
\]
However, among those 11 colored subgraphs, 2 contribute negatively to the sum: the oriented cycle~$\F$ illustrated in Figure~\ref{fig:Borromean} (second from right) and its opposite, who both contribute~$-t^2$ to the sum as they satisfy~$\beta_0(\F)-m=1-2=-1$.
These are cancelled by 5 colored subgraphs contributing~$t^2$, one of which is illustrated in Figure~\ref{fig:Borromean} (right).
\end{example}

We record the following easy result for further use.
(Note that since~$\G$ is a so-called {\em alternating dimap\/}, this is a special case of~\cite[Lemma~4.3]{Hafner}, see also~\cite{Kal13}.)

\begin{lemma}
    \label{lem:tree}
Let~$D$ be special alternating, and let~$\G=(\V,\E,a')$ be the associated weighted graph.
For any~$\w\in\V$, there exists an oriented spanning tree~$\Tr$ (resp.~$\Tr'$) in~$\G$ oriented away from~$\w$ all of whose edges have weight~$t$ (resp.~$1$).
\end{lemma}
\begin{proof}
Since~$D$ is special, the graph~$\G$ is obtained from the Tait graph~$\mathsf{Tait}(D)$ of~$D$ by replacing each unoriented edge by two oppositely oriented edges (recall Remark~\ref{rem:model-compare}~(2)).
Moreover, since~$D$ is special alternating, the regions of~$\mathsf{Tait}(D)$ admit a checkerboard coloring such that the edges of~$\G$ around counterclockwise oriented black (resp.~white) regions of~$\mathsf{Tait}(D)$ have weight~$a'_\e=t$ (resp.~$a'_\e=1$).
As a consequence, for any~$\w\in\V$, every vertex~$\v\in\V$ can be reached from~$\w$ via an oriented path in~$\G$ consisting only of edges with weight~$t$ (resp.~$1$): this is given by an oriented path in~$\mathsf{Tait}(D)$ having only black (resp.~white) regions to its left. The existence of the trees~$\Tr,\Tr'$ now follows from breadth-first search: set~$\Tr$ (resp.~$\Tr'$) to be~$\{\e_\v\mid\v\in\V\setminus\{\w\}\}$, where~$\e_\v\in\E$ is the last edge in an oriented path of minimal length among oriented paths from~$\w$ to~$\v$ 
containing only edges of weight~$t$ (resp.~$1$).
\end{proof}

We conclude this section by showing that our model yields a very quick proof of the classical theorem of Crowell~\cite{Cro} and Murasugi~\cite{Mur-alt} for alternating links. (See also~\cite{Kin24} for another elementary proof of this result.)

\begin{theorem}[\cite{Cro,Mur-alt}]
\label{thm:C-M}
If~$F$ is the canonical Seifert surface constructed from a connected alternating diagram~$D$ for an oriented link~$L$ with~$\mu(L)$ components, then
\[
g(F)=g(L)=\frac{1}{2}\left(\spa(\Delta_L)+1-\mu(L)\right)\,.
\]  
\end{theorem}
\begin{proof}
The classical and elementary inequality~$g(L)\ge\frac{1}{2}\left(\spa(\Delta_L)+1-\mu(L)\right)$ holds for any link~$L$, and we need to show the equality in the case of a non-split alternating link~$L$.

Let~$D$ be a connected alternating diagram for~$L$. By~\eqref{eq:betti-F}, the first Betti number of the associated canonical Seifert surface~$F$ is given by
\[
2g(F)+\mu(L)-1=\beta_1(F)=\vert\V\vert-m\,,
\]
which is equal to the number of edges in each~$\F\in\mathscr{F}_\W$ appearing in~\eqref{eq:model-alt}.
Note that any negative contribution in~\eqref{eq:model-alt} comes from some~$\F$ containing colored edges, and the degree of the corresponding monomial satisfies~$0<\deg\left(\prod_{\e\in\F}a'_\e\right)<\vert\V\vert -m$. Indeed, a cycle which crosses some Seifert circle in one direction (say, with weight~$\pm t$)
needs to cross it back in the opposite direction (with weight~$\mp 1$).

For each~$1\le i\le m$, the graph~$\G_i$ is associated to a special alternating diagram. By Lemma~\ref{lem:tree}, there exist oriented spanning trees~$\Tr_i,\Tr_i'\in\mathscr{T}_{\w}(\G_i)$ such that each edge~$\e$ of~$\Tr_i$ (resp.~$\Tr'_i$) has weight~$t$ (resp.~$1$).
The subgraph~$\F$ (resp.~$\F'$) in~$\mathscr{F}_\W$ given by the disjoint union of the trees~$\Tr_i$ (resp.~$\Tr'_i$) yields a positive coefficient of degree~$\vert \V\vert-m$ (resp.~degree~$1$) in~\eqref{eq:model-alt}. Since there is no cancellation in these degrees, this implies the equality
\[
\spa(\Delta_L)=\vert \V\vert-m=2g(F)+\mu(L)-1\ge 2g(L)+\mu(L)-1
\]
and concludes the proof.
\end{proof}


\section{Diagrammatic Murasugi sum, and a new conjecture}
\label{sec:conj}

Since Conjectures~\ref{conj:Fox}--\ref{conj:positive} hold for special alternating links (see Proposition~\ref{prop:sp-alt} below) and any alternating link can be obtained via diagrammatic Murasugi sums of such links, it is natural to study the behavior of~$\Delta_L$ under this operation. This is the aim of Section~\ref{sub:sum}, where we start by recalling the necessary terminology, before using our model to address this question.
In Section~\ref{sub:conj}, we present our new conjecture and show that it implies Conjectures~\ref{conj:Fox} and~\ref{conj:H-M},
before presenting evidence for its validity in Section~\ref{sub:conj-arg}.

\subsection{The Alexander polynomial of a diagrammatic Murasugi sum}
\label{sub:sum}

We now recall the notion of {\em diagrammatic Murasugi sum\/}~\cite{Mur65},
following~\cite{azarpendar24} and assuming the terminology of Section~\ref{sub:model}.

Let~$D\subset S^2$ be a connected diagram for a link~$L$, and let~$C_1,\dots,C_{m-1}$ be the associated (disjoint oriented) Seifert circles of type~II.
Their complement in~$S^2$ consists of~$m\ge 1$ Seifert domains~$D_1,\dots,D_m$.
Given any crossing~$c$ of the diagram~$D$, at least two of the four\footnote{Two of them might coincide in the case of a non-reduced diagram.} regions adjacent to~$c$ belong to the same domain~$D_i$ (and if only two regions belong to~$D_i$, then the remaining two regions belong to
distinct domains); we say that~$c$ {\em belongs to\/}~$D_i$.

For each~$1\le i\le m$, let~$L_i$ be the link given by the diagram in~$D_i$ obtained by smoothing all the crossings along~$\partial D_i$ that do not belong to~$D_i$ (see Figure~\ref{fig:ex-sum} for examples). This is the {\em Murasugi decomposition\/} of~$L$, denoted by
\[
L=L_1\ast\cdots\ast L_m\,.
\]
Conversely, the link~$L$ is said to be obtained by {\em diagrammatic Murasugi sum\/} of~$L_1,\dots,L_m$.
Any (alternating) link is thus the diagrammatic Murasugi sum of special (alternating) links.

\begin{figure}
    \centering
    \def\svgwidth{0.9\linewidth}
    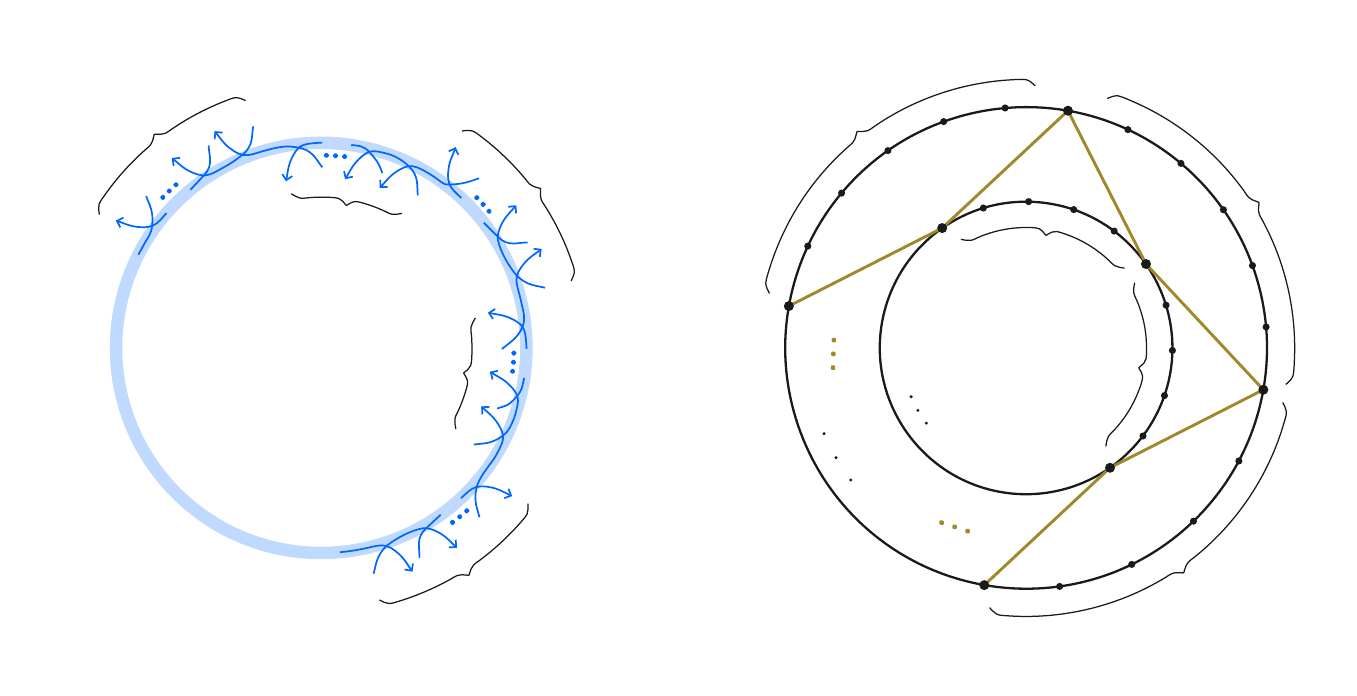
    \caption{Left: a diagram near a Seifert circle~$C$ defining a diagrammatic Murasugi sum of length~$\ell$. Right: the corresponding graph~$\G$, where multiple edges with total weight~0 do not appear (recall Remark~\ref{rem:mult-edge}).}
    \label{fig:length}
\end{figure}

Any type~II circle~$C$ is adjacent to two domains, say~$D_i$ (to its left) and~$D_j$ (to its right). Going once around~$C$, one encounters a positive number~$x_1$ of crossings that belong to~$D_i$, then~$y_1$ crossings that belong to~$D_j$, then~$x_2$ crossings belonging to~$D_i$, and so on, until eventually encountering~$y_\ell$ crossings belonging to~$D_j$ (see Figure~\ref{fig:length}, left).

\begin{terminology}[\cite{azarpendar24}]
    \label{ter:length}
The integer~$\ell$ is called the {\em length\/} of the diagrammatic Murasugi sum along the circle~$C$.
\end{terminology}

Note that a sum of length~$1$ is nothing but a connected sum,
while a sum of length~$0$ is a distant sum resulting in a vanishing Alexander polynomial. 

\begin{example}
   \label{ex:Murasugi-sum}
   The figure-eight knot can be obtained as a length~2 diagrammatic Murasugi sum of a positive and a negative Hopf link, while the Borromean rings are the length~3 sum of a right-hand and a left-hand trefoil. This is illustrated in Figure~\ref{fig:ex-sum}.
\end{example}

\begin{figure}
    \centering
    \def\svgwidth{0.7\linewidth}
    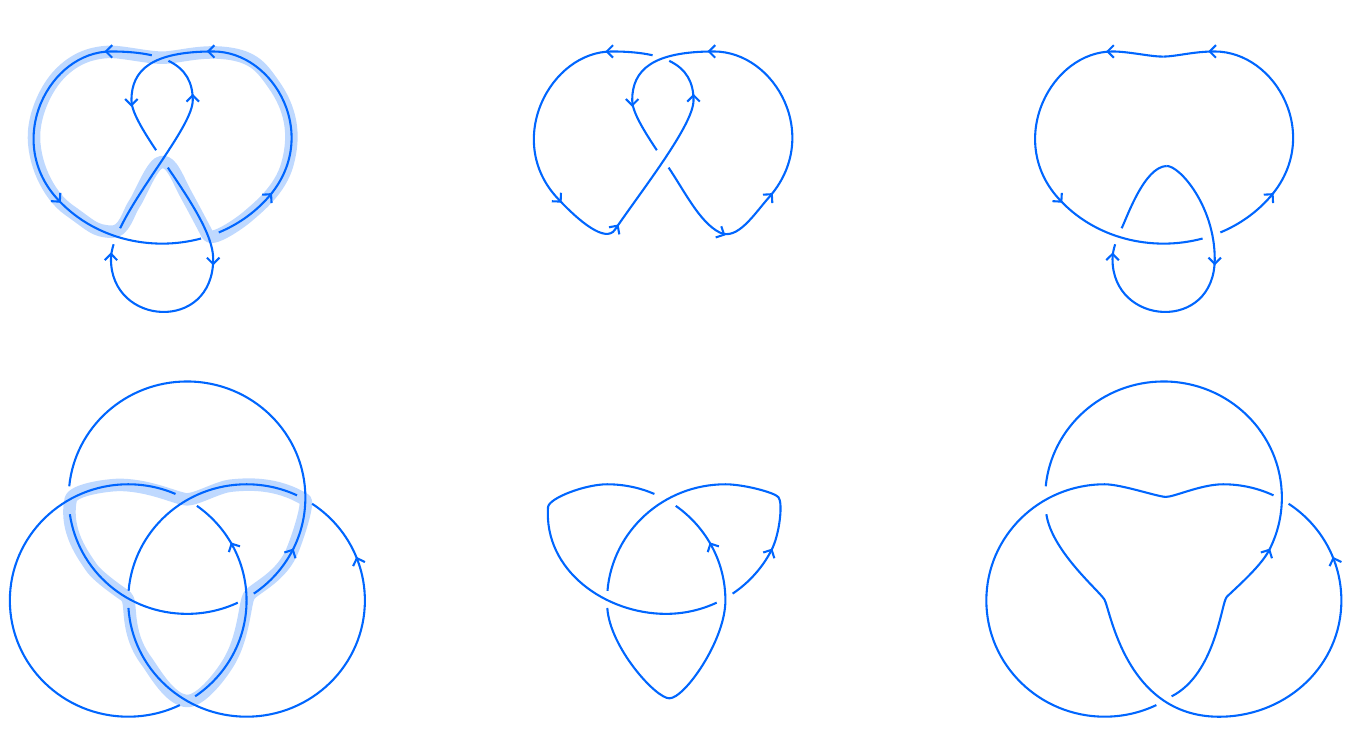
    \caption{Examples of diagrammatic Murasugi sums~$L=L_1\ast L_2$ of length~2 and~3.}
    \label{fig:ex-sum}
\end{figure}

Recall that one of our aims in coming up with a new model for~$\Delta_L$ was that it should behave well with respect to the 
diagrammatic Murasugi sum.
The success of this endeavour is made precise in the following results.
To state them, recall the notation and terminology of Section~\ref{sub:model}, and note that each colored edge of~$\G$ crosses a single Seifert circle of type~II (see Figure~\ref{fig:length}).

\begin{proposition}
    \label{prop:model-sum}
If~$L=L_1\ast L_2$ is the diagrammatic Murasugi sum of two links along a circle~$C$, then
\[
\Delta_L(t)=\Delta_{L_1}(t)\Delta_{L_2}(t)+\sum_{\F\in\mathscr{F}^C_\W}(-1)^{\beta_0(F)-m} \prod_{\e\in \F} a_\e\,,
\]
where~$\mathscr{F}^C_\W$ stands for the subset of~$\mathscr{F}_\W$ consisting of subgraphs~$\F$ containing at least one colored edge crossing~$C$.
\end{proposition}
\begin{proof}
Let~$\G$ (resp.~$\G_1,\G_2$) be the weighted oriented planar graphs associated to the diagram for~$L$ (resp.~$L_1,L_2$).
Note that~$\G$ is obtained from the disjoint union~$\G_1\sqcup\G_2$ by adding the colored edges crossing~$C$, as illustrated in Figure~\ref{fig:length}. As a consequence, for any choice of~$\W$, we have a decomposition
\[
\mathscr{F}_\W(\G)=\mathscr{F}_\W(\G_1\sqcup\G_2)\sqcup \mathscr{F}^C_\W(\G)
\]
and a canonical weight-preserving bijection
\[
\mathscr{F}_\W(\G_1\sqcup\G_2)\cong \mathscr{F}_{\W_1}(\G_1)\times\mathscr{F}_{\W_2}(\G_2)\,,
\]
where~$\W_i=\W\cap\V(\G_i)$.
The statement now follows from the obvious fact that the contribution~$(-1)^{\beta_0(F)-m} \prod_{\e\in \F} a_\e$ is multiplicative with respect to the disjoint union.
\end{proof}

Applying this proposition to the Murasugi decomposition, one immediately obtains the following result.

\begin{corollary}
    \label{cor:sum-model}
If~$L=L_1\ast\cdots\ast L_m$ denotes the Murasugi decomposition of a link~$L$, then
\[
\Delta_L(t)=\prod_{i=1}^m\Delta_{L_i}(t)+\sum_{\F\in\mathscr{F}^\text{col}_\W}(-1)^{\beta_0(F)-m} \prod_{\e\in \F} a_\e\,,
\]
where~$\mathscr{F}^\text{col}_\W$ stands for set of subgraphs~$\F\in\mathscr{F}_\W$ containing at least one colored edge.\qed
\end{corollary}

As another easy consequence, we obtain a straightforward proof of the following result from~\cite{azarpendar24}
(see also Section~\ref{sub:sums}).
Note that the original proof, which makes use of Kauffman's model, runs over~7 pages and only covers a special case.
(See also~\cite{MSV26} for a slightly
simpler proof using a dimer model obtained
from the Kauffman model.)

\begin{figure}
    \centering
    \def\svgwidth{0.9\linewidth}
    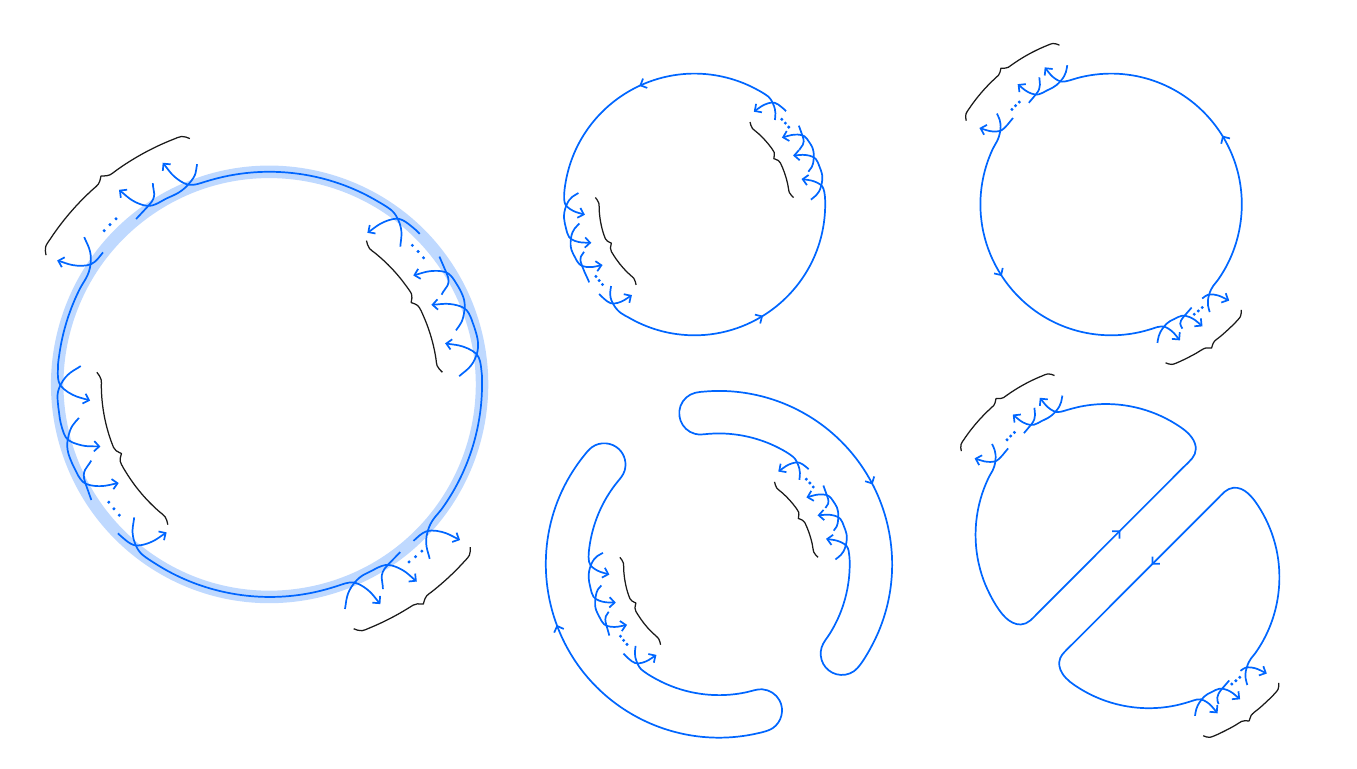
    \caption{A diagrammatic Murasugi sum~$L_1\ast L_2$ of length~2 (left), with the corresponding diagrams for~$L_1,L_2$ (top) and for~$\widetilde{L}_1,\widetilde{L}_2$ (bottom).}
    \label{fig:tilde}
\end{figure}

\begin{figure}
    \centering
    \def\svgwidth{0.9\linewidth}
    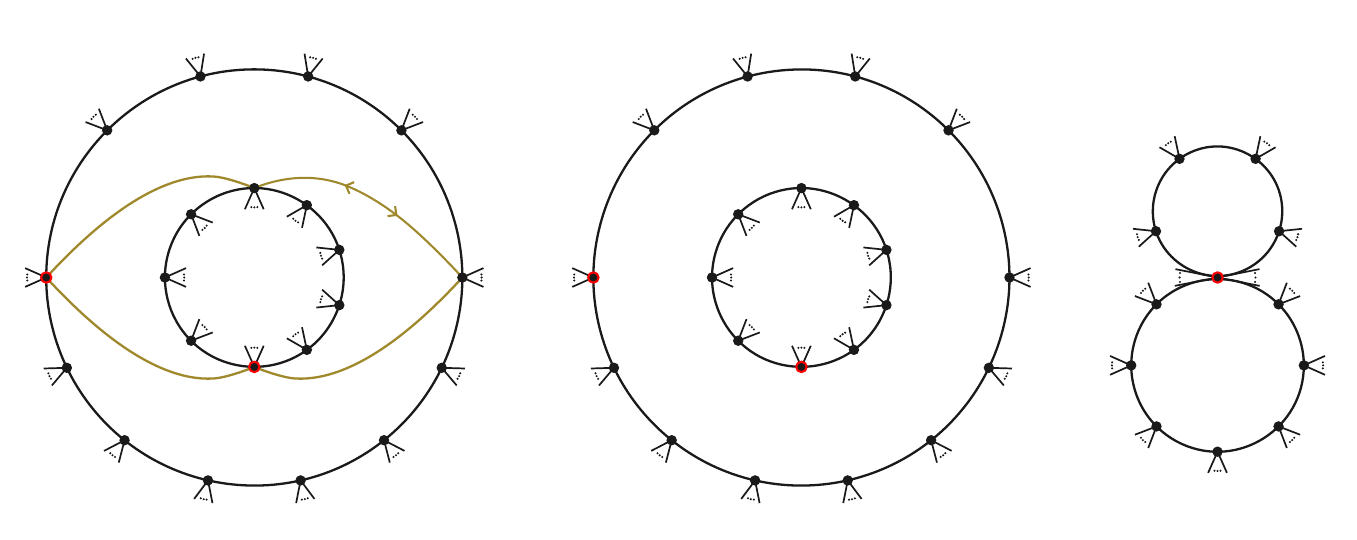
    \caption{Left: the graph~$\G$ in the neighborhood of a Seifert circle defining a sum of length~$2$. Middle: the associated graphs~$\G_1$ and~$\G_2$. Right: the graph~$\widetilde{\G}_2$.}
    \label{fig:sum-2}
\end{figure}

\begin{corollary}[\cite{azarpendar24}]
\label{cor:sum2}
If~$L=L_1\ast L_2$ is a diagrammatic Murasugi sum of length~2, then
\begin{equation}
    \label{eq:sum2}
    \Delta_{L}=\Delta_{L_1}\Delta_{L_2}+\Delta_{\widetilde{L}_1}\Delta_{\widetilde{L}_2}\,,
\end{equation}
where~$\widetilde{L}_1,\widetilde{L}_2$ are obtained from~$L_1,L_2$ as illustrated in Figure~\ref{fig:tilde}.
\end{corollary}
\begin{proof}
Let~$L=L_1\ast L_2$ be a diagrammatic Murasugi sum of length~$2$, and let~$D,D_1,D_2$ denote the corresponding diagrams.
Then, the graph~$\G$ associated to~$D$ is obtained via the disjoint union~$\G_1\sqcup\G_2$ of the graphs for~$D_1$ and~$D_2$ by adding~$2\ell=4$ pairs of oppositely oriented colored edges crossing the Seifert circle~$C$ along which this sum is performed: we refer to Figure~\ref{fig:length} for the general case, and to Figure~\ref{fig:sum-2} (left) for the~$\ell=2$ case. Choosing~$\W$ to contain the two end-vertices~$\w_1,\w_2$ of one of these pairs (in red in Figure~\ref{fig:sum-2}), we see that any~$\F\in\mathscr{F}^C_\W$ necessarily contains the two oppositely oriented colored edges~$\e,\overline\e$ disjoint from~$\W$. Since this cycle contributes~$(-1)(\pm t^{1/2})(\mp t^{-1/2})=1$ to the sum, we have a weight-preserving bijection
\[
\mathscr{F}^C_\W(\G)\cong\mathscr{F}_{\widetilde\W_1}(\widetilde{\G}_1)\times\mathscr{F}_{\widetilde\W_2}(\widetilde{\G}_2)\,,
\]
where~$\widetilde{\G}_i$ is obtained from~$\G_i$ by identifying~$\w_i$ with the end vertex~$\v_i$ of~$\e$ in~$\G_i$, and~$\widetilde{\W}_i$ is obtained from~$\W\cap\V(\G_i)$ by replacing~$\w_i$ with its class~$[\w_i]=[\v_i]$ (see Figure~\ref{fig:sum-2}, right). Since~$\widetilde{\G}_i$ coincides with the graph associated to the diagram~$\widetilde{D}_i$ for~$\widetilde{L}_i$, the statement now follows from Proposition~\ref{prop:model-sum}.
\end{proof}

\subsection{A new conjecture}
\label{sub:conj}

Once it is known that Conjecture~\ref{conj:log-concave} holds for
special alternating links~\cite{Hafner} and that the Alexander polynomial behaves in a controlled way with respect to diagrammatic Murasugi sums of length at most~2 (as in Corollary~\ref{cor:sum2}), it is not difficult to show that Conjectures~\ref{conj:Fox} and~\ref{conj:H-M} hold for alternating links whose Murasugi decomposition only involves
diagrammatic Murasugi sums of length at most~2~\cite{azarpendar24}.

The problem for extending this argument to arbitrary alternating links is that the Alexander polynomial
does not seem to behave in a controlled way with respect to diagrammatic Murasugi sum of length~$\ell\ge 3$ (see also Remark~\ref{rem:V-3}). More precisely, if~$L=L_1\ast L_2$ is an
alternating link given by such a sum, then there is no obvious way how to arrange~$\Delta_L-\Delta_{L_1}\Delta_{L_2}$ into sums
of terms exhibiting the trapezoidal property.
This is discussed in~\cite[Remark~2.25]{azarpendar24},
and is also the focus of~\cite[Section~6]{MSV26}.

The aim of the present section is to present what we believe to be a very natural (but still conjectural) answer to this question. To do so, let us first introduce some terminology.

\begin{terminology}
    \label{ter:complexity}
The {\em complexity\/} of a connected alternating diagram~$D$ is the integer
\[
\cpx(D)=\sum_C(\ell_C-1)\,,
\]
where the sum is over all type~II Seifert circles of~$D$ and~$\ell_C$ denotes the length of the diagrammatic Murasugi sum along~$C$.
The {\em complexity\/} of a non-split alternating link~$L$ is
\[
\cpx(L)=\min_D\{\cpx(D)\}\,,
\]
the minimum being taken over all connected alternating diagrams~$D$ for~$L$.
\end{terminology}

\begin{remark}
    \label{rem:cpx}
    \begin{enumerate}
\item Since~$D$ is connected and alternating, we have~$\ell_C\ge 1$ for all~$C$, so~$\cpx(L)$ is non-negative.
\item The complexity of~$D$ vanishes if and only it yields a connected sum of special alternating diagrams.
Therefore, a non-split alternating link~$L$ has complexity zero if and only if it is a connected sum of special alternating links.
Note that such a link might not be special
alternating, as demonstrated by the alternating knot~$3_1\#\overline{3}_1$
(see Figure~\ref{fig:Borr-L'}, right)
whose signature vanishes and is therefore
not special alternating.
\end{enumerate}
\end{remark}

Let us first focus on links of vanishing complexity.
We do not claim any novelty in the following statement, but we do include a proof to convince the reader
that our model, being simultaneously combinatorial
and geometric in nature,
\footnote{Combinatorial {\em \`a la\/} Kauffman-Murasugi-Stoimenow, and geometric {\em \`a la\/} Seifert.}
is indeed well suited to address these conjectures.

\begin{proposition}[{\cite{Hafner,Sto05}}]
\label{prop:sp-alt}
Conjectures~\ref{conj:Fox},~\ref{conj:log-concave},~\ref{conj:H-M} and~\ref{conj:positive} hold for alternating links with zero complexity.
\end{proposition}
\begin{proof}
Let us first focus on special alternating links.
For such links, our model recovers the Murasugi-Stoimenow model (recall Remark~\ref{rem:positive}~(1)), and two distinct proofs of Conjecture~\ref{conj:log-concave} via this model are available: the one of~\cite{kalman25} which used Lorentzian polynomials, and the one of~\cite{Gao-Yuan} which uses the Alexandroff-Fenchel inequality. We now sketch a third proof along the lines of~\cite{Hafner}.

Since~$D$ is special, the graph~$\G$ is an {\em alternating dimap\/}: a connected planar oriented graph such that, around each vertex, outgoing edges alternate with incoming edges.
Moreover, since~$D$ is special alternating, the edges around each counterclockwise oriented region of~$\G$ (which correspond to the~$\beta$-regions of~$D$) all have the same weight (either all~$a'_\e=1$ or all~$a'_\e=t$, recall Figure~\ref{fig:a'}), defining a bipartition of these regions. Let us consider variables~$\mathbf{x}=(x_{\u})_\u$ indexed by the~$\beta$-regions of~$D$ and set
\[
M_D(\mathbf{x})=\sum_{\Tr\in\mathscr{T}_\w}\prod_{\u}x_\u^{a_\u(\Tr)}\,,
\]
where~$\mathscr{T}_\w$ stands for the set of oriented spanning trees in~$\G$ oriented away from an arbitrary root~$\w\in\V$ and~$a_\u(\Tr)$ is the number of oriented edges of~$\Tr$ in the boundary of the~$\beta$-region~$\u$. By~\cite[Theorem~4.1]{Hafner}, which easily follows from earlier work of K\'alm\'an~\cite{Kal13} and Br\"and\'en-Huh~\cite{branden2020lorentzian},
the polynomial~$M_D(\mathbf{x})$ is denormalized Lorentzian.
By~\eqref{eq:special-alt}, we have
\[
\Delta_L(-t)=M_D(t,\dots,t,1,\dots,1)\,,
\]
where the variable~$x_\u$ is set to~$t$ or~$1$ according to the bipartition of~$\beta$-regions. In particular, the homogenization of~$\Delta_L(-t)$ is denormalized Lorentzian, a statement which is equivalent to Conjecture~\ref{conj:log-concave}.

The Alexander polynomial being
multiplicative under connected sum,
and the convolution of log-concave non-negative sequences with non internal zero 
being also log-concave~\cite[Proposition~2]{Sta}, Conjecture~\ref{conj:log-concave} (and therefore Conjecture~\ref{conj:Fox})
holds for connected sums of special alternating links.

We now turn to Conjecture~\ref{conj:H-M}, first assuming~$L$ to be special alternating. In such a case, a Seifert matrix associated to
the canonical Seifert surface~$F$ (e.g.~the matrix~$M_\W$ by Proposition~\ref{prop:Seifert-W}) is easily shown to be definite (see e.g.~\cite[Lemma~4]{Kin24} for the elementary argument, and Section~\ref{sub:special} for a related discussion). As a consequence,
the signature~$\sigma(L)$ of~$L$ satisfies
\[
\vert\sigma(L)\vert=\beta_1(F)=\spa(\Delta_L)=d\,,
\]
where we have used (the special alternating case of) Theorem~\ref{thm:C-M} in the second equality. Since~$i_0\ge 0$, the inequality~\eqref{eq:HM} holds trivially for special alternating links.
Since both integers~$d=\spa(\Delta_L)$ and~$\sigma(L)$ appearing in this inequality are additive with respect to connected sum,
one easily checks that~\eqref{eq:HM} is preserved by this operation
(see~\cite[Lemma~3.10]{azarpendar24}).
Therefore, Conjecture~\ref{conj:H-M} holds
for connected sums of special alternating links.

We finally come to Conjecture~\ref{conj:positive}.
First note that an alternating link which is positive
is necessarily special alternating.
As first proved by
Stoimenow~\cite{Sto05}, if~$L$ is special alternating, then all the roots of~$\Delta_L$ lie on the unit circle, a fact which easily implies Conjecture~\ref{conj:positive}. In Section~\ref{sub:special} below, we give a new and simpler proof of this fact using the Seifert model.
\end{proof}

\begin{figure}
    \centering
    \def\svgwidth{0.8\linewidth}
    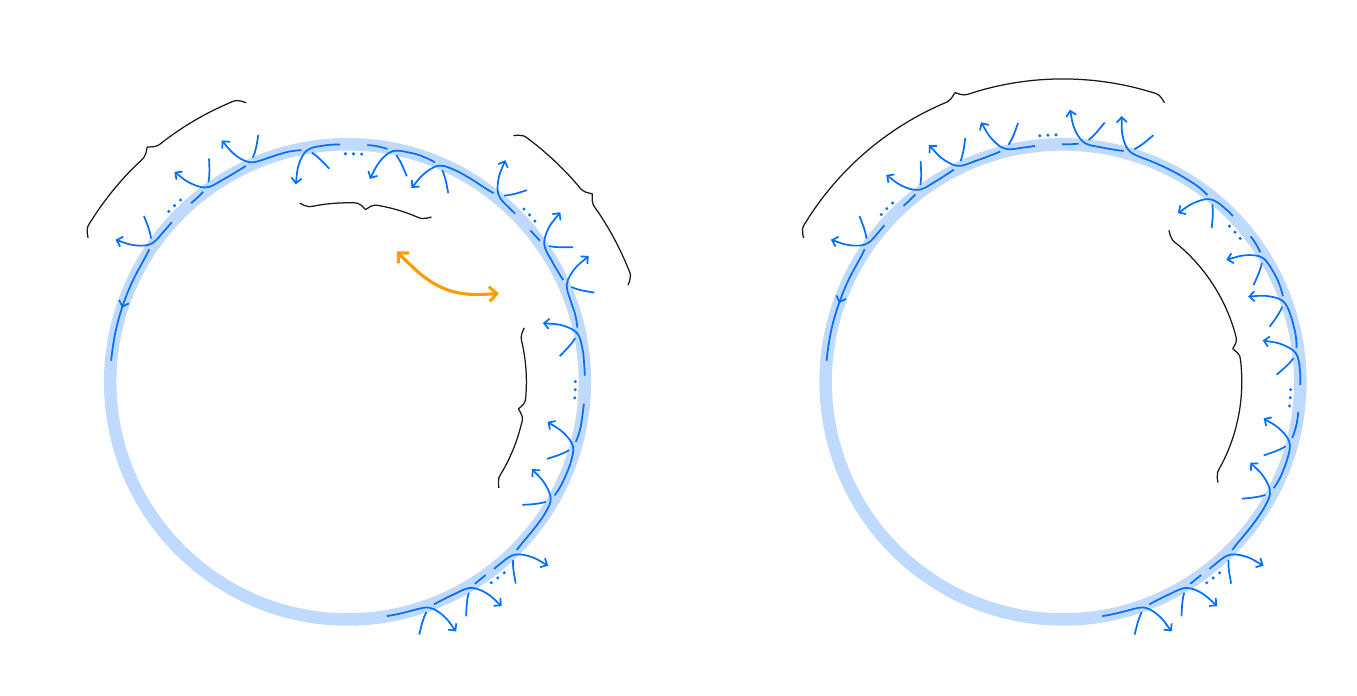
    \caption{The diagram~$D'$ is obtained from the  diagram~$D$ by swapping two adjacent sequences of crossings along a Seifert circle~$C$ of length~$\ell\ge 2$.}
    \label{fig:L'}
\end{figure}

Now, let~$L$ be an alternating link of positive complexity, and fix a diagram~$D$ for~$L$ realizing~$\cpx(L)>0$.
Since this complexity is positive,~$D$ contains at least one type~II Seifert circle~$C$ of length~$\ell\ge 2$. Choose such a circle, and consider a link~$L'$ given by a diagram~$D'$ obtained from~$D$ by swapping two adjacent sequences of crossings along~$C$ as illustrated in Figure~\ref{fig:L'}.

In general, there are many choices for this link~$L'$, depending on the diagram~$D$, on the circle~$C$, and on the pairs of adjacent sequences of vertices to be swapped. However, we have the following result for any such~$L'$. Here,~$\Delta\in\Z[t^{\pm 1/2}]$ stands for the Alexander-Conway polynomial and~$\vert\Delta\vert\in\Z_{\ge 0}[t^{\pm 1/2}]$ for the polynomial obtained from~$\Delta$ by taking the absolute values of its coefficients.

\begin{lemma}
\label{lem:L'}
If~$L$ is an alternating link with positive complexity, then any~$L'$ obtained from~$L$ as above satisfies the following properties.
\begin{enumerate}[(i)]
\item The links~$L$ and~$L'$ can be obtained by diagrammatic Murasugi sums of the same special alternating links.
\item The signatures~$\sigma(L')$ and~$\sigma(L)$ coincide.
\item The polynomials~$\Delta_{L'}$ and~$\Delta_{L}$ have same span, same coefficients of extremal degrees, and satisfy~$\vert\Delta_L\vert-\vert\Delta_{L'}\vert=\omega(\Delta_L(-t)-\Delta_{L'}(-t))$ for some~$\omega\in\{\pm 1,\pm i\}$.
\item The complexities of~$L$ and~$L'$ satisfy~$\cpx(L')<\cpx(L)$.
\end{enumerate}
\end{lemma}
\begin{proof}
The first point is obvious, as the diagrams of the special alternating components of~$D$ are not altered by the transformation from~$D$ to~$D'$.
Since the signature is additive under Murasugi sums of alternating links (see~\cite[Theorem~5.4]{Mur65}), the second point follows from the first.

Since the alternating diagrams~$D$ and~$D'$ have the same number~$\vert\V\vert$ of~$\alpha$-regions and~$m$ of special components, equality~\eqref{eq:betti-F} implies that the corresponding canonical Seifert surfaces have same first Betti number~$\beta_1(F)=\beta_1(F')$. By the Crowell-Murasugi theorem (Theorem~\ref{thm:C-M}), this is equal to the span of the Alexander polynomial, showing the first part of~(iii).
To check the second part of~(iii), note from the proof of Theorem~\ref{thm:C-M} that the coefficients of~$\Delta_L$ of extremal degrees only depend on the subgraphs~$\G_i$, i.e.~on the special components of~$L$; the claim hence follows from~(i).
To check the last part of~(iii), observe that if~$V$ stands for a Seifert matrix corresponding to the canonical Seifert surface~$F$ (e.g.~$V=M_\W$ by Proposition~\ref{prop:Seifert-W}), then~$\det(V)\neq 0$ by the Murasugi-Crowell theorem. Furthermore, setting~$\omega=i^{-\beta_1(F)}\sgn(\det(V))\in\{\pm 1,\pm i\}$, we get
\[
\omega\Delta_L(-t)=\omega\det((-t)^{1/2}V-(-t)^{-1/2}V^\T)=\sgn(\det(V))\det(t^{1/2} V+t^{-1/2}V^\T)=\vert\Delta_L\vert
\]
since the coefficients of~$\Delta_L(-t)$ all have the same sign~\cite{Cro,Mur58}. Since~$\beta_1(F)=\beta_1(F')$ (the span of~$\Delta_L$ and of~$\Delta_{L'}$) and~$\det(V)=\det(V')$ (the extremal coefficients of~$\Delta_L$ and of~$\Delta_{L'}$),
we have~$\omega\Delta_{L'}(-t)=\vert\Delta_{L'}\vert$ for the same~$\omega\in\{\pm1,\pm i\}$. This implies the last part of~(iii).

Finally, the definition the complexity together with the construction of~$L'$ yield
\[
\cpx(L')\le \cpx(D')=\cpx(D)-1=\cpx(L)-1\,,
\]
showing~(iv) and concluding the proof.
\end{proof}

We are now ready to state our conjecture, where~$\Delta_L\in\Z[t^{\pm 1/2}]$ stands for the Alexander-Conway polynomial of~$L$. Note that by the third point of Lemma~\ref{lem:L'},
we know that the span of~$\vert\Delta_L\vert-\vert\Delta_{L'}\vert$ is at most equal to~$\spa(\Delta_L)-2=\spa(\Delta_{L'})-2$.

\begin{conjecture}
    \label{conj:new}
If~$L$ is alternating but not a connected sum of special alternating links, then there exists~$L'$ as above such that the coefficients of~$\vert\Delta_L\vert-\vert\Delta_{L'}\vert$ form a trapezoidal sequence of length~$\spa(\Delta_{L})-2$.
\end{conjecture}

Before giving arguments in favor of the validity of this conjecture, let us show how it implies Conjectures~\ref{conj:Fox} and~\ref{conj:H-M}.

\begin{proposition}
    \label{prop:conj-new}
Conjecture~\ref{conj:new} implies Conjectures~\ref{conj:Fox} and~\ref{conj:H-M}. 
\end{proposition}
\begin{proof}
We proceed by induction on the complexity of a non-split alternating link. The base case being settled by Proposition~\ref{prop:sp-alt}, let us consider a link~$L$ of positive complexity and assume Conjectures~\ref{conj:Fox} and~\ref{conj:H-M} to hold for links of complexity~$<\cpx(L)$.

By Conjecture~\ref{conj:new}, there exists~$L'$ such that the coefficients of~$\vert\Delta_L\vert-\vert\Delta_{L'}\vert$ form a trapezoidal sequence of length~$\spa(\Delta_{L'})-2=:d'-2$.
Since~$\cpx(L')<\cpx(L)$ (Lemma~\ref{lem:L'}~(iv)), the coefficients of~$\vert\Delta_{L'}\vert$ form a trapezoidal sequence of length~$d'$; we denote by~$0\le i'_0\le d'/2$ the index as in~\eqref{eq:trap}. 
Since~$\vert\Delta_L(t^{-1})\vert=\vert\Delta_L(t)\vert$ and~$\vert\Delta_{L'}(t^{-1})\vert=\vert\Delta_{L'}(t)\vert$, both sequences are symmetric and centered at~0. Since the lengths of these sequences differ by~2, this implies that their sum~$\vert\Delta_L\vert$ is also trapezoidal, with index~$i_0\ge i'_0$. By Lemma~\ref{lem:L'}, its length is~$d:=\spa(\Delta_L)=\spa(\Delta_{L'})=d'$ and we furthermore have~$\sigma(L)=\sigma(L')$. By induction, we have
\[
\left\lfloor\frac{d-2i_0+1}{2}\right\rfloor\le\left\lfloor\frac{d'-2i'_0+1}{2}\right\rfloor\le\left\lfloor \frac{|\sigma(L')|+1}{2}\right\rfloor=\left\lfloor \frac{|\sigma(L)|+1}{2}\right\rfloor\,,
\]
concluding the proof.
\end{proof}

\begin{remark}
    \label{rem:trapezium}
We wish to highlight the (slightly hidden) geometric nature of this proof.
Given an alternating link~$L$ with Murasugi decomposition~$L=L_1\ast\cdots\ast L_m$,
Conjecture~\ref{conj:new} allows to
decompose the symmetric and centered trapezium corresponding to~$\vert\Delta_L\vert$ as the sum of at most~$1+\cpx(L)$ symmetric and centered trapeziums with the following properties.
\begin{enumerate}[$\bullet$]
\item The first trapezium (starting from the bottom) corresponds to~$\vert\Delta_{L_1}\vert\cdots\vert\Delta_{L_m}\vert$ and has the same base-length as the original trapezium of~$\vert\Delta_L\vert$.
\item The~$j^\text{th}$ trapezium has base-length~$2(j-1)$ units smaller than the base of the first trapezium.
\item All trapeziums have top-length bounded above by the {\em same\/} integer~$\left\lfloor \frac{|\sigma(L)|+1}{2}\right\rfloor$.
\end{enumerate}
\end{remark}

\subsection{Evidence towards Conjecture~\ref{conj:new}}
\label{sub:conj-arg}

We now present arguments in favor of the validity of Conjecture~\ref{conj:new}.

\begin{proposition}
    \label{prop:conj-sum-2}
    Conjecture~\ref{conj:new} holds for alternating links whose Murasugi decomposition involves diagrammatic Murasugi sums of length at most~2.
\end{proposition}
\begin{proof}
Let~$L$ be a non-split alternating link
of positive complexity, admitting an alternating diagram~$D$ whose~$m-1\ge 1$ type~II Seifert circles have length at most~2. Since~$\cpx(L)>0$, there exists a circle of length equal to~$2$.
Choose an arbitrary such circle~$C$, write~$L=L_1\ast L_2$ for the corresponding Murasugi sum, and consider the\footnote{
Since~$\ell=2$, all swaps along~$C$ yield the same result.
}
link~$L'$ given by the diagram~$D'$ obtained from~$D$ by swapping the sequences of vertices along~$C$ as illustrated in Figure~\ref{fig:L'}.
Observe that~$L'$ is now a length~1 Murasugi sum of~$L_1$ and~$L_2$, i.e.~the connected sum~$L_1\#L_2$.
By Lemma~\ref{lem:L'}~(iii) and Corollary~\ref{cor:sum-2}, we hence get
\[
\vert\Delta_L\vert-\vert\Delta_{L'}\vert=\omega(\Delta_L(-t)-\Delta_{L'}(-t))=\omega(\Delta_L(-t)-\Delta_{{L}_1}(-t)\Delta_{{L}_2}(-t))
=\omega\Delta_{\widetilde{L}_1}(-t)\Delta_{\widetilde{L}_2}(-t)\,,
\]
with
\[
\omega=:\omega(L)=i^{-\beta_1(F)}\sgn(\det(V))\in\{\pm 1,\pm i\}
\]
as in the proof of Lemma~\ref{lem:L'}.
In particular, if~$F_1,F_2,\widetilde{F}_1,\widetilde{F}_2$ denote the canonical Seifert surfaces for~$L_1,L_2,\widetilde{L}_1,\widetilde{L}_2$, respectively, Theorem~\ref{thm:C-M} now implies
the claimed equality
\begin{align*}
\spa\left(\vert\Delta_L\vert-\vert\Delta_{L'}\vert\right)&=\spa(\Delta_{\widetilde{L}_1})+\spa(\Delta_{\widetilde{L}_2})=\beta_1(\widetilde{F}_1)+\beta_1(\widetilde{F}_2)
=(\beta_1(F_1)-1)+(\beta_1(F_2)-1)\\
&=
(\spa(\Delta_{L_1})-1)+(\spa(\Delta_{L_2})-1)=\spa(\Delta_L)-2\,.
\end{align*}

Next, observe that~$(-1)^m\sgn(\det(V))$ is equal to the product of the signs of the~$m$ special components of~$L$: this follows from the aforementioned fact that~$V$ is negative-definite (resp.~positive-definite) for a positive (resp.~negative) special alternating link.
As a consequence, since~$\beta_1(F)=\beta_1(F_1)+\beta_1(F_2)$, the fourth root of unity~$\omega(L)$ is multiplicative under Murasugi sum,
i.e.~satisfies~$\omega(L)=\omega(L_1)\omega(L_2)$.
Similarly, since~$\beta_1(F_i)=\beta_1(\widetilde{F}_i)+1$, one can check the equality~$\omega(L_1)\omega(L_2)=\omega(\widetilde{L}_1)\omega(\widetilde{L}_2)$.
As a consequence, we have
\begin{equation}
\label{eq:sum-2-conj}    
\vert\Delta_L\vert-\vert\Delta_{L'}\vert=\omega(L)\Delta_{\widetilde{L}_1}(-t)\Delta_{\widetilde{L}_2}(-t)=\omega(\widetilde{L}_1)\Delta_{\widetilde{L}_1}(-t)\;\omega(\widetilde{L}_2)\Delta_{\widetilde{L}_2}(-t)=\vert\Delta_{\widetilde{L}_1}\vert \cdot\vert\Delta_{\widetilde{L}_2}\vert\,.
\end{equation}
Note that~$L',\widetilde{L}_1$ and~$\widetilde{L}_2$ are alternating links of complexity~$<\cpx(L)$, with Murasugi decompositions involving type~II circles of length at most~2.
The statement hence follows by induction on~$\cpx(L)\ge 0$,
using the validity of Fox's conjecture for links of zero complexity as the base case and~\eqref{eq:sum-2-conj}
for the induction step.
\end{proof}

 The following result, originally due to~\cite{azarpendar24}, is now an immediate consequence of Propositions~\ref{prop:conj-new} and~\ref{prop:conj-sum-2}.

\begin{corollary}[\cite{azarpendar24}]
    \label{cor:sum-2}
 Conjectures~\ref{conj:Fox} and~\ref{conj:H-M} hold for alternating links whose Murasugi decomposition involves diagrammatic Murasugi sums of length at most~2.  \qed
\end{corollary}

We now check the validity of Conjecture~\ref{conj:new} on an elementary example involving a Murasugi sum of length~3. 

\begin{figure}
    \centering
    \def\svgwidth{0.9\linewidth}
    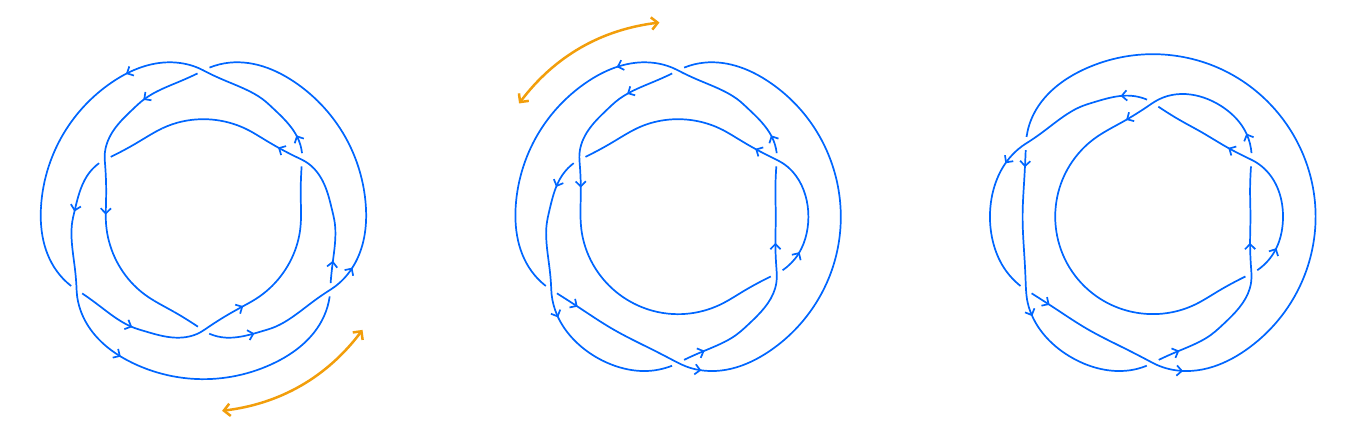
    \caption{The Borromean rings~$L$, the associated knot~$L'=6_3$, and the final knot~$L''=3_1\#\overline{3}_1$.}
    \label{fig:Borr-L'}
\end{figure}

\begin{example}
    \label{ex:Borr-L'}
Consider the diagram for the Borromean rings~$L$ given by the diagrammatic Murasugi sum of length~3 of the trefoil~$3_1$ and its mirror~$\overline{3}_1$, see Figure~\ref{fig:ex-sum}.
Swapping crossings as illustrated in Figure~\ref{fig:Borr-L'}, we get the knot~$L'=6_3$, and swapping once again leads to the connected sum~$L''=3_1\#\overline{3}_1$.
Since
\[
\Delta_L=t^{-2}-4t^{-1}+6-4t+t^2\,,\quad\Delta_{L'}=t^{-2}-3t^{-1}+5-3t+t^2\,,\quad\Delta_{L''}=t^{-2}-2t^{-1}+3-2t+t^2\,,
\]
the successive differences yield the trapezoidal sequences of coefficients
\[
\vert\Delta_L\vert-\vert\Delta_{L'}\vert=t^{-1}+1+t\quad\text{and}\quad \vert\Delta_{L'}\vert-\vert\Delta_{L''}\vert=t^{-1}+2+t\,.
\]
\end{example}

Note that this example can be generalized to Murasugi sums of arbitrary length~$\ell\ge 1$ by considering
the closure of the~$3$-strand braid~$(\sigma_1^{-1}\sigma_2)^\ell$.
We have checked numerically the validity of Conjecture~\ref{conj:new}
on this family for all~$\ell\le 100$.
We have also checked Conjecture~\ref{conj:new} on a randomly chosen~$58$-crossing link with~$5$ components involving a Murasugi sum of length~$6$, and whose Alexander polynomial
has span~$42$.

The following example might be more convincing, as it already appears in the literature.

\begin{example}
    \label{ex:dimer}
Consider the 2-component alternating link~$L$ depicted in~\cite[Figure~11]{MSV26}. It is a length~3 sum of two special alternating links, and has Alexander polynomial
\[
14t^{-9/2}-108t^{-7/2}+395t^{-5/2}-882t^{-3/2}+1302t^{-1/2}-1302t^{1/2}+882t^{3/2}-395t^{5/2}+108t^{7/2}-14t^{9/2}\,.
\]
A good part of~\cite[Section~6]{MSV26} is devoted to trying to group these terms in blocks which are trapezoidal.
We randomly picked a link~$L'$ among the~6 possible choices and computed its Alexander polynomial: it is equal to
\[
14t^{-9/2}-88t^{-7/2}+276t^{-5/2}-552t^{-3/2}+769t^{-1/2}-769t^{1/2}+552t^{3/2}-276t^{5/2}+88t^{7/2}-14t^{9/2}\,.
\]
The difference~$\vert\Delta_L\vert-\vert\Delta_{L'}\vert$ yields
\[
20t^{-7/2}+119t^{-5/2}+330t^{-3/2}+533t^{-1/2}+533t^{1/2}+330t^{3/2}+119t^{5/2}+20t^{7/2}
\]
of the expected span, and the corresponding sequence is indeed trapezoidal (actually, log-concave). Since~$L'$ is now a Murasugi sum of length~2, we know from Proposition~\ref{prop:conj-sum-2} that the same is true for any difference of the form~$\vert\Delta_{L'}\vert-\vert\Delta_{L''}\vert$. As a consequence, our approach yields a natural decomposition of~$\vert\Delta_L\vert$ into a sum of three trapezoidal sequences.
\end{example}

\begin{figure}
    \centering
    \def\svgwidth{0.6\linewidth}
    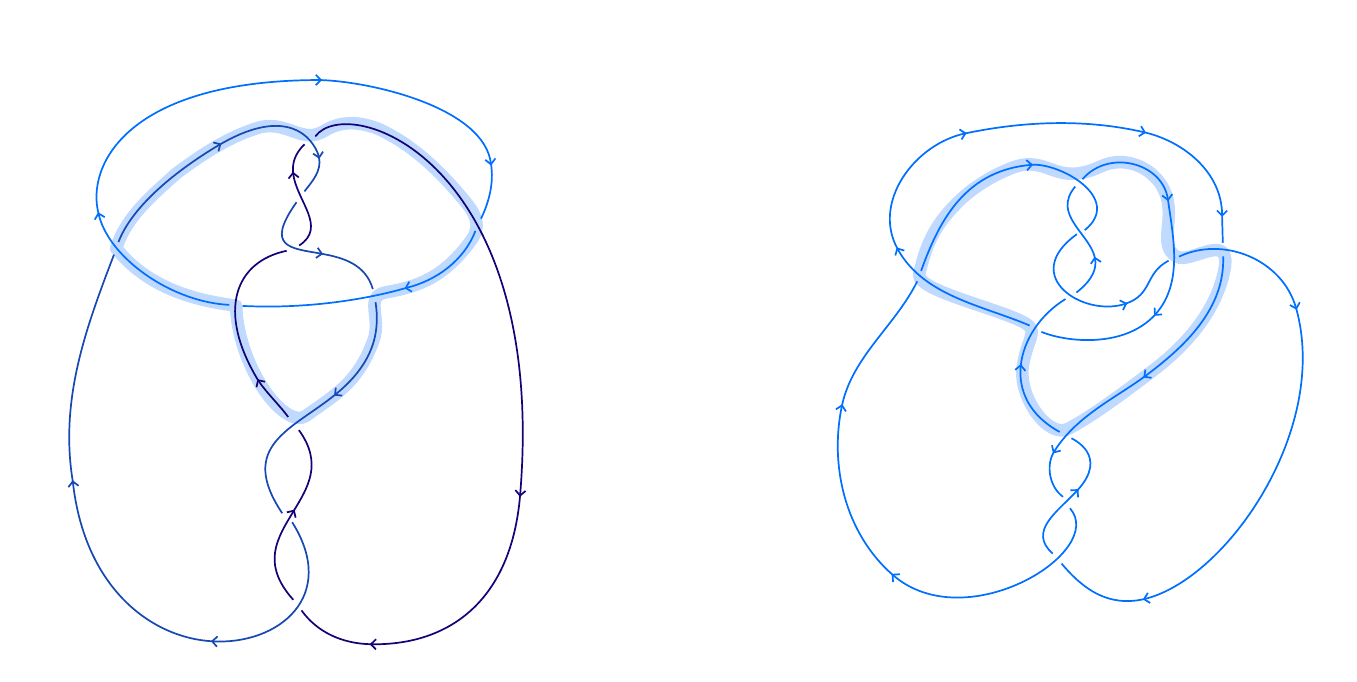
    \caption{A counter-example to a stronger form of Conjecture~\ref{conj:new}.}
    \label{fig:c-ex}
\end{figure}

These examples might lead us to believe a stronger form of Conjecture~\ref{conj:new} to be true, where the statement holds for every choice of~$L'$. This is not the case, as demonstrated by the following example.

\begin{example}
    \label{ex:c-ex}
Consider the~3-component alternating link~$L$ illustrated in Figure~\ref{fig:c-ex} (left), which appears as~$L10a140$ in \href{https://knotinfo.org/linkinfo/search-general.php}{LinkInfo}~\cite{linkinfo}.
It is a length~3 Murasugi sum of~$5_2$ and~$\overline{5}_2$, and has Alexander polynomial
\[
\Delta_L(t)=4t^{-2}-16t^{-1}+24-16t+4t^2\,.
\]
One can find an associated link~$L'$ yielding~$\vert\Delta_L\vert-\vert\Delta_{L'}\vert=2t^{-1}+3+2t$, so Conjecture~\ref{conj:new} does hold for~$L$.
However, the link~$L'$ illustrated in Figure~\ref{fig:c-ex} (right), also known as the knot~$10_{33}$, has Alexander polynomial
\[
\Delta_{L'}(t)=4t^{-2}-16t^{-1}+25-16t+4t^2\,.
\]
The resulting difference~$\vert\Delta_L\vert-\vert\Delta_{L'}\vert=-1$ does not have the expected span of~2, and is not even positive.
\end{example}


\section{On the Seifert model}
\label{sec:Seifert}

The goal of this last section is to show how the ``good-old''
Seifert model can be surprisingly powerful.
In Section~\ref{sub:sums}, we give an additional very easy proof of~\eqref{eq:sum2}
using nothing but the classical definition of the Alexander-Conway polynomial via Seifert matrices.
Then, in Section~\ref{sub:special}, we use this same tool to give a streamlined proof of the known fact that the sequence of coefficients of the Conway polynomial of
a positive alternating link is strongly log-concave.

\subsection{Seifert matrices of Murasugi sums}
\label{sub:sums}

As already explained, the log-concavity of the coefficients of the Alexander polynomial is very well-understood in the special alternating case; as any alternating link can be obtained via diagrammatic Murasugi sums of such links, it might be enough to understand the behavior of this invariant under this operation in order to settle the Fox conjecture. This program has been achieved via Equation~\eqref{eq:sum2} for Murasugi sums of length (at most)~2,
with the published proofs of this equality using the Kauffman state sum model (see~\cite{azarpendar24,MSV26}).
While the use of this combinatorial model is very natural when trying to harness Lorentzian polynomials, it does not seem like the optimal choice when studying the effect of diagrammatic plumbing on the Alexander polynomial. This reflects on the original proof in~\cite{azarpendar24}, which runs over~7 pages and only covers a special case, as well as the slightly simpler proof in~\cite{MSV26} via the dimers interpretation of the Kauffman model.

In this section, we show that the Seifert model is well-suited for this question, yielding an additional streamlined proof of~\eqref{eq:sum2}.
It indicates that the reason why our model is well-suited to study diagrammatic Murasugi sums is due to its geometric ``Seifert-like'' nature.

\begin{proof}[Alternative proof of~\eqref{eq:sum2}]
Let~$L=L_1\ast L_2$ be the diagrammatic Murasugi sum of two links~$L_1,L_2$, and let~$\ell\ge 0$ denote its length (recall Section~\ref{sub:sum}).
The canonical Seifert surface~$F$ for~$L$ can be obtained via the Murasugi sum~$F=F_1\ast F_2$ of canonical Seifert surfaces~$F_1$ for~$L_1$ and~$F_2$ for~$L_2$: the surface~$F$ is obtained by pasting~$F_1$ and~$F_2$ along a~$2\ell$-gon whose boundary (given by the corresponding type~II circle) consists alternately of arcs in~$\partial F_1$ glued to arcs in~$\mathrm{int}(F_2)$, and of arcs in~$\partial F_2$ glued to arcs in~$\mathrm{int}(F_1)$: see Figures~\ref{fig:Murasugi-sum} and~\ref{fig:split} (top) for illustrations (and~\cite[Definition~5]{Kin24}, for example, for a more precise definition).

\begin{figure}
    \centering
   \def\svgwidth{0.7\linewidth}
    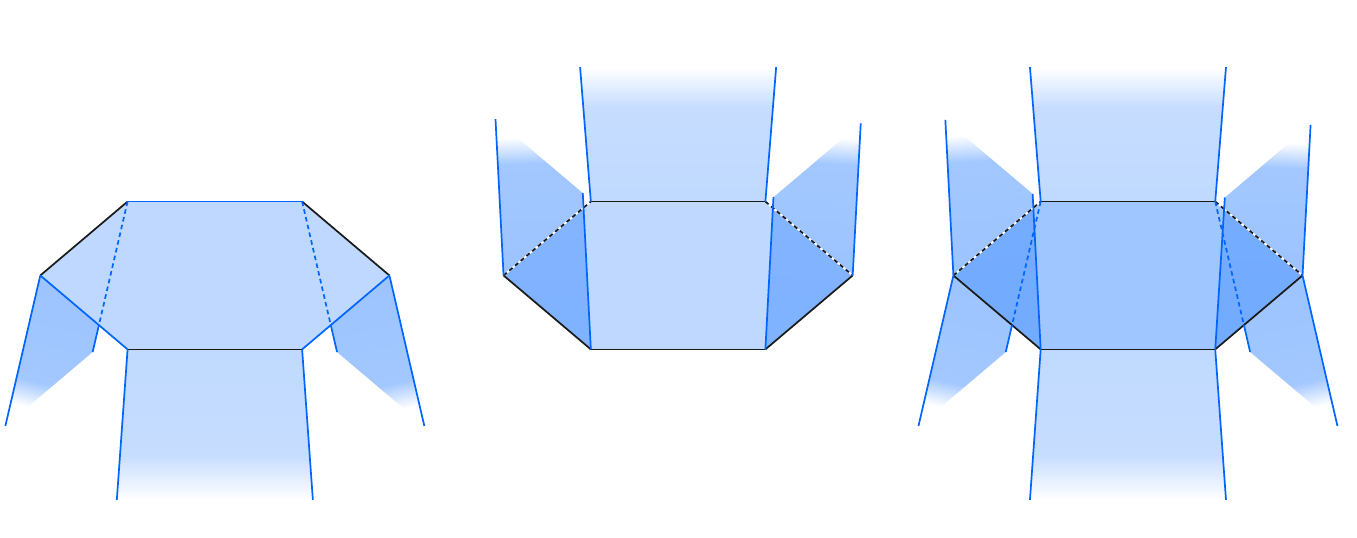
    \caption{A Murasugi sum~$F=F_1\ast F_2$.}
    \label{fig:Murasugi-sum}
\end{figure}

Since~$F$ is obtained by gluing~$F_1$ and~$F_2$ along a disc (assuming~$\ell>0$), we have a canonical isomorphism~$H_1(F)\cong H_1(F_1)\oplus H_1(F_2)$.
Moreover, a Seifert matrix with respect to a basis for~$H_1(F)$ obtained by the union of bases for~$H_1(F_1)$ and~$H_1(F_2)$ is of the form
\[
V=\begin{pmatrix}
    V_1 & 0\cr A & V_2
\end{pmatrix}\,,
\]
with~$V_i$ the corresponding Seifert matrix for~$L_i$.
(Here, we use the convention that the Seifert form is given by~$(x,y)\mapsto\lk(x^+,y)$ together with the orientation of Figure~\ref{fig:split}, top.)
As a consequence, the Alexander-Conway polynomial of~$L=L_1\ast L_2$ is given by
\begin{equation}
\label{eq:Delta-V}    
\Delta_L(t)=\left|t^{1/2} V-t^{-1/2}V^\T\right|=\left|\begin{matrix}
    t^{1/2} V_1-t^{-1/2}V_1^\T & -t^{-1/2} A \cr
     t^{1/2} A& t^{1/2} V_2-t^{-1/2}V_2^\T
\end{matrix}\right|\,.
\end{equation}
If~$\ell=1$, we have~$A=0$, recovering the classical proof of the equality~$\Delta_{L_1\# L_2}=\Delta_{L_1}\Delta_{L_2}$.

\begin{figure}
    \centering
    \def\svgwidth{\linewidth}
    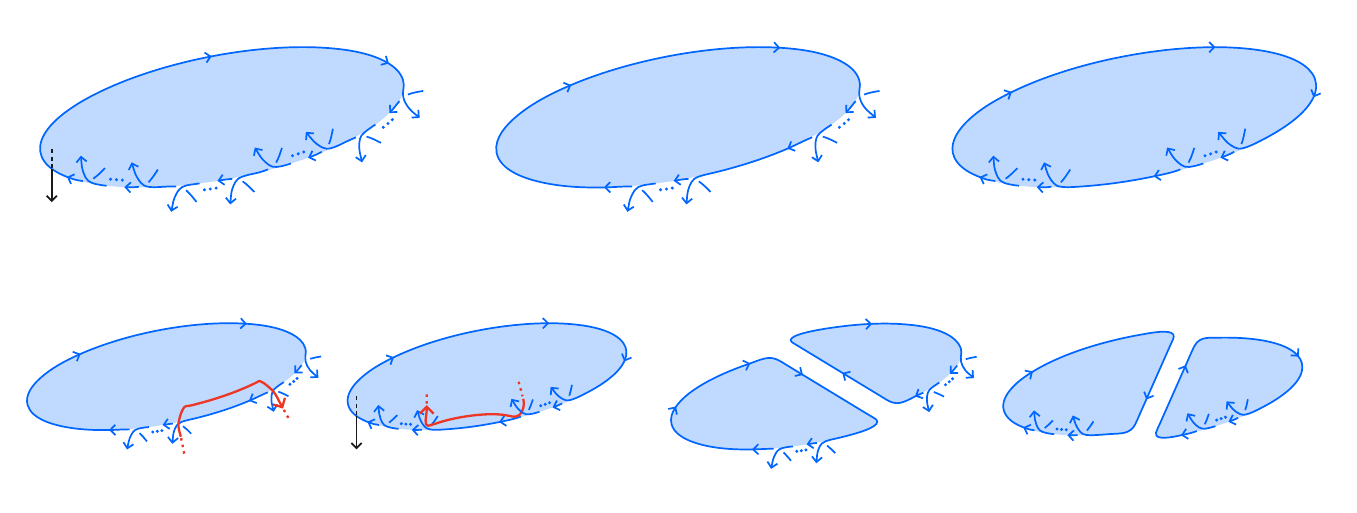
    \caption{Top: the canonical Seifert surface~$F$ for~$L$ is the Murasugi sum of the canonical Seifert surfaces~$F_1$ for~$L_1$ and~$F_2$ for~$L_2$.
    Bottom: the cycles~$x_i$ (left) and surfaces~$\widetilde{F}_i$ (right).}
    \label{fig:split}
\end{figure}

We now assume~$\ell=2$. For~$i=1,2$, let~$\widetilde{F}_i$ be the surface obtained from~$F_i$ by cutting open the gluing disc in a way that separates the two sequences of bands corresponding to the two sequences of crossings, as illustrated in Figure~\ref{fig:split} (right). Via surgery on~$F_i$, it may be assumed that~$\widetilde{F}_i$ is still connected. As a result, there is a basis of~$H_1(F_i)$ whose first element is a cycle~$x_i$ as illustrated in Figure~\ref{fig:split} (left). With respect to such a basis, the matrix~$A$ has a single non-vanishing coefficient, namely the upper-left one given by~$\lk(x_2^+,x_1)=1$:
\[
A=\begin{pmatrix}
    1 & \bf 0\cr
    \bf 0 & \bf 0
\end{pmatrix}\,.
\]
The linearity of the determinant~\eqref{eq:Delta-V} with respect to the first column and line yields the equality
\[
\Delta_L(t)=\left|t^{1/2} V_1-t^{-1/2}V_1^\T\right|\cdot\left|t^{1/2} V_2-t^{-1/2}V_2^\T\right|+\left|t^{1/2} \widetilde{V}_1-t^{-1/2}\widetilde{V}_1^\T\right|\cdot\left| t^{1/2} \widetilde{V}_2-t^{-1/2}\widetilde{V}_2^\T\right|\,,
\]
where~$\widetilde{V_i}$ is obtained from~$V_i$ by removing the first line and column. This is nothing but a Seifert matrix for the Seifert surface~$\widetilde{F}_i$ (recall Figure~\ref{fig:split}, right).
Writing~$\widetilde{L}_i=\partial \widetilde{F}_i$, we get
\[
\Delta_L=\Delta_{L_1}\Delta_{L_2}+\Delta_{\widetilde{L}_1}\Delta_{\widetilde{L}_2}\,,
\]
concluding the proof.
\end{proof}

\begin{remark}
    \label{rem:V-3}
    Given the simplicity of this proof, one could hope for a similar formula in the case of Murasugi sum of length~$\ell>2$. Unfortunately, this is not the case.\footnote{The authors are aware that the centennial \href{https://euromathsoc.org/magazine/articles/321}{Jean-Pierre Serre} finds it absurd to use the words ``hope'' and ``unfortunately'' in a mathematical article, but these words do convey their feelings fairly well.}
    Indeed, if~$\ell=3$, then one can find a basis for~$H_1(F)$ so that the matrix~$A$ in~\eqref{eq:Delta-V} is given by
    \[
    A=\begin{pmatrix}
        1 & -1 & \bf{0}\cr
        0&1 &\bf 0\cr
        \bf 0 &\bf 0 &\bf 0
    \end{pmatrix}\,.
    \]
    Expanding~\eqref{eq:Delta-V} then yields the equality
    \begin{align*}
\Delta_L&=\Delta_1(\emptyset,\emptyset)\Delta_2(\emptyset,\emptyset)+\Delta_1(1,1)\Delta_2(1,1)+\Delta_1(2,2)\Delta_2(2,2)+\Delta_1(12,12)\Delta_2(12,12)\\
        &+\Delta_1(2,1)\Delta_2(1,2)+\Delta_1(1,2)\Delta_2(2,1)\,,
    \end{align*}
    where~$\Delta_i(\alpha,\beta)$ stands for the minor of~$t^{1/2} V_i-t^{-1/2}V_i^\T$ obtained by removing the lines (resp. columns) in the index-set~$\alpha$ (resp.~$\beta$).
    The issue with this formula is the following: while the terms in the first line correspond to principal minors and can therefore be interpreted as Alexander polynomials of associated links (which are alternating if~$L$ is), the four terms on the second line cannot.

    There are even cases, such as the the Borromean rings obtained via diagrammatic Murasugi sum of length~$3$ of a left-handed and a right-handed trefoil, where the second line in the above formula is strictly negative. This shows that this is not the correct way to run an inductive proof of Fox's conjecture.
    Our suggestion for achieving such a proof is of course Conjecture~\ref{conj:new}.
\end{remark}

\subsection{On the Conway polynomial of special alternating links}
\label{sub:special}

In this last section, we give a new proof of the following known result, which is the intersection of Conjectures~\ref{conj:log-concave} and~\ref{conj:positive}.

\begin{theorem}[\cite{Sto05}]
    \label{thm:positive}
    If~$L$ is a positive alternating link, then the sequence of coefficients of~$\nabla_L$ is strongly log-concave.
\end{theorem}

Let us first recall that this result is a immediate consequence of the following statement.

\begin{proposition}[\cite{Sto05}]
    \label{prop:circle}
    If~$L$ is a special alternating link, then the roots of~$\Delta_L$ lie on the unit circle.
\end{proposition}

Indeed, if the roots of~$\Delta_L$ belong to the unit circle, then~\eqref{eq:nabla} implies that the roots of~$\nabla(z^{1/2})$ lie in the interval~$[-4,0]$; in particular, they are real. It is a classical and easy result, that can be traced all the way back to Newton, that the real coefficients of a polynomial
with real roots form a strongly log-concave sequence, see~\cite[Theorem~53]{HLP52}.

As already mentioned, Proposition~\ref{prop:circle} is not new.
However, Stoimenow's proof is surprisingly technical, stretching over 8 pages.
A more direct proof using the signature can be obtained via the main result of Gilmer-Livingston~\cite{G-L16}, see also Liechti-Feller's appendix to~\cite{L-F16}.

We now give a very direct proof of Proposition~\ref{prop:circle}
which does not even use the signature.

\begin{proof}[Proof of Proposition~\ref{prop:circle}]
Let~$L$ be a positive alternating link, and consider its mirror image~$\overline{L}$ given by a negative alternating diagram~$D$.
We let~$F$ denote the (checkerboard) Seifert surface obtained via the Seifert algorithm on~$D$, and~$V$ an associated Seifert matrix.
One easily checks that the matrix~$V$ is positive-definite, i.e.~that any nonzero~$x\in H_1(F;\mathbb{Z})=\Z^{\beta_1(F)}$ satisfies~$x^{\mathrm{T}}Vx>0$ (see e.g.~\cite[Lemma~4]{Kin24} for the elementary argument). In particular, we have~$\det(V)\neq 0$ and the roots of
\[
\pm\Delta_L(t)=\Delta_{\overline{L}}(t)=\det(tV-V^{\T})=\det(V)\det(tI-V^{-1}V^{\T})
\]
coincide with the eigenvalues of the automorphism~$\varphi$ of~$H_1(F;\mathbb{C})=\mathbb{C}^{\beta_1(F)}$ given by the matrix~$V^{-1}V^{\T}$.
Note that since~$V$ is positive-definite,~$V+V^{\T}$ is the matrix of an inner product on~$\mathbb{C}^{\beta_1(F)}$, that we denote by~$\left<\;,\;\right>$. The crucial observation is that~$\varphi$ is an isometry with respect to this inner product, as
\begin{equation}
    \label{eq:isometry}
\begin{aligned}
\left<\varphi(x),\varphi(y)\right>&=\left(V^{-1}V^{\T}x\right)^*\left(V+V^{\T}\right)\left(V^{-1}V^{\T}y\right)=x^*\left\{V(V^{\T})^{-1}\left(V+V^{\T}\right)V^{-1}V^{\T}\right\}y\\
&=x^*\left(V+V^{\T}\right)y=\left<x,y\right>
\end{aligned}
\end{equation}
for all~$x,y\in\mathbb{C}^{\beta_1(F)}$.
Hence, if~$\lambda\in\mathbb{C}$ is a root of~$\Delta_L$, it is an eigenvalue of the isometry~$\varphi$: there exists a nonzero~$x\in H_1(F;\mathbb{C})$ such that~$\varphi(x)=\lambda x$. As a consequence,
\[
0<\left<x,x\right>=\left<\varphi(x),\varphi(x)\right>=\left<\lambda x,\lambda x\right>=\lambda\overline{\lambda}\left<x,x\right>=|\lambda|^2\left<x,x\right>,
\]
and~$|\lambda|=1$ as claimed.
\end{proof}

\begin{remark}
    \label{rem:special}
    \begin{enumerate}[(i)]
        \item  In the case of a fibered knot, Equation~\eqref{eq:isometry} simply means that the monodromy preserves the intersection form. The more general equation given here probably goes back to Levine~\cite{Lev69}.
        \item The same proof obviously extends to any {\em definite\/} link, namely any link which admits a definite Seifert form.
\item   There are examples of positive knots whose Alexander polynomial admits non-real roots outside the unit circle (see e.g.~\cite[Figure~25]{Deh15}). As a consequence, the roots of~$\nabla(z^{1/2})$ are not always real, and the strategy of proof given above fails in general.

    \end{enumerate}
    \end{remark}

\bibliographystyle{hamsalpha}
\bibliography{biblio}
\end{document}

%% file: figures/inkscape_types.pdf_tex
\begingroup%
  \makeatletter%
  \providecommand\color[2][]{%
    \errmessage{(Inkscape) Color is used for the text in Inkscape, but the package 'color.sty' is not loaded}%
    \renewcommand\color[2][]{}%
  }%
  \providecommand\transparent[1]{%
    \errmessage{(Inkscape) Transparency is used (non-zero) for the text in Inkscape, but the package 'transparent.sty' is not loaded}%
    \renewcommand\transparent[1]{}%
  }%
  \providecommand\rotatebox[2]{#2}%
  \newcommand*\fsize{\dimexpr\f@size pt\relax}%
  \newcommand*\lineheight[1]{\fontsize{\fsize}{#1\fsize}\selectfont}%
  \ifx\svgwidth\undefined%
    \setlength{\unitlength}{648.05520846bp}%
    \ifx\svgscale\undefined%
      \relax%
    \else%
      \setlength{\unitlength}{\unitlength * \real{\svgscale}}%
    \fi%
  \else%
    \setlength{\unitlength}{\svgwidth}%
  \fi%
  \global\let\svgwidth\undefined%
  \global\let\svgscale\undefined%
  \makeatother%
  \begin{picture}(1,0.37754597)%
    \lineheight{1}%
    \setlength\tabcolsep{0pt}%
    \put(0,0){\includegraphics[width=\unitlength,page=1]{inkscape_types.pdf}}%
    \put(0.35476857,0.26462514){\color[rgb]{0,0,1}\makebox(0,0)[lt]{\lineheight{0}\smash{\begin{tabular}[t]{l}$1$\end{tabular}}}}%
    \put(0.35476857,0.30424503){\color[rgb]{0,0,1}\makebox(0,0)[lt]{\lineheight{0}\smash{\begin{tabular}[t]{l}$2$\end{tabular}}}}%
    \put(0.35476857,0.34375037){\color[rgb]{0,0,1}\makebox(0,0)[lt]{\lineheight{0}\smash{\begin{tabular}[t]{l}$3$\end{tabular}}}}%
    \put(0.90990762,0.33549236){\color[rgb]{0,0,1}\makebox(0,0)[lt]{\lineheight{0}\smash{\begin{tabular}[t]{l}$1$\end{tabular}}}}%
    \put(0.96934112,0.33549236){\color[rgb]{0,0,1}\makebox(0,0)[lt]{\lineheight{0}\smash{\begin{tabular}[t]{l}$2$\end{tabular}}}}%
    \put(0.93916096,0.30175765){\color[rgb]{0,0,1}\makebox(0,0)[lt]{\lineheight{0}\smash{\begin{tabular}[t]{l}$3$\end{tabular}}}}%
    \put(0.93916096,0.24836053){\color[rgb]{0,0,1}\makebox(0,0)[lt]{\lineheight{0}\smash{\begin{tabular}[t]{l}$4$\end{tabular}}}}%
    \put(0,0){\includegraphics[width=\unitlength,page=2]{inkscape_types.pdf}}%
    \put(0.78954751,0.09245751){\color[rgb]{0,0,1}\makebox(0,0)[lt]{\lineheight{0}\smash{\begin{tabular}[t]{l}$1$\end{tabular}}}}%
    \put(0.71779435,0.09245751){\color[rgb]{0,0,1}\makebox(0,0)[lt]{\lineheight{0}\smash{\begin{tabular}[t]{l}$2$\end{tabular}}}}%
    \put(0.75019899,0.03227745){\color[rgb]{0,0,1}\makebox(0,0)[lt]{\lineheight{0}\smash{\begin{tabular}[t]{l}$3$\end{tabular}}}}%
    \put(0.80806445,0.04847977){\color[rgb]{0,0,1}\makebox(0,0)[lt]{\lineheight{0}\smash{\begin{tabular}[t]{l}$4$\end{tabular}}}}%
    \put(0.75251361,0.13643524){\color[rgb]{0,0,1}\makebox(0,0)[lt]{\lineheight{0}\smash{\begin{tabular}[t]{l}$5$\end{tabular}}}}%
    \put(0.69696279,0.04847977){\color[rgb]{0,0,1}\makebox(0,0)[lt]{\lineheight{0}\smash{\begin{tabular}[t]{l}$6$\end{tabular}}}}%
  \end{picture}%
\endgroup%

%% file: figures/inkscape_edges.pdf_tex
\begingroup%
  \makeatletter%
  \providecommand\color[2][]{%
    \errmessage{(Inkscape) Color is used for the text in Inkscape, but the package 'color.sty' is not loaded}%
    \renewcommand\color[2][]{}%
  }%
  \providecommand\transparent[1]{%
    \errmessage{(Inkscape) Transparency is used (non-zero) for the text in Inkscape, but the package 'transparent.sty' is not loaded}%
    \renewcommand\transparent[1]{}%
  }%
  \providecommand\rotatebox[2]{#2}%
  \newcommand*\fsize{\dimexpr\f@size pt\relax}%
  \newcommand*\lineheight[1]{\fontsize{\fsize}{#1\fsize}\selectfont}%
  \ifx\svgwidth\undefined%
    \setlength{\unitlength}{421.88516452bp}%
    \ifx\svgscale\undefined%
      \relax%
    \else%
      \setlength{\unitlength}{\unitlength * \real{\svgscale}}%
    \fi%
  \else%
    \setlength{\unitlength}{\svgwidth}%
  \fi%
  \global\let\svgwidth\undefined%
  \global\let\svgscale\undefined%
  \makeatother%
  \begin{picture}(1,0.34333178)%
    \lineheight{1}%
    \setlength\tabcolsep{0pt}%
    \put(0,0){\includegraphics[width=\unitlength,page=1]{inkscape_edges.pdf}}%
    \put(0.26889845,0.27664589){\color[rgb]{0,0,0}\makebox(0,0)[lt]{\lineheight{0}\smash{\begin{tabular}[t]{l}$\scriptstyle t^{-1/2}$\end{tabular}}}}%
    \put(0.20839834,0.05442909){\color[rgb]{0,0,0}\makebox(0,0)[rt]{\lineheight{0}\smash{\begin{tabular}[t]{r}$\scriptstyle -t^{-1/2}$\end{tabular}}}}%
    \put(0.26874651,0.05442909){\color[rgb]{0,0,0}\makebox(0,0)[lt]{\lineheight{0}\smash{\begin{tabular}[t]{l}$\scriptstyle t^{1/2}$\end{tabular}}}}%
    \put(0,0){\includegraphics[width=\unitlength,page=2]{inkscape_edges.pdf}}%
    \put(0.79566151,0.26932231){\color[rgb]{0.62745098,0.5372549,0.17254902}\makebox(0,0)[lt]{\lineheight{0}\smash{\begin{tabular}[t]{l}$\scriptstyle -t^{1/2}$\end{tabular}}}}%
    \put(0.87971768,0.19348916){\color[rgb]{0.62745098,0.5372549,0.17254902}\makebox(0,0)[lt]{\lineheight{0}\smash{\begin{tabular}[t]{l}$\scriptstyle t^{-1/2}$\end{tabular}}}}%
    \put(0.86194006,0.1529591){\color[rgb]{0.62745098,0.5372549,0.17254902}\makebox(0,0)[lt]{\lineheight{0}\smash{\begin{tabular}[t]{l}$\scriptstyle -t^{-1/2}$\end{tabular}}}}%
    \put(0.80879768,0.05698198){\color[rgb]{0.62745098,0.5372549,0.17254902}\makebox(0,0)[lt]{\lineheight{0}\smash{\begin{tabular}[t]{l}$\scriptstyle t^{1/2}$\end{tabular}}}}%
    \put(0.20542341,0.27862952){\color[rgb]{0,0,0}\makebox(0,0)[rt]{\lineheight{0}\smash{\begin{tabular}[t]{r}$\scriptstyle -t^{1/2}$\end{tabular}}}}%
    \put(0,0){\includegraphics[width=\unitlength,page=3]{inkscape_edges.pdf}}%
  \end{picture}%
\endgroup%

%% file: figures/inkscape_graph.pdf_tex
\begingroup%
  \makeatletter%
  \providecommand\color[2][]{%
    \errmessage{(Inkscape) Color is used for the text in Inkscape, but the package 'color.sty' is not loaded}%
    \renewcommand\color[2][]{}%
  }%
  \providecommand\transparent[1]{%
    \errmessage{(Inkscape) Transparency is used (non-zero) for the text in Inkscape, but the package 'transparent.sty' is not loaded}%
    \renewcommand\transparent[1]{}%
  }%
  \providecommand\rotatebox[2]{#2}%
  \newcommand*\fsize{\dimexpr\f@size pt\relax}%
  \newcommand*\lineheight[1]{\fontsize{\fsize}{#1\fsize}\selectfont}%
  \ifx\svgwidth\undefined%
    \setlength{\unitlength}{520.55861105bp}%
    \ifx\svgscale\undefined%
      \relax%
    \else%
      \setlength{\unitlength}{\unitlength * \real{\svgscale}}%
    \fi%
  \else%
    \setlength{\unitlength}{\svgwidth}%
  \fi%
  \global\let\svgwidth\undefined%
  \global\let\svgscale\undefined%
  \makeatother%
  \begin{picture}(1,0.52194617)%
    \lineheight{1}%
    \setlength\tabcolsep{0pt}%
    \put(0,0){\includegraphics[width=\unitlength,page=1]{inkscape_graph.pdf}}%
    \put(0.46384527,0.509264){\color[rgb]{0,0,0}\makebox(0,0)[lt]{\lineheight{0}\smash{\begin{tabular}[t]{l}$\scriptstyle -t^{1/2}$\end{tabular}}}}%
    \put(0.46384527,0.31476141){\color[rgb]{0,0,0}\makebox(0,0)[lt]{\lineheight{0}\smash{\begin{tabular}[t]{l}$\scriptstyle t^{-1/2}$\end{tabular}}}}%
    \put(0.41341867,0.35078041){\color[rgb]{0,0,0}\makebox(0,0)[lt]{\lineheight{0}\smash{\begin{tabular}[t]{l}$\scriptstyle t^{-1/2}$\end{tabular}}}}%
    \put(0.41341867,0.4228184){\color[rgb]{0,0,0}\makebox(0,0)[lt]{\lineheight{0}\smash{\begin{tabular}[t]{l}$\scriptstyle t^{-1/2}$\end{tabular}}}}%
    \put(0.39856937,0.46609999){\color[rgb]{0,0,0}\makebox(0,0)[rt]{\lineheight{0}\smash{\begin{tabular}[t]{r}$\scriptstyle -t^{1/2}$\end{tabular}}}}%
    \put(0.39901107,0.3867994){\color[rgb]{0,0,0}\makebox(0,0)[rt]{\lineheight{0}\smash{\begin{tabular}[t]{r}$\scriptstyle -t^{1/2}$\end{tabular}}}}%
    \put(0,0){\includegraphics[width=\unitlength,page=2]{inkscape_graph.pdf}}%
    \put(0.30824311,0.22831581){\color[rgb]{0,0,0}\makebox(0,0)[lt]{\lineheight{0}\smash{\begin{tabular}[t]{l}$\scriptstyle -t^{-\sfrac{1}{2}}$\end{tabular}}}}%
    \put(0,0){\includegraphics[width=\unitlength,page=3]{inkscape_graph.pdf}}%
    \put(0.38784888,0.2242015){\color[rgb]{0,0,0}\makebox(0,0)[lt]{\lineheight{0}\smash{\begin{tabular}[t]{l}$\scriptstyle t^{\sfrac{1}{2}}$\end{tabular}}}}%
    \put(0.32578267,0.2027483){\color[rgb]{0,0,0}\makebox(0,0)[lt]{\lineheight{0}\smash{\begin{tabular}[t]{l}$\scriptstyle t^{\sfrac{1}{2}}$\end{tabular}}}}%
    \put(0.35254217,0.17917353){\color[rgb]{0,0,0}\makebox(0,0)[lt]{\lineheight{0}\smash{\begin{tabular}[t]{l}$\scriptstyle -t^{-\sfrac{1}{2}}$\end{tabular}}}}%
    \put(0.33273603,0.09864742){\color[rgb]{0,0,0}\makebox(0,0)[rt]{\lineheight{0}\smash{\begin{tabular}[t]{r}$\scriptstyle -t^{\sfrac{1}{2}}$\end{tabular}}}}%
    \put(0.36875503,0.04822082){\color[rgb]{0,0,0}\makebox(0,0)[lt]{\lineheight{0}\smash{\begin{tabular}[t]{l}$\scriptstyle -t^{\sfrac{1}{2}}$\end{tabular}}}}%
    \put(0.36875503,0.09864742){\color[rgb]{0,0,0}\makebox(0,0)[lt]{\lineheight{0}\smash{\begin{tabular}[t]{l}$\scriptstyle t^{-\sfrac{1}{2}}$\end{tabular}}}}%
    \put(0.33070548,0.04803747){\color[rgb]{0,0,0}\makebox(0,0)[rt]{\lineheight{0}\smash{\begin{tabular}[t]{r}$\scriptstyle t^{-\sfrac{1}{2}}$\end{tabular}}}}%
    \put(0.25925736,0.17068541){\color[rgb]{0.62745098,0.5372549,0.17254902}\makebox(0,0)[rt]{\lineheight{0}\smash{\begin{tabular}[t]{r}$\scriptstyle t^{\sfrac{1}{2}}$\end{tabular}}}}%
    \put(0.29671703,0.0021165){\color[rgb]{0.62745098,0.5372549,0.17254902}\makebox(0,0)[rt]{\lineheight{0}\smash{\begin{tabular}[t]{r}$\scriptstyle -t^{-\sfrac{1}{2}}$\end{tabular}}}}%
    \put(0.44100575,0.17479972){\color[rgb]{0.62745098,0.5372549,0.17254902}\makebox(0,0)[lt]{\lineheight{0}\smash{\begin{tabular}[t]{l}$\scriptstyle -t^{\sfrac{1}{2}}$\end{tabular}}}}%
    \put(0.40500592,0.00623081){\color[rgb]{0.62745098,0.5372549,0.17254902}\makebox(0,0)[lt]{\lineheight{0}\smash{\begin{tabular}[t]{l}$\scriptstyle t^{-\sfrac{1}{2}}$\end{tabular}}}}%
    \put(0.30529792,0.17479972){\color[rgb]{0.62745098,0.5372549,0.17254902}\makebox(0,0)[lt]{\lineheight{0}\smash{\begin{tabular}[t]{l}$\scriptstyle -t^{\sfrac{1}{2}}$\end{tabular}}}}%
    \put(0.32578267,0.14481637){\color[rgb]{0.62745098,0.5372549,0.17254902}\makebox(0,0)[lt]{\lineheight{0}\smash{\begin{tabular}[t]{l}$\scriptstyle t^{-\sfrac{1}{2}}$\end{tabular}}}}%
    \put(0.40387645,0.15878763){\color[rgb]{0.62745098,0.5372549,0.17254902}\makebox(0,0)[lt]{\lineheight{0}\smash{\begin{tabular}[t]{l}$\scriptstyle t^{\sfrac{1}{2}}$\end{tabular}}}}%
    \put(0.37765891,0.12649039){\color[rgb]{0.62745098,0.5372549,0.17254902}\makebox(0,0)[lt]{\lineheight{0}\smash{\begin{tabular}[t]{l}$\scriptstyle -t^{-\sfrac{1}{2}}$\end{tabular}}}}%
    \put(0,0){\includegraphics[width=\unitlength,page=4]{inkscape_graph.pdf}}%
    \put(0.47681203,0.10585122){\color[rgb]{0,0,0}\makebox(0,0)[lt]{\lineheight{0}\smash{\begin{tabular}[t]{l}$\sim$\end{tabular}}}}%
    \put(0.53876471,0.17068541){\color[rgb]{0.62745098,0.5372549,0.17254902}\makebox(0,0)[rt]{\lineheight{0}\smash{\begin{tabular}[t]{r}$\scriptstyle t^{\sfrac{1}{2}}$\end{tabular}}}}%
    \put(0.57458514,0.0021165){\color[rgb]{0.62745098,0.5372549,0.17254902}\makebox(0,0)[rt]{\lineheight{0}\smash{\begin{tabular}[t]{r}$\scriptstyle -t^{-\sfrac{1}{2}}$\end{tabular}}}}%
    \put(0.71887386,0.17479972){\color[rgb]{0.62745098,0.5372549,0.17254902}\makebox(0,0)[lt]{\lineheight{0}\smash{\begin{tabular}[t]{l}$\scriptstyle -t^{\sfrac{1}{2}}$\end{tabular}}}}%
    \put(0.68287403,0.00623081){\color[rgb]{0.62745098,0.5372549,0.17254902}\makebox(0,0)[lt]{\lineheight{0}\smash{\begin{tabular}[t]{l}$\scriptstyle t^{-\sfrac{1}{2}}$\end{tabular}}}}%
    \put(0.58316604,0.17479972){\color[rgb]{0.62745098,0.5372549,0.17254902}\makebox(0,0)[lt]{\lineheight{0}\smash{\begin{tabular}[t]{l}$\scriptstyle -t^{\sfrac{1}{2}}$\end{tabular}}}}%
    \put(0.60365079,0.14481637){\color[rgb]{0.62745098,0.5372549,0.17254902}\makebox(0,0)[lt]{\lineheight{0}\smash{\begin{tabular}[t]{l}$\scriptstyle t^{-\sfrac{1}{2}}$\end{tabular}}}}%
    \put(0.68174457,0.15878763){\color[rgb]{0.62745098,0.5372549,0.17254902}\makebox(0,0)[lt]{\lineheight{0}\smash{\begin{tabular}[t]{l}$\scriptstyle t^{\sfrac{1}{2}}$\end{tabular}}}}%
    \put(0.65552703,0.12649039){\color[rgb]{0.62745098,0.5372549,0.17254902}\makebox(0,0)[lt]{\lineheight{0}\smash{\begin{tabular}[t]{l}$\scriptstyle -t^{-\sfrac{1}{2}}$\end{tabular}}}}%
    \put(0.62376954,0.22111201){\color[rgb]{0,0,0}\makebox(0,0)[rt]{\lineheight{0}\smash{\begin{tabular}[t]{r}$\scriptstyle t^{\sfrac{1}{2}}-t^{-\sfrac{1}{2}}$\end{tabular}}}}%
    \put(0.64249942,0.22111201){\color[rgb]{0,0,0}\makebox(0,0)[lt]{\lineheight{0}\smash{\begin{tabular}[t]{l}$\scriptstyle t^{\sfrac{1}{2}}-t^{-\sfrac{1}{2}}$\end{tabular}}}}%
    \put(0.63529562,0.10152894){\color[rgb]{0,0,0}\makebox(0,0)[lt]{\lineheight{0}\smash{\begin{tabular}[t]{l}$\scriptstyle t^{-\sfrac{1}{2}}-t^{\sfrac{1}{2}}$\end{tabular}}}}%
    \put(0.6324141,0.05542462){\color[rgb]{0,0,0}\makebox(0,0)[lt]{\lineheight{0}\smash{\begin{tabular}[t]{l}$\scriptstyle t^{-\sfrac{1}{2}}-t^{\sfrac{1}{2}}$\end{tabular}}}}%
  \end{picture}%
\endgroup%

%% file: figures/inkscape_a.pdf_tex
\begingroup%
  \makeatletter%
  \providecommand\color[2][]{%
    \errmessage{(Inkscape) Color is used for the text in Inkscape, but the package 'color.sty' is not loaded}%
    \renewcommand\color[2][]{}%
  }%
  \providecommand\transparent[1]{%
    \errmessage{(Inkscape) Transparency is used (non-zero) for the text in Inkscape, but the package 'transparent.sty' is not loaded}%
    \renewcommand\transparent[1]{}%
  }%
  \providecommand\rotatebox[2]{#2}%
  \newcommand*\fsize{\dimexpr\f@size pt\relax}%
  \newcommand*\lineheight[1]{\fontsize{\fsize}{#1\fsize}\selectfont}%
  \ifx\svgwidth\undefined%
    \setlength{\unitlength}{192.25849302bp}%
    \ifx\svgscale\undefined%
      \relax%
    \else%
      \setlength{\unitlength}{\unitlength * \real{\svgscale}}%
    \fi%
  \else%
    \setlength{\unitlength}{\svgwidth}%
  \fi%
  \global\let\svgwidth\undefined%
  \global\let\svgscale\undefined%
  \makeatother%
  \begin{picture}(1,0.23180394)%
    \lineheight{1}%
    \setlength\tabcolsep{0pt}%
    \put(0,0){\includegraphics[width=\unitlength,page=1]{inkscape_a.pdf}}%
    \put(0.19280874,0.00699771){\color[rgb]{0,0,0}\makebox(0,0)[lt]{\lineheight{0}\smash{\begin{tabular}[t]{l}$\scriptstyle \mathsf{u}$\end{tabular}}}}%
    \put(0.6905185,0.00699771){\color[rgb]{0,0,0}\makebox(0,0)[lt]{\lineheight{0}\smash{\begin{tabular}[t]{l}$\scriptstyle \mathsf{v}$\end{tabular}}}}%
    \put(0.69288973,0.20276344){\color[rgb]{0,0,0}\makebox(0,0)[lt]{\lineheight{0}\smash{\begin{tabular}[t]{l}$\scriptstyle \mathsf{u}$\end{tabular}}}}%
    \put(0.50192102,0.09376171){\color[rgb]{0,0,0}\makebox(0,0)[lt]{\lineheight{0}\smash{\begin{tabular}[t]{l}\#\end{tabular}}}}%
    \put(0.38525688,0.09393483){\color[rgb]{0,0,0}\makebox(0,0)[lt]{\lineheight{0}\smash{\begin{tabular}[t]{l}$-$\end{tabular}}}}%
    \put(0.19517862,0.20276344){\color[rgb]{0,0,0}\makebox(0,0)[lt]{\lineheight{0}\smash{\begin{tabular}[t]{l}$\scriptstyle \mathsf{v}$\end{tabular}}}}%
    \put(0.00036149,0.09393483){\color[rgb]{0,0,0}\makebox(0,0)[lt]{\lineheight{0}\smash{\begin{tabular}[t]{l}\#\end{tabular}}}}%
  \end{picture}%
\endgroup%

%% file: figures/inkscape_b.pdf_tex
\begingroup%
  \makeatletter%
  \providecommand\color[2][]{%
    \errmessage{(Inkscape) Color is used for the text in Inkscape, but the package 'color.sty' is not loaded}%
    \renewcommand\color[2][]{}%
  }%
  \providecommand\transparent[1]{%
    \errmessage{(Inkscape) Transparency is used (non-zero) for the text in Inkscape, but the package 'transparent.sty' is not loaded}%
    \renewcommand\transparent[1]{}%
  }%
  \providecommand\rotatebox[2]{#2}%
  \newcommand*\fsize{\dimexpr\f@size pt\relax}%
  \newcommand*\lineheight[1]{\fontsize{\fsize}{#1\fsize}\selectfont}%
  \ifx\svgwidth\undefined%
    \setlength{\unitlength}{191.80269016bp}%
    \ifx\svgscale\undefined%
      \relax%
    \else%
      \setlength{\unitlength}{\unitlength * \real{\svgscale}}%
    \fi%
  \else%
    \setlength{\unitlength}{\svgwidth}%
  \fi%
  \global\let\svgwidth\undefined%
  \global\let\svgscale\undefined%
  \makeatother%
  \begin{picture}(1,0.23235564)%
    \lineheight{1}%
    \setlength\tabcolsep{0pt}%
    \put(0,0){\includegraphics[width=\unitlength,page=1]{inkscape_b.pdf}}%
    \put(0.19564259,0.2032458){\color[rgb]{0,0,0}\makebox(0,0)[lt]{\lineheight{0}\smash{\begin{tabular}[t]{l}$\scriptstyle \mathsf{u}$\end{tabular}}}}%
    \put(0.11245452,0.10679328){\color[rgb]{0,0,0}\makebox(0,0)[lt]{\lineheight{0}\smash{\begin{tabular}[t]{l}$\scriptstyle \mathsf{v}$\end{tabular}}}}%
    \put(0.69216005,0.00701439){\color[rgb]{0,0,0}\makebox(0,0)[lt]{\lineheight{0}\smash{\begin{tabular}[t]{l}$\scriptstyle \mathsf{u}$\end{tabular}}}}%
    \put(0.6146724,0.10679328){\color[rgb]{0,0,0}\makebox(0,0)[lt]{\lineheight{0}\smash{\begin{tabular}[t]{l}$\scriptstyle \mathsf{v}$\end{tabular}}}}%
    \put(0.00036249,0.09415812){\color[rgb]{0,0,0}\makebox(0,0)[lt]{\lineheight{0}\smash{\begin{tabular}[t]{l}\#\end{tabular}}}}%
    \put(0.50311348,0.0939847){\color[rgb]{0,0,0}\makebox(0,0)[lt]{\lineheight{0}\smash{\begin{tabular}[t]{l}\#\end{tabular}}}}%
    \put(0.38617256,0.09415812){\color[rgb]{0,0,0}\makebox(0,0)[lt]{\lineheight{0}\smash{\begin{tabular}[t]{l}$-$\end{tabular}}}}%
  \end{picture}%
\endgroup%

%% file: figures/inkscape_a=0.pdf_tex
\begingroup%
  \makeatletter%
  \providecommand\color[2][]{%
    \errmessage{(Inkscape) Color is used for the text in Inkscape, but the package 'color.sty' is not loaded}%
    \renewcommand\color[2][]{}%
  }%
  \providecommand\transparent[1]{%
    \errmessage{(Inkscape) Transparency is used (non-zero) for the text in Inkscape, but the package 'transparent.sty' is not loaded}%
    \renewcommand\transparent[1]{}%
  }%
  \providecommand\rotatebox[2]{#2}%
  \newcommand*\fsize{\dimexpr\f@size pt\relax}%
  \newcommand*\lineheight[1]{\fontsize{\fsize}{#1\fsize}\selectfont}%
  \ifx\svgwidth\undefined%
    \setlength{\unitlength}{191.24191164bp}%
    \ifx\svgscale\undefined%
      \relax%
    \else%
      \setlength{\unitlength}{\unitlength * \real{\svgscale}}%
    \fi%
  \else%
    \setlength{\unitlength}{\svgwidth}%
  \fi%
  \global\let\svgwidth\undefined%
  \global\let\svgscale\undefined%
  \makeatother%
  \begin{picture}(1,0.23303699)%
    \lineheight{1}%
    \setlength\tabcolsep{0pt}%
    \put(0,0){\includegraphics[width=\unitlength,page=1]{inkscape_a=0.pdf}}%
    \put(0.19621714,0.20384179){\color[rgb]{0,0,0}\makebox(0,0)[lt]{\lineheight{0}\smash{\begin{tabular}[t]{l}$\scriptstyle \mathsf{v}$\end{tabular}}}}%
    \put(0.6941928,0.00703498){\color[rgb]{0,0,0}\makebox(0,0)[lt]{\lineheight{0}\smash{\begin{tabular}[t]{l}$\scriptstyle \mathsf{v}$\end{tabular}}}}%
    \put(0.00036352,0.09443423){\color[rgb]{0,0,0}\makebox(0,0)[lt]{\lineheight{0}\smash{\begin{tabular}[t]{l}\#\end{tabular}}}}%
    \put(0.50459144,0.09426031){\color[rgb]{0,0,0}\makebox(0,0)[lt]{\lineheight{0}\smash{\begin{tabular}[t]{l}\#\end{tabular}}}}%
    \put(0.3873067,0.09443423){\color[rgb]{0,0,0}\makebox(0,0)[lt]{\lineheight{0}\smash{\begin{tabular}[t]{l}$-$\end{tabular}}}}%
  \end{picture}%
\endgroup%

%% file: figures/inkscape_u=0.pdf_tex
\begingroup%
  \makeatletter%
  \providecommand\color[2][]{%
    \errmessage{(Inkscape) Color is used for the text in Inkscape, but the package 'color.sty' is not loaded}%
    \renewcommand\color[2][]{}%
  }%
  \providecommand\transparent[1]{%
    \errmessage{(Inkscape) Transparency is used (non-zero) for the text in Inkscape, but the package 'transparent.sty' is not loaded}%
    \renewcommand\transparent[1]{}%
  }%
  \providecommand\rotatebox[2]{#2}%
  \newcommand*\fsize{\dimexpr\f@size pt\relax}%
  \newcommand*\lineheight[1]{\fontsize{\fsize}{#1\fsize}\selectfont}%
  \ifx\svgwidth\undefined%
    \setlength{\unitlength}{58.28729885bp}%
    \ifx\svgscale\undefined%
      \relax%
    \else%
      \setlength{\unitlength}{\unitlength * \real{\svgscale}}%
    \fi%
  \else%
    \setlength{\unitlength}{\svgwidth}%
  \fi%
  \global\let\svgwidth\undefined%
  \global\let\svgscale\undefined%
  \makeatother%
  \begin{picture}(1,0.74945622)%
    \lineheight{1}%
    \setlength\tabcolsep{0pt}%
    \put(0,0){\includegraphics[width=\unitlength,page=1]{inkscape_u=0.pdf}}%
    \put(-0.00336003,0.28480683){\color[rgb]{0,0,0}\makebox(0,0)[lt]{\lineheight{0}\smash{\begin{tabular}[t]{l}$\scriptstyle \mathsf{v}$\end{tabular}}}}%
  \end{picture}%
\endgroup%

%% file: figures/inkscape_b=0.pdf_tex
\begingroup%
  \makeatletter%
  \providecommand\color[2][]{%
    \errmessage{(Inkscape) Color is used for the text in Inkscape, but the package 'color.sty' is not loaded}%
    \renewcommand\color[2][]{}%
  }%
  \providecommand\transparent[1]{%
    \errmessage{(Inkscape) Transparency is used (non-zero) for the text in Inkscape, but the package 'transparent.sty' is not loaded}%
    \renewcommand\transparent[1]{}%
  }%
  \providecommand\rotatebox[2]{#2}%
  \newcommand*\fsize{\dimexpr\f@size pt\relax}%
  \newcommand*\lineheight[1]{\fontsize{\fsize}{#1\fsize}\selectfont}%
  \ifx\svgwidth\undefined%
    \setlength{\unitlength}{191.80329571bp}%
    \ifx\svgscale\undefined%
      \relax%
    \else%
      \setlength{\unitlength}{\unitlength * \real{\svgscale}}%
    \fi%
  \else%
    \setlength{\unitlength}{\svgwidth}%
  \fi%
  \global\let\svgwidth\undefined%
  \global\let\svgscale\undefined%
  \makeatother%
  \begin{picture}(1,0.23235494)%
    \lineheight{1}%
    \setlength\tabcolsep{0pt}%
    \put(0,0){\includegraphics[width=\unitlength,page=1]{inkscape_b=0.pdf}}%
    \put(0.19564296,0.20324518){\color[rgb]{0,0,0}\makebox(0,0)[lt]{\lineheight{0}\smash{\begin{tabular}[t]{l}$\scriptstyle \mathsf{u}$\end{tabular}}}}%
    \put(0.6921611,0.0070144){\color[rgb]{0,0,0}\makebox(0,0)[lt]{\lineheight{0}\smash{\begin{tabular}[t]{l}$\scriptstyle \mathsf{u}$\end{tabular}}}}%
    \put(0.00036258,0.09415785){\color[rgb]{0,0,0}\makebox(0,0)[lt]{\lineheight{0}\smash{\begin{tabular}[t]{l}\#\end{tabular}}}}%
    \put(0.50311468,0.09398443){\color[rgb]{0,0,0}\makebox(0,0)[lt]{\lineheight{0}\smash{\begin{tabular}[t]{l}\#\end{tabular}}}}%
    \put(0.38617322,0.09415774){\color[rgb]{0,0,0}\makebox(0,0)[lt]{\lineheight{0}\smash{\begin{tabular}[t]{l}$-$\end{tabular}}}}%
  \end{picture}%
\endgroup%

%% file: figures/inkscape_seifert-proof.pdf_tex
\begingroup%
  \makeatletter%
  \providecommand\color[2][]{%
    \errmessage{(Inkscape) Color is used for the text in Inkscape, but the package 'color.sty' is not loaded}%
    \renewcommand\color[2][]{}%
  }%
  \providecommand\transparent[1]{%
    \errmessage{(Inkscape) Transparency is used (non-zero) for the text in Inkscape, but the package 'transparent.sty' is not loaded}%
    \renewcommand\transparent[1]{}%
  }%
  \providecommand\rotatebox[2]{#2}%
  \newcommand*\fsize{\dimexpr\f@size pt\relax}%
  \newcommand*\lineheight[1]{\fontsize{\fsize}{#1\fsize}\selectfont}%
  \ifx\svgwidth\undefined%
    \setlength{\unitlength}{650bp}%
    \ifx\svgscale\undefined%
      \relax%
    \else%
      \setlength{\unitlength}{\unitlength * \real{\svgscale}}%
    \fi%
  \else%
    \setlength{\unitlength}{\svgwidth}%
  \fi%
  \global\let\svgwidth\undefined%
  \global\let\svgscale\undefined%
  \makeatother%
  \begin{picture}(1,0.64375385)%
    \lineheight{1}%
    \setlength\tabcolsep{0pt}%
    \put(0,0){\includegraphics[width=\unitlength,page=1]{inkscape_seifert-proof.pdf}}%
    \put(0.09375384,0.5876){\color[rgb]{0,0,0}\makebox(0,0)[t]{\lineheight{1.25}\smash{\begin{tabular}[t]{c}$\mathsf{v}$\end{tabular}}}}%
    \put(0.09375384,0.51135385){\color[rgb]{0,0,0}\makebox(0,0)[t]{\lineheight{1.25}\smash{\begin{tabular}[t]{c}$\mathsf{u}$\end{tabular}}}}%
    \put(0.21563077,0.54656924){\color[rgb]{0,0,0}\makebox(0,0)[t]{\lineheight{1.25}\smash{\begin{tabular}[t]{c}$+1$\end{tabular}}}}%
    \put(0.44312307,0.6026){\color[rgb]{0,0,0}\makebox(0,0)[t]{\lineheight{1.25}\smash{\begin{tabular}[t]{c}$x_\mathsf{v}$\end{tabular}}}}%
    \put(0.28332308,0.50173847){\color[rgb]{0,0,0}\makebox(0,0)[t]{\lineheight{1.25}\smash{\begin{tabular}[t]{c}$x_\mathsf{u}^+$\end{tabular}}}}%
    \put(0.60624615,0.5876){\color[rgb]{0,0,0}\makebox(0,0)[t]{\lineheight{1.25}\smash{\begin{tabular}[t]{c}$\mathsf{u}$\end{tabular}}}}%
    \put(0.60624615,0.51135385){\color[rgb]{0,0,0}\makebox(0,0)[t]{\lineheight{1.25}\smash{\begin{tabular}[t]{c}$\mathsf{v}$\end{tabular}}}}%
    \put(0.72812308,0.54656924){\color[rgb]{0,0,0}\makebox(0,0)[t]{\lineheight{1.25}\smash{\begin{tabular}[t]{c}$-1$\end{tabular}}}}%
    \put(0.95687688,0.58884616){\color[rgb]{0,0,0}\makebox(0,0)[t]{\lineheight{1.25}\smash{\begin{tabular}[t]{c}$x_\mathsf{u}^+$\end{tabular}}}}%
    \put(0.79063072,0.48510769){\color[rgb]{0,0,0}\makebox(0,0)[t]{\lineheight{1.25}\smash{\begin{tabular}[t]{c}$x_\mathsf{v}$\end{tabular}}}}%
    \put(0.07750769,0.37463078){\color[rgb]{0,0,0}\makebox(0,0)[t]{\lineheight{1.25}\smash{\begin{tabular}[t]{c}$\scriptstyle 0$\end{tabular}}}}%
    \put(0.15249231,0.29963078){\color[rgb]{0,0,0}\makebox(0,0)[t]{\lineheight{1.25}\smash{\begin{tabular}[t]{c}$\scriptstyle +1$\end{tabular}}}}%
    \put(0.11750769,0.36135385){\color[rgb]{0,0,0}\makebox(0,0)[t]{\lineheight{1.25}\smash{\begin{tabular}[t]{c}$\mathsf{u}$\end{tabular}}}}%
    \put(0.07,0.31384615){\color[rgb]{0,0,0}\makebox(0,0)[t]{\lineheight{1.25}\smash{\begin{tabular}[t]{c}$\mathsf{v}$\end{tabular}}}}%
    \put(0.21563077,0.33406154){\color[rgb]{0,0,0}\makebox(0,0)[t]{\lineheight{1.25}\smash{\begin{tabular}[t]{c}$+1$\end{tabular}}}}%
    \put(0.25063077,0.3751077){\color[rgb]{0,0,0}\makebox(0,0)[t]{\lineheight{1.25}\smash{\begin{tabular}[t]{c}$x_\mathsf{v}$\end{tabular}}}}%
    \put(0.44812308,0.3726){\color[rgb]{0,0,0}\makebox(0,0)[t]{\lineheight{1.25}\smash{\begin{tabular}[t]{c}$x_\mathsf{u}^+$\end{tabular}}}}%
    \put(0.59,0.37463078){\color[rgb]{0,0,0}\makebox(0,0)[t]{\lineheight{1.25}\smash{\begin{tabular}[t]{c}$\scriptstyle -1$\end{tabular}}}}%
    \put(0.665,0.29963078){\color[rgb]{0,0,0}\makebox(0,0)[t]{\lineheight{1.25}\smash{\begin{tabular}[t]{c}$\scriptstyle +1$\end{tabular}}}}%
    \put(0.63,0.36135385){\color[rgb]{0,0,0}\makebox(0,0)[t]{\lineheight{1.25}\smash{\begin{tabular}[t]{c}$\mathsf{u}$\end{tabular}}}}%
    \put(0.5824923,0.31384615){\color[rgb]{0,0,0}\makebox(0,0)[t]{\lineheight{1.25}\smash{\begin{tabular}[t]{c}$\mathsf{v}$\end{tabular}}}}%
    \put(0.72812308,0.33406154){\color[rgb]{0,0,0}\makebox(0,0)[t]{\lineheight{1.25}\smash{\begin{tabular}[t]{c}$0$\end{tabular}}}}%
    \put(0.97812312,0.35384615){\color[rgb]{0,0,0}\makebox(0,0)[t]{\lineheight{1.25}\smash{\begin{tabular}[t]{c}$x_\mathsf{u}^+$\end{tabular}}}}%
    \put(0.79687687,0.2976){\color[rgb]{0,0,0}\makebox(0,0)[t]{\lineheight{1.25}\smash{\begin{tabular}[t]{c}$x_\mathsf{v}$\end{tabular}}}}%
    \put(0.07750769,0.14026156){\color[rgb]{0,0,0}\makebox(0,0)[t]{\lineheight{1.25}\smash{\begin{tabular}[t]{c}$\scriptstyle 0$\end{tabular}}}}%
    \put(0.15249231,0.06526156){\color[rgb]{0,0,0}\makebox(0,0)[t]{\lineheight{1.25}\smash{\begin{tabular}[t]{c}$\scriptstyle 0$\end{tabular}}}}%
    \put(0.11750769,0.12696923){\color[rgb]{0,0,0}\makebox(0,0)[t]{\lineheight{1.25}\smash{\begin{tabular}[t]{c}$\mathsf{u}$\end{tabular}}}}%
    \put(0.07,0.07947693){\color[rgb]{0,0,0}\makebox(0,0)[t]{\lineheight{1.25}\smash{\begin{tabular}[t]{c}$\mathsf{v}$\end{tabular}}}}%
    \put(0.21563077,0.09969229){\color[rgb]{0,0,0}\makebox(0,0)[t]{\lineheight{1.25}\smash{\begin{tabular}[t]{c}$0$\end{tabular}}}}%
    \put(0.44687692,0.14196923){\color[rgb]{0,0,0}\makebox(0,0)[t]{\lineheight{1.25}\smash{\begin{tabular}[t]{c}$x_\mathsf{u}^+$\end{tabular}}}}%
    \put(0.26187692,0.08947693){\color[rgb]{0,0,0}\makebox(0,0)[t]{\lineheight{1.25}\smash{\begin{tabular}[t]{c}$x_\mathsf{v}$\end{tabular}}}}%
    \put(0.59,0.14026156){\color[rgb]{0,0,0}\makebox(0,0)[t]{\lineheight{1.25}\smash{\begin{tabular}[t]{c}$\scriptstyle -1$\end{tabular}}}}%
    \put(0.665,0.06526156){\color[rgb]{0,0,0}\makebox(0,0)[t]{\lineheight{1.25}\smash{\begin{tabular}[t]{c}$\scriptstyle 0$\end{tabular}}}}%
    \put(0.63,0.12696923){\color[rgb]{0,0,0}\makebox(0,0)[t]{\lineheight{1.25}\smash{\begin{tabular}[t]{c}$\mathsf{u}$\end{tabular}}}}%
    \put(0.5824923,0.07947693){\color[rgb]{0,0,0}\makebox(0,0)[t]{\lineheight{1.25}\smash{\begin{tabular}[t]{c}$\mathsf{v}$\end{tabular}}}}%
    \put(0.72812308,0.09969229){\color[rgb]{0,0,0}\makebox(0,0)[t]{\lineheight{1.25}\smash{\begin{tabular}[t]{c}$-1$\end{tabular}}}}%
    \put(0.97187688,0.15196923){\color[rgb]{0,0,0}\makebox(0,0)[t]{\lineheight{1.25}\smash{\begin{tabular}[t]{c}$x_\mathsf{u}^+$\end{tabular}}}}%
    \put(0.77063077,0.08947693){\color[rgb]{0,0,0}\makebox(0,0)[t]{\lineheight{1.25}\smash{\begin{tabular}[t]{c}$x_\mathsf{v}$\end{tabular}}}}%
    \put(0,0){\includegraphics[width=\unitlength,page=2]{inkscape_seifert-proof.pdf}}%
  \end{picture}%
\endgroup%

%% file: figures/inkscape_aprime.pdf_tex
\begingroup%
  \makeatletter%
  \providecommand\color[2][]{%
    \errmessage{(Inkscape) Color is used for the text in Inkscape, but the package 'color.sty' is not loaded}%
    \renewcommand\color[2][]{}%
  }%
  \providecommand\transparent[1]{%
    \errmessage{(Inkscape) Transparency is used (non-zero) for the text in Inkscape, but the package 'transparent.sty' is not loaded}%
    \renewcommand\transparent[1]{}%
  }%
  \providecommand\rotatebox[2]{#2}%
  \newcommand*\fsize{\dimexpr\f@size pt\relax}%
  \newcommand*\lineheight[1]{\fontsize{\fsize}{#1\fsize}\selectfont}%
  \ifx\svgwidth\undefined%
    \setlength{\unitlength}{401.41036867bp}%
    \ifx\svgscale\undefined%
      \relax%
    \else%
      \setlength{\unitlength}{\unitlength * \real{\svgscale}}%
    \fi%
  \else%
    \setlength{\unitlength}{\svgwidth}%
  \fi%
  \global\let\svgwidth\undefined%
  \global\let\svgscale\undefined%
  \makeatother%
  \begin{picture}(1,0.37022048)%
    \lineheight{1}%
    \setlength\tabcolsep{0pt}%
    \put(0,0){\includegraphics[width=\unitlength,page=1]{inkscape_aprime.pdf}}%
    \put(0.27514074,0.29721555){\color[rgb]{0,0,0}\makebox(0,0)[lt]{\lineheight{0}\smash{\begin{tabular}[t]{l}$\scriptstyle 1$\end{tabular}}}}%
    \put(0.21902825,0.06366432){\color[rgb]{0,0,0}\makebox(0,0)[rt]{\lineheight{0}\smash{\begin{tabular}[t]{r}$\scriptstyle 1$\end{tabular}}}}%
    \put(0.27498105,0.06366432){\color[rgb]{0,0,0}\makebox(0,0)[lt]{\lineheight{0}\smash{\begin{tabular}[t]{l}$\scriptstyle t$\end{tabular}}}}%
    \put(0,0){\includegraphics[width=\unitlength,page=2]{inkscape_aprime.pdf}}%
    \put(0.83634948,0.34344491){\color[rgb]{0.62745098,0.5372549,0.17254902}\makebox(0,0)[lt]{\lineheight{0}\smash{\begin{tabular}[t]{l}$\scriptstyle t$\end{tabular}}}}%
    \put(0.87287308,0.30655786){\color[rgb]{0.62745098,0.5372549,0.17254902}\makebox(0,0)[lt]{\lineheight{0}\smash{\begin{tabular}[t]{l}$\scriptstyle -1$\\\\\end{tabular}}}}%
    \put(0.86201306,0.28244226){\color[rgb]{0.62745098,0.5372549,0.17254902}\makebox(0,0)[lt]{\lineheight{0}\smash{\begin{tabular}[t]{l}$\scriptstyle 1$\end{tabular}}}}%
    \put(0.83992063,0.23278214){\color[rgb]{0.62745098,0.5372549,0.17254902}\makebox(0,0)[lt]{\lineheight{0}\smash{\begin{tabular}[t]{l}$\scriptstyle -t$\end{tabular}}}}%
    \put(0.21590158,0.29930047){\color[rgb]{0,0,0}\makebox(0,0)[rt]{\lineheight{0}\smash{\begin{tabular}[t]{r}$\scriptstyle t$\end{tabular}}}}%
    \put(0,0){\includegraphics[width=\unitlength,page=3]{inkscape_aprime.pdf}}%
    \put(0.94387232,0.29721609){\color[rgb]{0,0,0}\makebox(0,0)[lt]{\lineheight{0}\smash{\begin{tabular}[t]{l}$\scriptstyle 1$\end{tabular}}}}%
    \put(0.90474346,0.28600577){\color[rgb]{0,0,0}\makebox(0,0)[rt]{\lineheight{0}\smash{\begin{tabular}[t]{r}$\scriptstyle t$\end{tabular}}}}%
    \put(0.83261324,0.11923546){\color[rgb]{0.62745098,0.5372549,0.17254902}\makebox(0,0)[lt]{\lineheight{0}\smash{\begin{tabular}[t]{l}$\scriptstyle -t$\end{tabular}}}}%
    \put(0.87564104,0.080782){\color[rgb]{0.62745098,0.5372549,0.17254902}\makebox(0,0)[lt]{\lineheight{0}\smash{\begin{tabular}[t]{l}$\scriptstyle 1$\\\\\end{tabular}}}}%
    \put(0.85979421,0.05992744){\color[rgb]{0.62745098,0.5372549,0.17254902}\makebox(0,0)[lt]{\lineheight{0}\smash{\begin{tabular}[t]{l}$\scriptstyle -1$\end{tabular}}}}%
    \put(0.84365816,0.00857312){\color[rgb]{0.62745098,0.5372549,0.17254902}\makebox(0,0)[lt]{\lineheight{0}\smash{\begin{tabular}[t]{l}$\scriptstyle t$\end{tabular}}}}%
    \put(0.94387297,0.07300696){\color[rgb]{0,0,0}\makebox(0,0)[lt]{\lineheight{0}\smash{\begin{tabular}[t]{l}$\scriptstyle t$\end{tabular}}}}%
    \put(0.90474411,0.06927007){\color[rgb]{0,0,0}\makebox(0,0)[rt]{\lineheight{0}\smash{\begin{tabular}[t]{r}$\scriptstyle 1$\end{tabular}}}}%
  \end{picture}%
\endgroup%

%% file: figures/inkscape_Borromean.pdf_tex
\begingroup%
  \makeatletter%
  \providecommand\color[2][]{%
    \errmessage{(Inkscape) Color is used for the text in Inkscape, but the package 'color.sty' is not loaded}%
    \renewcommand\color[2][]{}%
  }%
  \providecommand\transparent[1]{%
    \errmessage{(Inkscape) Transparency is used (non-zero) for the text in Inkscape, but the package 'transparent.sty' is not loaded}%
    \renewcommand\transparent[1]{}%
  }%
  \providecommand\rotatebox[2]{#2}%
  \newcommand*\fsize{\dimexpr\f@size pt\relax}%
  \newcommand*\lineheight[1]{\fontsize{\fsize}{#1\fsize}\selectfont}%
  \ifx\svgwidth\undefined%
    \setlength{\unitlength}{813.37678203bp}%
    \ifx\svgscale\undefined%
      \relax%
    \else%
      \setlength{\unitlength}{\unitlength * \real{\svgscale}}%
    \fi%
  \else%
    \setlength{\unitlength}{\svgwidth}%
  \fi%
  \global\let\svgwidth\undefined%
  \global\let\svgscale\undefined%
  \makeatother%
  \begin{picture}(1,0.21020052)%
    \lineheight{1}%
    \setlength\tabcolsep{0pt}%
    \put(0,0){\includegraphics[width=\unitlength,page=1]{inkscape_Borromean.pdf}}%
    \put(0.4038048,0.17891453){\color[rgb]{0.62745098,0.5372549,0.17254902}\makebox(0,0)[lt]{\lineheight{0}\smash{\begin{tabular}[t]{l}$\scriptstyle -1$\end{tabular}}}}%
    \put(0.41467606,0.14996992){\color[rgb]{0.62745098,0.5372549,0.17254902}\makebox(0,0)[lt]{\lineheight{0}\smash{\begin{tabular}[t]{l}$\scriptstyle t$\end{tabular}}}}%
    \put(0.43642097,0.11769426){\color[rgb]{0.62745098,0.5372549,0.17254902}\makebox(0,0)[lt]{\lineheight{0}\smash{\begin{tabular}[t]{l}$\scriptstyle 1$\end{tabular}}}}%
    \put(0.45013874,0.07997282){\color[rgb]{0.62745098,0.5372549,0.17254902}\makebox(0,0)[lt]{\lineheight{0}\smash{\begin{tabular}[t]{l}$\scriptstyle -t$\end{tabular}}}}%
    \put(0.40930217,0.02701555){\color[rgb]{0.62745098,0.5372549,0.17254902}\makebox(0,0)[lt]{\lineheight{0}\smash{\begin{tabular}[t]{l}$\scriptstyle -1$\end{tabular}}}}%
    \put(0.3995853,0.03840153){\color[rgb]{0.62745098,0.5372549,0.17254902}\makebox(0,0)[rt]{\lineheight{0}\smash{\begin{tabular}[t]{r}$\scriptstyle t$\end{tabular}}}}%
    \put(0.36182744,0.03714453){\color[rgb]{0.62745098,0.5372549,0.17254902}\makebox(0,0)[lt]{\lineheight{0}\smash{\begin{tabular}[t]{l}$\scriptstyle 1$\end{tabular}}}}%
    \put(0.32680094,0.03070388){\color[rgb]{0.62745098,0.5372549,0.17254902}\makebox(0,0)[lt]{\lineheight{0}\smash{\begin{tabular}[t]{l}$\scriptstyle -t$\end{tabular}}}}%
    \put(0.30684358,0.08081729){\color[rgb]{0.62745098,0.5372549,0.17254902}\makebox(0,0)[rt]{\lineheight{0}\smash{\begin{tabular}[t]{r}$\scriptstyle -1$\end{tabular}}}}%
    \put(0.32213054,0.11723702){\color[rgb]{0.62745098,0.5372549,0.17254902}\makebox(0,0)[rt]{\lineheight{0}\smash{\begin{tabular}[t]{r}$\scriptstyle t$\end{tabular}}}}%
    \put(0.34016887,0.1518176){\color[rgb]{0.62745098,0.5372549,0.17254902}\makebox(0,0)[rt]{\lineheight{0}\smash{\begin{tabular}[t]{r}$\scriptstyle 1$\end{tabular}}}}%
    \put(0.35427295,0.18409046){\color[rgb]{0.62745098,0.5372549,0.17254902}\makebox(0,0)[rt]{\lineheight{0}\smash{\begin{tabular}[t]{r}$\scriptstyle -t$\end{tabular}}}}%
    \put(0,0){\includegraphics[width=\unitlength,page=2]{inkscape_Borromean.pdf}}%
  \end{picture}%
\endgroup%

%% file: figures/inkscape_length.pdf_tex
\begingroup%
  \makeatletter%
  \providecommand\color[2][]{%
    \errmessage{(Inkscape) Color is used for the text in Inkscape, but the package 'color.sty' is not loaded}%
    \renewcommand\color[2][]{}%
  }%
  \providecommand\transparent[1]{%
    \errmessage{(Inkscape) Transparency is used (non-zero) for the text in Inkscape, but the package 'transparent.sty' is not loaded}%
    \renewcommand\transparent[1]{}%
  }%
  \providecommand\rotatebox[2]{#2}%
  \newcommand*\fsize{\dimexpr\f@size pt\relax}%
  \newcommand*\lineheight[1]{\fontsize{\fsize}{#1\fsize}\selectfont}%
  \ifx\svgwidth\undefined%
    \setlength{\unitlength}{650bp}%
    \ifx\svgscale\undefined%
      \relax%
    \else%
      \setlength{\unitlength}{\unitlength * \real{\svgscale}}%
    \fi%
  \else%
    \setlength{\unitlength}{\svgwidth}%
  \fi%
  \global\let\svgwidth\undefined%
  \global\let\svgscale\undefined%
  \makeatother%
  \begin{picture}(1,0.51315378)%
    \lineheight{1}%
    \setlength\tabcolsep{0pt}%
    \put(0,0){\includegraphics[width=\unitlength,page=1]{inkscape_length.pdf}}%
    \put(0.35795384,0.06392301){\color[rgb]{0,0,0}\makebox(0,0)[t]{\lineheight{1.25}\smash{\begin{tabular}[t]{c}$y_\ell$\end{tabular}}}}%
    \put(0.31976924,0.23579994){\color[rgb]{0,0,0}\makebox(0,0)[t]{\lineheight{1.25}\smash{\begin{tabular}[t]{c}$x_1$\end{tabular}}}}%
    \put(0.41673847,0.38112301){\color[rgb]{0,0,0}\makebox(0,0)[t]{\lineheight{1.25}\smash{\begin{tabular}[t]{c}$y_1$\end{tabular}}}}%
    \put(0.25146153,0.33335378){\color[rgb]{0,0,0}\makebox(0,0)[t]{\lineheight{1.25}\smash{\begin{tabular}[t]{c}$x_2$\end{tabular}}}}%
    \put(0.09993846,0.42564609){\color[rgb]{0,0,0}\makebox(0,0)[t]{\lineheight{1.25}\smash{\begin{tabular}[t]{c}$y_2$\end{tabular}}}}%
    \put(0.23684615,0.46489224){\color[rgb]{0,0,0}\makebox(0,0)[t]{\lineheight{1.25}\smash{\begin{tabular}[t]{c}$D_j$\end{tabular}}}}%
    \put(0.23684615,0.25832301){\color[rgb]{0,0,0}\makebox(0,0)[t]{\lineheight{1.25}\smash{\begin{tabular}[t]{c}$D_i$\end{tabular}}}}%
    \put(0.10101539,0.14430763){\color[rgb]{0,0,0}\makebox(0,0)[t]{\lineheight{1.25}\smash{\begin{tabular}[t]{c}$C$\end{tabular}}}}%
    \put(0.61806152,0.42772301){\color[rgb]{0,0,0}\makebox(0,0)[t]{\lineheight{1.25}\smash{\begin{tabular}[t]{c}$y_2$\end{tabular}}}}%
    \put(0.9473846,0.36964609){\color[rgb]{0,0,0}\makebox(0,0)[t]{\lineheight{1.25}\smash{\begin{tabular}[t]{c}$y_1$\end{tabular}}}}%
    \put(0.88563073,0.06610765){\color[rgb]{0,0,0}\makebox(0,0)[t]{\lineheight{1.25}\smash{\begin{tabular}[t]{c}$y_\ell$\end{tabular}}}}%
    \put(0.76732309,0.31132301){\color[rgb]{0,0,0}\makebox(0,0)[t]{\lineheight{1.25}\smash{\begin{tabular}[t]{c}$x_2$\end{tabular}}}}%
    \put(0.8174769,0.23967687){\color[rgb]{0,0,0}\makebox(0,0)[t]{\lineheight{1.25}\smash{\begin{tabular}[t]{c}$x_1$\end{tabular}}}}%
    \put(0.76447693,0.4596307){\color[rgb]{0,0,0}\makebox(0,0)[t]{\lineheight{1.25}\smash{\begin{tabular}[t]{c}$\mathsf{G}_j$\end{tabular}}}}%
    \put(0.75658462,0.25304608){\color[rgb]{0,0,0}\makebox(0,0)[t]{\lineheight{1.25}\smash{\begin{tabular}[t]{c}$\mathsf{G}_i$\end{tabular}}}}%
  \end{picture}%
\endgroup%

%% file: figures/inkscape_ex-sum.pdf_tex
\begingroup%
  \makeatletter%
  \providecommand\color[2][]{%
    \errmessage{(Inkscape) Color is used for the text in Inkscape, but the package 'color.sty' is not loaded}%
    \renewcommand\color[2][]{}%
  }%
  \providecommand\transparent[1]{%
    \errmessage{(Inkscape) Transparency is used (non-zero) for the text in Inkscape, but the package 'transparent.sty' is not loaded}%
    \renewcommand\transparent[1]{}%
  }%
  \providecommand\rotatebox[2]{#2}%
  \newcommand*\fsize{\dimexpr\f@size pt\relax}%
  \newcommand*\lineheight[1]{\fontsize{\fsize}{#1\fsize}\selectfont}%
  \ifx\svgwidth\undefined%
    \setlength{\unitlength}{650bp}%
    \ifx\svgscale\undefined%
      \relax%
    \else%
      \setlength{\unitlength}{\unitlength * \real{\svgscale}}%
    \fi%
  \else%
    \setlength{\unitlength}{\svgwidth}%
  \fi%
  \global\let\svgwidth\undefined%
  \global\let\svgscale\undefined%
  \makeatother%
  \begin{picture}(1,0.55487699)%
    \lineheight{1}%
    \setlength\tabcolsep{0pt}%
    \put(0,0){\includegraphics[width=\unitlength,page=1]{inkscape_ex-sum.pdf}}%
    \put(0.30487692,0.40860006){\color[rgb]{0,0,0}\makebox(0,0)[t]{\lineheight{1.25}\smash{\begin{tabular}[t]{c}$=$\end{tabular}}}}%
    \put(0.67073848,0.40860006){\color[rgb]{0,0,0}\makebox(0,0)[t]{\lineheight{1.25}\smash{\begin{tabular}[t]{c}$*$\end{tabular}}}}%
    \put(0.30487692,0.13664621){\color[rgb]{0,0,0}\makebox(0,0)[t]{\lineheight{1.25}\smash{\begin{tabular}[t]{c}$=$\end{tabular}}}}%
    \put(0.67073848,0.13664621){\color[rgb]{0,0,0}\makebox(0,0)[t]{\lineheight{1.25}\smash{\begin{tabular}[t]{c}$*$\end{tabular}}}}%
  \end{picture}%
\endgroup%

%% file: figures/inkscape_tilde.pdf_tex
\begingroup%
  \makeatletter%
  \providecommand\color[2][]{%
    \errmessage{(Inkscape) Color is used for the text in Inkscape, but the package 'color.sty' is not loaded}%
    \renewcommand\color[2][]{}%
  }%
  \providecommand\transparent[1]{%
    \errmessage{(Inkscape) Transparency is used (non-zero) for the text in Inkscape, but the package 'transparent.sty' is not loaded}%
    \renewcommand\transparent[1]{}%
  }%
  \providecommand\rotatebox[2]{#2}%
  \newcommand*\fsize{\dimexpr\f@size pt\relax}%
  \newcommand*\lineheight[1]{\fontsize{\fsize}{#1\fsize}\selectfont}%
  \ifx\svgwidth\undefined%
    \setlength{\unitlength}{650bp}%
    \ifx\svgscale\undefined%
      \relax%
    \else%
      \setlength{\unitlength}{\unitlength * \real{\svgscale}}%
    \fi%
  \else%
    \setlength{\unitlength}{\svgwidth}%
  \fi%
  \global\let\svgwidth\undefined%
  \global\let\svgscale\undefined%
  \makeatother%
  \begin{picture}(1,0.56626155)%
    \lineheight{1}%
    \setlength\tabcolsep{0pt}%
    \put(0,0){\includegraphics[width=\unitlength,page=1]{inkscape_tilde.pdf}}%
    \put(0.28956923,0.32938462){\color[rgb]{0,0,0}\makebox(0,0)[t]{\lineheight{1.25}\smash{\begin{tabular}[t]{c}$x_2$\end{tabular}}}}%
    \put(0.06458461,0.44270771){\color[rgb]{0,0,0}\makebox(0,0)[t]{\lineheight{1.25}\smash{\begin{tabular}[t]{c}$y_2$\end{tabular}}}}%
    \put(0.1038,0.23267693){\color[rgb]{0,0,0}\makebox(0,0)[t]{\lineheight{1.25}\smash{\begin{tabular}[t]{c}$x_1$\end{tabular}}}}%
    \put(0.32110769,0.10229234){\color[rgb]{0,0,0}\makebox(0,0)[t]{\lineheight{1.25}\smash{\begin{tabular}[t]{c}$y_1$\end{tabular}}}}%
    \put(0.20843076,0.48180001){\color[rgb]{0,0,0}\makebox(0,0)[t]{\lineheight{1.25}\smash{\begin{tabular}[t]{c}$L_1 * L_2$\end{tabular}}}}%
    \put(0.55690768,0.43541539){\color[rgb]{0,0,0}\makebox(0,0)[t]{\lineheight{1.25}\smash{\begin{tabular}[t]{c}$x_2$\end{tabular}}}}%
    \put(0.4650923,0.38761539){\color[rgb]{0,0,0}\makebox(0,0)[t]{\lineheight{1.25}\smash{\begin{tabular}[t]{c}$x_1$\end{tabular}}}}%
    \put(0.42981539,0.50083078){\color[rgb]{0,0,0}\makebox(0,0)[t]{\lineheight{1.25}\smash{\begin{tabular}[t]{c}$L_1$\end{tabular}}}}%
    \put(0.72813847,0.52204617){\color[rgb]{0,0,0}\makebox(0,0)[t]{\lineheight{1.25}\smash{\begin{tabular}[t]{c}$y_2$\end{tabular}}}}%
    \put(0.90233849,0.29087693){\color[rgb]{0,0,0}\makebox(0,0)[t]{\lineheight{1.25}\smash{\begin{tabular}[t]{c}$y_1$\end{tabular}}}}%
    \put(0.89827693,0.50364616){\color[rgb]{0,0,0}\makebox(0,0)[t]{\lineheight{1.25}\smash{\begin{tabular}[t]{c}$L_2$\end{tabular}}}}%
    \put(0.5749846,0.17035386){\color[rgb]{0,0,0}\makebox(0,0)[t]{\lineheight{1.25}\smash{\begin{tabular}[t]{c}$x_2$\end{tabular}}}}%
    \put(0.48316923,0.12255385){\color[rgb]{0,0,0}\makebox(0,0)[t]{\lineheight{1.25}\smash{\begin{tabular}[t]{c}$x_1$\end{tabular}}}}%
    \put(0.46790771,0.26146156){\color[rgb]{0,0,0}\makebox(0,0)[t]{\lineheight{1.25}\smash{\begin{tabular}[t]{c}$\tilde L_1$\end{tabular}}}}%
    \put(0.72452308,0.27867695){\color[rgb]{0,0,0}\makebox(0,0)[t]{\lineheight{1.25}\smash{\begin{tabular}[t]{c}$y_2$\end{tabular}}}}%
    \put(0.9300462,0.01618465){\color[rgb]{0,0,0}\makebox(0,0)[t]{\lineheight{1.25}\smash{\begin{tabular}[t]{c}$y_1$\end{tabular}}}}%
    \put(0.91987689,0.23126155){\color[rgb]{0,0,0}\makebox(0,0)[t]{\lineheight{1.25}\smash{\begin{tabular}[t]{c}$\tilde L_2$\end{tabular}}}}%
  \end{picture}%
\endgroup%

%% file: figures/inkscape_sum-2.pdf_tex
\begingroup%
  \makeatletter%
  \providecommand\color[2][]{%
    \errmessage{(Inkscape) Color is used for the text in Inkscape, but the package 'color.sty' is not loaded}%
    \renewcommand\color[2][]{}%
  }%
  \providecommand\transparent[1]{%
    \errmessage{(Inkscape) Transparency is used (non-zero) for the text in Inkscape, but the package 'transparent.sty' is not loaded}%
    \renewcommand\transparent[1]{}%
  }%
  \providecommand\rotatebox[2]{#2}%
  \newcommand*\fsize{\dimexpr\f@size pt\relax}%
  \newcommand*\lineheight[1]{\fontsize{\fsize}{#1\fsize}\selectfont}%
  \ifx\svgwidth\undefined%
    \setlength{\unitlength}{650bp}%
    \ifx\svgscale\undefined%
      \relax%
    \else%
      \setlength{\unitlength}{\unitlength * \real{\svgscale}}%
    \fi%
  \else%
    \setlength{\unitlength}{\svgwidth}%
  \fi%
  \global\let\svgwidth\undefined%
  \global\let\svgscale\undefined%
  \makeatother%
  \begin{picture}(1,0.39772306)%
    \lineheight{1}%
    \setlength\tabcolsep{0pt}%
    \put(0,0){\includegraphics[width=\unitlength,page=1]{inkscape_sum-2.pdf}}%
    \put(0.18750769,0.27110767){\color[rgb]{0,0,0}\makebox(0,0)[t]{\lineheight{1.25}\smash{\begin{tabular}[t]{c}$\mathsf{v}_1$\end{tabular}}}}%
    \put(0.18750769,0.09952306){\color[rgb]{0.92941176,0.21176471,0.14117647}\makebox(0,0)[t]{\lineheight{1.25}\smash{\begin{tabular}[t]{c}$\mathsf{w}_1$\end{tabular}}}}%
    \put(0.31023076,0.18589229){\color[rgb]{0,0,0}\makebox(0,0)[t]{\lineheight{1.25}\smash{\begin{tabular}[t]{c}$\mathsf{v}_2$\end{tabular}}}}%
    \put(0.05795385,0.18475384){\color[rgb]{0.92941176,0.21176471,0.14117647}\makebox(0,0)[t]{\lineheight{1.25}\smash{\begin{tabular}[t]{c}$\mathsf{w}_2$\end{tabular}}}}%
    \put(0.24464616,0.27239998){\color[rgb]{0.58039216,0.4,0.20784314}\makebox(0,0)[t]{\lineheight{1.25}\smash{\begin{tabular}[t]{c}$\mathsf{e}$\end{tabular}}}}%
    \put(0.025,0.35406152){\color[rgb]{0,0,0}\makebox(0,0)[t]{\lineheight{1.25}\smash{\begin{tabular}[t]{c}$\mathsf{G}$\end{tabular}}}}%
    \put(0.59090768,0.27110767){\color[rgb]{0,0,0}\makebox(0,0)[t]{\lineheight{1.25}\smash{\begin{tabular}[t]{c}$\mathsf{v}_1$\end{tabular}}}}%
    \put(0.59090769,0.09952306){\color[rgb]{0.92941176,0.21176471,0.14117647}\makebox(0,0)[t]{\lineheight{1.25}\smash{\begin{tabular}[t]{c}$\mathsf{w}_1$\end{tabular}}}}%
    \put(0.71363074,0.18589229){\color[rgb]{0,0,0}\makebox(0,0)[t]{\lineheight{1.25}\smash{\begin{tabular}[t]{c}$\mathsf{v}_2$\end{tabular}}}}%
    \put(0.46136926,0.18475384){\color[rgb]{0.92941176,0.21176471,0.14117647}\makebox(0,0)[t]{\lineheight{1.25}\smash{\begin{tabular}[t]{c}$\mathsf{w}_2$\end{tabular}}}}%
    \put(0.59090769,0.18703076){\color[rgb]{0,0,0}\makebox(0,0)[t]{\lineheight{1.25}\smash{\begin{tabular}[t]{c}$\mathsf{G}_1$\end{tabular}}}}%
    \put(0.42841539,0.35406152){\color[rgb]{0,0,0}\makebox(0,0)[t]{\lineheight{1.25}\smash{\begin{tabular}[t]{c}$\mathsf{G}_2$\end{tabular}}}}%
    \put(0.82727689,0.32793844){\color[rgb]{0,0,0}\makebox(0,0)[t]{\lineheight{1.25}\smash{\begin{tabular}[t]{c}$\widetilde{\mathsf{G}}_2$\end{tabular}}}}%
    \put(0.29798462,0.24670767){\color[rgb]{0.58039216,0.4,0.20784314}\makebox(0,0)[t]{\lineheight{1.25}\smash{\begin{tabular}[t]{c}$\bar{\mathsf{e}}$\end{tabular}}}}%
  \end{picture}%
\endgroup%

%% file: figures/inkscape_L.pdf_tex
\begingroup%
  \makeatletter%
  \providecommand\color[2][]{%
    \errmessage{(Inkscape) Color is used for the text in Inkscape, but the package 'color.sty' is not loaded}%
    \renewcommand\color[2][]{}%
  }%
  \providecommand\transparent[1]{%
    \errmessage{(Inkscape) Transparency is used (non-zero) for the text in Inkscape, but the package 'transparent.sty' is not loaded}%
    \renewcommand\transparent[1]{}%
  }%
  \providecommand\rotatebox[2]{#2}%
  \newcommand*\fsize{\dimexpr\f@size pt\relax}%
  \newcommand*\lineheight[1]{\fontsize{\fsize}{#1\fsize}\selectfont}%
  \ifx\svgwidth\undefined%
    \setlength{\unitlength}{650bp}%
    \ifx\svgscale\undefined%
      \relax%
    \else%
      \setlength{\unitlength}{\unitlength * \real{\svgscale}}%
    \fi%
  \else%
    \setlength{\unitlength}{\svgwidth}%
  \fi%
  \global\let\svgwidth\undefined%
  \global\let\svgscale\undefined%
  \makeatother%
  \begin{picture}(1,0.5124923)%
    \lineheight{1}%
    \setlength\tabcolsep{0pt}%
    \put(0,0){\includegraphics[width=\unitlength,page=1]{inkscape_L.pdf}}%
    \put(0.10081538,0.09923077){\color[rgb]{0,0,0}\makebox(0,0)[t]{\lineheight{1.25}\smash{\begin{tabular}[t]{c}$C$\end{tabular}}}}%
    \put(0.09469231,0.41424615){\color[rgb]{0,0,0}\makebox(0,0)[t]{\lineheight{1.25}\smash{\begin{tabular}[t]{c}$y'$\end{tabular}}}}%
    \put(0.26735384,0.33075384){\color[rgb]{0,0,0}\makebox(0,0)[t]{\lineheight{1.25}\smash{\begin{tabular}[t]{c}$x'$\end{tabular}}}}%
    \put(0.45359999,0.37652307){\color[rgb]{0,0,0}\makebox(0,0)[t]{\lineheight{1.25}\smash{\begin{tabular}[t]{c}$y$\end{tabular}}}}%
    \put(0.36118462,0.20846154){\color[rgb]{0,0,0}\makebox(0,0)[t]{\lineheight{1.25}\smash{\begin{tabular}[t]{c}$x$\end{tabular}}}}%
    \put(0.26375385,0.45758461){\color[rgb]{0,0,0}\makebox(0,0)[t]{\lineheight{1.25}\smash{\begin{tabular}[t]{c}$D_j$\end{tabular}}}}%
    \put(0.25624615,0.2300923){\color[rgb]{0,0,0}\makebox(0,0)[t]{\lineheight{1.25}\smash{\begin{tabular}[t]{c}$D_i$\end{tabular}}}}%
    \put(0.02875385,0.4650923){\color[rgb]{0,0,0}\makebox(0,0)[t]{\lineheight{1.25}\smash{\begin{tabular}[t]{c}$D$\end{tabular}}}}%
    \put(0.62832308,0.09923077){\color[rgb]{0,0,0}\makebox(0,0)[t]{\lineheight{1.25}\smash{\begin{tabular}[t]{c}$C$\end{tabular}}}}%
    \put(0.69663077,0.4580923){\color[rgb]{0,0,0}\makebox(0,0)[t]{\lineheight{1.25}\smash{\begin{tabular}[t]{c}$y+y'$\end{tabular}}}}%
    \put(0.86473849,0.24083076){\color[rgb]{0,0,0}\makebox(0,0)[t]{\lineheight{1.25}\smash{\begin{tabular}[t]{c}$x+x'$\end{tabular}}}}%
    \put(0.89375385,0.45758461){\color[rgb]{0,0,0}\makebox(0,0)[t]{\lineheight{1.25}\smash{\begin{tabular}[t]{c}$D_j$\end{tabular}}}}%
    \put(0.75624615,0.2600923){\color[rgb]{0,0,0}\makebox(0,0)[t]{\lineheight{1.25}\smash{\begin{tabular}[t]{c}$D_i$\end{tabular}}}}%
    \put(0.55624615,0.4650923){\color[rgb]{0,0,0}\makebox(0,0)[t]{\lineheight{1.25}\smash{\begin{tabular}[t]{c}$D'$\end{tabular}}}}%
  \end{picture}%
\endgroup%

%% file: figures/inkscape_Borr-L.pdf_tex
\begingroup%
  \makeatletter%
  \providecommand\color[2][]{%
    \errmessage{(Inkscape) Color is used for the text in Inkscape, but the package 'color.sty' is not loaded}%
    \renewcommand\color[2][]{}%
  }%
  \providecommand\transparent[1]{%
    \errmessage{(Inkscape) Transparency is used (non-zero) for the text in Inkscape, but the package 'transparent.sty' is not loaded}%
    \renewcommand\transparent[1]{}%
  }%
  \providecommand\rotatebox[2]{#2}%
  \newcommand*\fsize{\dimexpr\f@size pt\relax}%
  \newcommand*\lineheight[1]{\fontsize{\fsize}{#1\fsize}\selectfont}%
  \ifx\svgwidth\undefined%
    \setlength{\unitlength}{650bp}%
    \ifx\svgscale\undefined%
      \relax%
    \else%
      \setlength{\unitlength}{\unitlength * \real{\svgscale}}%
    \fi%
  \else%
    \setlength{\unitlength}{\svgwidth}%
  \fi%
  \global\let\svgwidth\undefined%
  \global\let\svgscale\undefined%
  \makeatother%
  \begin{picture}(1,0.32)%
    \lineheight{1}%
    \setlength\tabcolsep{0pt}%
    \put(0,0){\includegraphics[width=\unitlength,page=1]{inkscape_Borr-L.pdf}}%
    \put(0.26400001,0.25384615){\color[rgb]{0,0,0}\makebox(0,0)[t]{\lineheight{1.25}\smash{\begin{tabular}[t]{c}$L$\end{tabular}}}}%
    \put(0.61400001,0.25384615){\color[rgb]{0,0,0}\makebox(0,0)[t]{\lineheight{1.25}\smash{\begin{tabular}[t]{c}$L'$\end{tabular}}}}%
    \put(0.96399996,0.25384615){\color[rgb]{0,0,0}\makebox(0,0)[t]{\lineheight{1.25}\smash{\begin{tabular}[t]{c}$L''$\end{tabular}}}}%
  \end{picture}%
\endgroup%

%% file: figures/inkscape_c-ex.pdf_tex
\begingroup%
  \makeatletter%
  \providecommand\color[2][]{%
    \errmessage{(Inkscape) Color is used for the text in Inkscape, but the package 'color.sty' is not loaded}%
    \renewcommand\color[2][]{}%
  }%
  \providecommand\transparent[1]{%
    \errmessage{(Inkscape) Transparency is used (non-zero) for the text in Inkscape, but the package 'transparent.sty' is not loaded}%
    \renewcommand\transparent[1]{}%
  }%
  \providecommand\rotatebox[2]{#2}%
  \newcommand*\fsize{\dimexpr\f@size pt\relax}%
  \newcommand*\lineheight[1]{\fontsize{\fsize}{#1\fsize}\selectfont}%
  \ifx\svgwidth\undefined%
    \setlength{\unitlength}{650bp}%
    \ifx\svgscale\undefined%
      \relax%
    \else%
      \setlength{\unitlength}{\unitlength * \real{\svgscale}}%
    \fi%
  \else%
    \setlength{\unitlength}{\svgwidth}%
  \fi%
  \global\let\svgwidth\undefined%
  \global\let\svgscale\undefined%
  \makeatother%
  \begin{picture}(1,0.50172307)%
    \lineheight{1}%
    \setlength\tabcolsep{0pt}%
    \put(0,0){\includegraphics[width=\unitlength,page=1]{inkscape_c-ex.pdf}}%
    \put(0.03455384,0.45526153){\color[rgb]{0,0,0}\makebox(0,0)[t]{\lineheight{1.25}\smash{\begin{tabular}[t]{c}$L$\end{tabular}}}}%
    \put(0.61046152,0.45526153){\color[rgb]{0,0,0}\makebox(0,0)[t]{\lineheight{1.25}\smash{\begin{tabular}[t]{c}$L'$\end{tabular}}}}%
  \end{picture}%
\endgroup%

%% file: figures/inkscape_Murasugi-sum.pdf_tex
\begingroup%
  \makeatletter%
  \providecommand\color[2][]{%
    \errmessage{(Inkscape) Color is used for the text in Inkscape, but the package 'color.sty' is not loaded}%
    \renewcommand\color[2][]{}%
  }%
  \providecommand\transparent[1]{%
    \errmessage{(Inkscape) Transparency is used (non-zero) for the text in Inkscape, but the package 'transparent.sty' is not loaded}%
    \renewcommand\transparent[1]{}%
  }%
  \providecommand\rotatebox[2]{#2}%
  \newcommand*\fsize{\dimexpr\f@size pt\relax}%
  \newcommand*\lineheight[1]{\fontsize{\fsize}{#1\fsize}\selectfont}%
  \ifx\svgwidth\undefined%
    \setlength{\unitlength}{650bp}%
    \ifx\svgscale\undefined%
      \relax%
    \else%
      \setlength{\unitlength}{\unitlength * \real{\svgscale}}%
    \fi%
  \else%
    \setlength{\unitlength}{\svgwidth}%
  \fi%
  \global\let\svgwidth\undefined%
  \global\let\svgscale\undefined%
  \makeatother%
  \begin{picture}(1,0.39604614)%
    \lineheight{1}%
    \setlength\tabcolsep{0pt}%
    \put(0,0){\includegraphics[width=\unitlength,page=1]{inkscape_Murasugi-sum.pdf}}%
    \put(0.15841539,0.26315384){\color[rgb]{0,0,0}\makebox(0,0)[t]{\lineheight{1.25}\smash{\begin{tabular}[t]{c}$F_1$\end{tabular}}}}%
    \put(0.32970769,0.18338461){\color[rgb]{0,0,0}\makebox(0,0)[t]{\lineheight{1.25}\smash{\begin{tabular}[t]{c}$*$\end{tabular}}}}%
    \put(0.5,0.10870767){\color[rgb]{0,0,0}\makebox(0,0)[t]{\lineheight{1.25}\smash{\begin{tabular}[t]{c}$F_2$\end{tabular}}}}%
    \put(0.66535386,0.18338461){\color[rgb]{0,0,0}\makebox(0,0)[t]{\lineheight{1.25}\smash{\begin{tabular}[t]{c}$=$\end{tabular}}}}%
  \end{picture}%
\endgroup%

%% file: figures/inkscape_split.pdf_tex
\begingroup%
  \makeatletter%
  \providecommand\color[2][]{%
    \errmessage{(Inkscape) Color is used for the text in Inkscape, but the package 'color.sty' is not loaded}%
    \renewcommand\color[2][]{}%
  }%
  \providecommand\transparent[1]{%
    \errmessage{(Inkscape) Transparency is used (non-zero) for the text in Inkscape, but the package 'transparent.sty' is not loaded}%
    \renewcommand\transparent[1]{}%
  }%
  \providecommand\rotatebox[2]{#2}%
  \newcommand*\fsize{\dimexpr\f@size pt\relax}%
  \newcommand*\lineheight[1]{\fontsize{\fsize}{#1\fsize}\selectfont}%
  \ifx\svgwidth\undefined%
    \setlength{\unitlength}{650bp}%
    \ifx\svgscale\undefined%
      \relax%
    \else%
      \setlength{\unitlength}{\unitlength * \real{\svgscale}}%
    \fi%
  \else%
    \setlength{\unitlength}{\svgwidth}%
  \fi%
  \global\let\svgwidth\undefined%
  \global\let\svgscale\undefined%
  \makeatother%
  \begin{picture}(1,0.37727692)%
    \lineheight{1}%
    \setlength\tabcolsep{0pt}%
    \put(0,0){\includegraphics[width=\unitlength,page=1]{inkscape_split.pdf}}%
    \put(0.03816923,0.21046153){\color[rgb]{0,0,0}\makebox(0,0)[t]{\lineheight{1.25}\smash{\begin{tabular}[t]{c}$+$\end{tabular}}}}%
    \put(0.15453846,0.30112307){\color[rgb]{0,0,0}\makebox(0,0)[t]{\lineheight{1.25}\smash{\begin{tabular}[t]{c}$F$\end{tabular}}}}%
    \put(0.33181537,0.28121538){\color[rgb]{0,0,0}\makebox(0,0)[t]{\lineheight{1.25}\smash{\begin{tabular}[t]{c}$=$\end{tabular}}}}%
    \put(0.49090769,0.30112307){\color[rgb]{0,0,0}\makebox(0,0)[t]{\lineheight{1.25}\smash{\begin{tabular}[t]{c}$F_1$\end{tabular}}}}%
    \put(0.66818463,0.28121538){\color[rgb]{0,0,0}\makebox(0,0)[t]{\lineheight{1.25}\smash{\begin{tabular}[t]{c}$*$\end{tabular}}}}%
    \put(0.82727689,0.30112307){\color[rgb]{0,0,0}\makebox(0,0)[t]{\lineheight{1.25}\smash{\begin{tabular}[t]{c}$F_2$\end{tabular}}}}%
    \put(0.1865077,0.05756923){\color[rgb]{0.92941176,0.21176471,0.14117647}\makebox(0,0)[t]{\lineheight{1.25}\smash{\begin{tabular}[t]{c}$x_1$\end{tabular}}}}%
    \put(0.11363077,0.10658461){\color[rgb]{0,0,0}\makebox(0,0)[t]{\lineheight{1.25}\smash{\begin{tabular}[t]{c}$F_1$\end{tabular}}}}%
    \put(0.35907691,0.04398461){\color[rgb]{0.92941176,0.21176471,0.14117647}\makebox(0,0)[t]{\lineheight{1.25}\smash{\begin{tabular}[t]{c}$x_2$\end{tabular}}}}%
    \put(0.26287692,0.02849229){\color[rgb]{0,0,0}\makebox(0,0)[t]{\lineheight{1.25}\smash{\begin{tabular}[t]{c}$+$\end{tabular}}}}%
    \put(0.35,0.10658461){\color[rgb]{0,0,0}\makebox(0,0)[t]{\lineheight{1.25}\smash{\begin{tabular}[t]{c}$F_2$\end{tabular}}}}%
    \put(0.53818463,0.14293844){\color[rgb]{0,0,0}\makebox(0,0)[t]{\lineheight{1.25}\smash{\begin{tabular}[t]{c}$\tilde F_1$\end{tabular}}}}%
    \put(0.84546152,0.14293844){\color[rgb]{0,0,0}\makebox(0,0)[t]{\lineheight{1.25}\smash{\begin{tabular}[t]{c}$\tilde F_2$\end{tabular}}}}%
  \end{picture}%
\endgroup%